\documentclass{memo-l}

\usepackage[utf8]{inputenc}
\usepackage[T1]{fontenc}
\usepackage[english]{babel}
\usepackage{amssymb, amsmath, amsthm, mathrsfs}
\usepackage[dvipsnames]{xcolor}
\usepackage{amsfonts}
\usepackage{enumitem}
\usepackage{mathtools}
\usepackage{stmaryrd}
\usepackage{hyperref}

\hypersetup{
  colorlinks=true,
  linkcolor=NavyBlue,
  citecolor=NavyBlue,
  urlcolor=NavyBlue
}

\theoremstyle{plain}
\newtheorem{theorem}{Theorem}[chapter]
\newtheorem{proposition}[theorem]{Proposition}
\newtheorem{lemma}[theorem]{Lemma}
\newtheorem{corollary}[theorem]{Corollary}

\theoremstyle{definition}
\newtheorem{definition}[theorem]{Definition}
\newtheorem{remark}[theorem]{Remark}

\newtheorem{example}[theorem]{Example}
\newtheorem{observation}[theorem]{Observation}
\newtheorem{objective}[theorem]{Objective}
\newtheorem{convention}[theorem]{Convention}

\newtheorem{certtheorem}[theorem]{Certificate-verification theorem}
\newtheorem{certproposition}[theorem]{Certificate-verification proposition}
\newtheorem{certlemma}[theorem]{Certificate-verification lemma}
\newtheorem{certcorollary}[theorem]{Certificate-verification corollary}

\newcommand{\Q}{\mathbb{Q}}
\newcommand{\Z}{\mathbb{Z}}
\newcommand{\R}{\mathbb{R}}
\newcommand{\C}{\mathbb{C}}
\newcommand{\N}{\mathbb{N}}
\newcommand{\BSD}{\mathsf{BSD}}
\newcommand{\ZFC}{\mathsf{ZFC}}
\newcommand{\ZF}{\mathsf{ZF}}
\newcommand{\AC}{\mathsf{AC}}
\newcommand{\ACA}{\mathsf{ACA}_0}
\newcommand{\ATR}{\mathsf{ATR}_0}
\newcommand{\PA}{\mathsf{PA}}
\newcommand{\RCA}{\mathsf{RCA}_0}
\newcommand{\WKL}{\mathsf{WKL}_0}

\newcommand{\PiCA}{\Pi^1_1\text{-}\mathsf{CA}_0}

\DeclareFontFamily{U}{wncy}{}
\DeclareFontShape{U}{wncy}{m}{n}{<->wncyr10}{}
\DeclareSymbolFont{mcy}{U}{wncy}{m}{n}
\DeclareMathSymbol{\Sha}{\mathord}{mcy}{"58}

\newcommand{\parahead}[1]{%
  \par\medskip
  \noindent\textit{#1.}\enspace
}

\begin{document}
\frontmatter

\title{Reverse Mathematics and the Birch and Swinnerton-Dyer Conjecture} \date{June 2, 2026} \author{R. Laniewski}
\address{Cape Town\\South Africa}
\email{rlaniewski.math@gmail.com}

\subjclass[2020]{Primary 11G40, 03F35, 14F20; Secondary 11R23, 03D80, 03B30} \keywords{Birch and Swinnerton-Dyer conjecture, reverse mathematics, second-order arithmetic, $\ACA$, proof-theoretic strength, \'etale cohomology, Euler systems, Iwasawa theory, Tate--Shafarevich group}

\maketitle
\tableofcontents

\begin{abstract}
For a fixed elliptic curve over \(\mathbb{Q}\), the Birch and Swinnerton-Dyer conjecture admits arithmetical formulations with quantifiers over the natural numbers alone, under explicit computation and descent conventions. Such sentences are graded by the arithmetical hierarchy, in which \(\Pi^0_1\) is the form \(\forall n\,\theta(n)\) with \(\theta\) decidable (refutable by a single finite counterexample), \(\Pi^0_2\) the form \(\forall m\,\exists n\,\theta(m,n)\) (an effective search terminating on every input), and \(\Sigma^0_3\) the form \(\exists k\,\forall m\,\exists n\,\theta(k,m,n)\) (a finite witness relative to which such a search terminates). With uniformly correct procedures for central derivatives and canonical heights fixed, the rank equality has a \(\Pi^0_2\) form. The witnessed finiteness assertion for the Tate--Shafarevich group has a \(\Sigma^0_3\) upper bound relative to a complete Selmer--Kummer presentation and its semantic adequacy. The numerical leading-term identity is \(\Pi^0_1\) once the required arithmetic invariants and computation data are supplied.

We calibrate the foundational cost of the principal components toward the conjecture (modularity, Gross--Zagier, Kolyvagin, Kato, Skinner--Urban, Serre), distinguishing statement complexity, verification of supplied packages, and internal production of those packages. On the Iwasawa side, the structure theorem for finitely generated torsion \(\Lambda\)-modules up to pseudo-isomorphism is verified in~\(\mathsf{ACA}_0\) from a witnessed torsion presentation, relative to an effective one-variable local algebra package. At the finite Galois-cohomological interface, supplied Poitou--Tate and Euler-characteristic certificates permit finite verification of the Greenberg--Wiles formula.

From below, uniform sequential monomial stabilization is equivalent to \(\mathrm{WO}(\omega^\omega)\), even over a fixed finite coefficient field. Unrestricted finite-type diagonal selection and uniform production of image-stabilization witnesses for finite inverse systems are each equivalent to~\(\mathsf{ACA}_0\). General valuation extension over countable fields has strength~\(\mathsf{WKL}_0\). These calibrations apply to the displayed interfaces, and their restrictions to arithmetic families require further reductions.

The construction of the arithmetic duality packages, the comparison theorems of \(p\)-adic Hodge theory, and the analytic inputs to effective Chebotarev and automorphic spectral theory remain uncalibrated. We outline a research programme toward their formalization within second-order arithmetic.
\end{abstract}

\mainmatter

\chapter{Introduction}\label{sec:intro}

The Birch and Swinnerton-Dyer conjecture asserts that the analytic rank of an elliptic curve coincides with its algebraic rank, that the Tate--Shafarevich group is finite, and that the leading Taylor coefficient of the $L$-function at the central point is given by an exact formula involving arithmetic invariants~\cite{BirchSwinnertonDyer1965, SilvermanAEC2009}. The partial results accumulated since the conjecture's formulation in the early 1960s are formidable. They are recounted historically in~\S\ref{subsec:BSDHistory} and stated in technical form in~\S\ref{subsec:BSDPartialResults}.

These partial results were conceived and proved within $\ZFC$, drawing upon the apparatus of Grothendieck's \'etale cohomology, the theory of automorphic forms on adelic groups, $p$-adic Hodge theory, and the homological algebra of Iwasawa modules. The present paper subjects these proofs to a reverse-mathematical calibration. For each principal theorem in the chain from modularity to the $p$-part of the Birch and Swinnerton-Dyer formula, we ask which set-existence axioms -- comprehension schemes, dependent choice principles, and, where relevant, large-cardinal reflection -- are actually exercised, and whether the proof-theoretic overhead they impose can be reduced to match the arithmetical complexity of the conjecture itself.

Throughout this exposition, the modularity of elliptic curves over~$\Q$ serves as a fixed point of departure. Its own foundational cost is substantial and is examined at several points below (particularly in \S\ref{subsec:ConstructiveReadings}, \S\ref{subsec:CalibrationModularity} and Chapter~\ref{sec:LowerBounds}). Granting modularity as the analytic bridge from an elliptic curve to its $L$-function, we ask what proof-theoretic cost is borne by the remaining machinery -- the Euler systems, the Iwasawa-theoretic arguments, the patching methods -- through which the arithmetic consequences of~$\BSD$ are drawn out.

The motivating observation is that a substantial gulf separates the logical environment in which fixed-curve instances of the conjecture may be stated from the foundational apparatus used in the known approaches to their proof. When restricted to a fixed elliptic curve $E/\Q$, the principal assertions become arithmetical sentences of modest quantifier complexity under the conventions made precise in the normal forms of Theorem~\ref{thm:FixedCurveBSDNormalForms}, while the known routes to their proof draw upon extensive developments whose internal formalization remains incomplete.

The object of the present paper is diagnostic. Its subject is the boundary between arithmetical formulation and internal proof. Rather than offering a complete reverse-mathematical classification of the \(\BSD\) conjecture, or of the major theorems in the \(\BSD\) programme, the paper takes apart the known proof architecture and asks where the formal cost is borne.

The coding conventions of Chapter~\ref{sec:ArithmeticFormulation} establish normal forms for fixed-curve statements. With uniformly correct procedures for central derivatives and canonical heights fixed, the fixed-curve rank equality has a \(\Pi^0_2\) formulation. Relative to a complete finite Selmer--Kummer presentation and its semantic adequacy, the finiteness of~\(\Sha\) is at most \(\Sigma^0_3\) in a witnessed normal form. Under the same certificate conventions, the fixed-curve full conjecture is at most \(\Sigma^0_3\), once the Mordell--Weil basis, the proposed order of~\(\Sha\), and the relevant stabilization data are treated as existential witnesses. The uniform full conjecture, as a statement, is bounded by~\(\Pi^0_4\). Production of the required data and proofs of their semantic adequacy remain separate obligations.

The central chapters of the text (Chapters~\ref{sec:EncodingCapacity}--\ref{sec:Gap}) examine the set-theoretic apparatus underlying the published proof strategies. They ask whether an elimination strategy is available for each dependency, whether a reduction is plausible, or whether the reverse-mathematical status remains open. Chapter~\ref{sec:Calibration} undertakes a foundational analysis of these principal inputs. For each theorem, a sharp distinction is drawn between the descriptive complexity of the mathematical statement, the ambient set-theoretic background used in its demonstration, and the strength of an internal derivation.

The work isolates specific elements that yield to arithmetical formulation. For countable fields and rings with suitable effective presentations, many appeals to the axiom of choice ($\AC$) may be replaced by explicit constructions, and Grothendieck universes may be removed from the arithmetic applications of \'etale cohomology considered here. Chapter~\ref{sec:IwasawaStructureACA} treats one purely algebraic component. It proves the structure theorem for finitely generated torsion \(\Lambda\)-modules up to pseudo-isomorphism inside~\(\ACA\), relative to an effective local algebra package \(\mathsf{IwAlg}(\Lambda)\) and a witnessed torsion presentation. The internal production of that package remains a separate formalization problem.

The lower bounds of Chapter~\ref{sec:LowerBounds} distinguish the sources of proof-theoretic cost in explicitly stated proof interfaces, calibrating the monomial, selection, and valuation principles at \(\mathrm{WO}(\omega^\omega)\), \(\ACA\), and \(\WKL\) respectively. These calibrations concern the stated general interfaces. Their restriction to the ideals, sequences, or inverse systems arising in an arithmetic deformation problem requires a further reduction, and effective presentations of the underlying rings and fields do not by themselves settle those selection questions.

The distinction between a fixed curve and a uniform family is used throughout and is treated explicitly in \S\ref{subsec:FixedVsUniform}. For a fixed elliptic curve, many searches and comparisons have a finite certificate. In the uniform formulation, the conductor, auxiliary level, patching variables, and analytic domains vary. A fixed deformation problem may also require infinitely many auxiliary levels, so the ordinal and compactness costs must be assessed from the quantifiers of the retained interfaces, rather than from the fixed-curve distinction alone.

\section{A brief history of the \texorpdfstring{\(\BSD\)}{BSD} conjecture}
\label{subsec:BSDHistory}

The conjecture took form in the early 1960s at Cambridge, where Bryan Birch and Peter Swinnerton-Dyer turned the EDSAC~2 computer to a class of arithmetic objects that had until then resisted systematic numerical scrutiny~\cite{BirchSwinnertonDyer1963, BirchSwinnertonDyer1965}. They tabulated, for elliptic curves of small conductor whose Mordell--Weil rank was known by descent, the partial Euler products of the Hasse--Weil \(L\)-function as the parameter ranged over an increasing collection of primes. The empirical pattern they observed -- a partial product growing as a power of \((\log X)\) whose exponent matched the algebraic rank -- was enough to motivate a precise asymptotic relation. The refined version, with its leading-coefficient identity and its place for the order of the Tate--Shafarevich group, was given a Bourbaki account by Tate in 1966~\cite{Tate1966Bourbaki}, and Cassels added further structural precision in the same period~\cite{Cassels1962}.

The rank of the Mordell--Weil group and the finiteness of the Tate--Shafarevich group are arithmetic in nature, defined without any appeal to analytic continuation, and the conjecture could in principle be approached algebraically. The analytic formulation has nonetheless been the one generally preferred. The \(L\)-function assembles the local point counts of the curve into a single object whose behavior near \(s = 1\) is open, at least in principle, to numerical approach, whereas the arithmetic rank admits no such access in general. A descent yields \(E(\Q)\) only when it terminates, and its termination is not assured without the finiteness of the Tate--Shafarevich group, which the conjecture itself leaves open. The analytic side therefore carries the predictive content, and it is through this side that the conjecture takes its place within the wider theory of special values of \(L\)-functions.

At the time the conjecture was advanced, the analytic continuation of \(L(E/\Q, s)\) past its half-plane of absolute convergence -- and in particular the existence of a value or a vanishing order at \(s = 1\) -- was unknown for a general elliptic curve over \(\Q\). This continuation was anticipated through the Shimura--Taniyama--Weil hypothesis, which posited a correspondence between elliptic curves and weight-two modular forms. The accepted demonstration of this modularity arrived three decades later through the work of Wiles~\cite{Wiles1995Modular} and Taylor--Wiles~\cite{TaylorWiles1995}, and was completed by Breuil, Conrad, Diamond, and Taylor~\cite{BCDT2001}. These texts furnish the standard route by which the \(L\)-function is continued to the central point, and admit an ambient formulation in \(\ZFC\).

A sequence of partial results gradually accumulated. Coates and Wiles gave the first general theorem in 1977, treating curves with complex multiplication~\cite{CoatesWiles1977}. The Heegner point construction of Gross and Zagier in 1986~\cite{GrossZagier1986}, followed by the Euler system descent of Kolyvagin~\cite{Kolyvagin1990} and the finiteness results of Rubin for curves with complex multiplication~\cite{Rubin1987}, the Euler system constructed by Kato for the cyclotomic tower~\cite{Kato2004}, the Skinner--Urban theorem on the cyclotomic main conjecture in its stated range~\cite{SkinnerUrban2014}, and the theorem of Bhargava, Skinner, and Zhang that a majority of elliptic curves over~\(\Q\) satisfy the \(\BSD\) rank conjecture~\cite{BhargavaSkinnerZhang2014}, each cleared a part of the picture without bringing the full conjecture within reach. In 2000, the Clay Mathematics Institute included the Birch and Swinnerton-Dyer conjecture among its seven Millennium Prize Problems~\cite{ClayMillennium2000}.

Since the very formulation of the analytic rank requires the analytic continuation of the \(L\)-function to the central point, two perspectives must be held apart in the analysis that follows. To calibrate the arithmetical complexity of the statements themselves, modularity is adopted as a formal convention supplying the analytic computation data from which the required Cauchy names are obtained. When the text turns to the proof strategies, this convention is carefully unpacked, and the Taylor--Wiles architecture is approached as a foundational dependency.

The text isolates the cohomological and class-field-theoretic verification on which the patching argument depends. Theorem~\ref{thm:CodedPoitouTateFromBrauerCoherence} verifies supplied finite Poitou--Tate data after adequate cohomology models have been provided. Corollary~\ref{cor:WilesGreenbergFormulaACA} additionally uses supplied global and local Euler-characteristic certificates. These results do not construct the required arithmetic inputs from the Brauer-coherence package \(\mathsf{BCoh}(\mathscr D)\) of Definition~\ref{def:BrauerCoherencePackage}. That construction remains the open verification burden formulated in Objective~\ref{q:BrauerCoherenceACA}. The algebraic passage to patched freeness is then set out in Proposition~\ref{prop:ConditionalPatchingReduction}, relative to the listed local algebra and patching-interface data, including completeness, the fiber comparison, quotient comparisons, and limit-level regularity. The proposition verifies the deduction from those hypotheses. Their production by the arithmetic construction lies outside it, and Observation~\ref{obs:HomologicalLayerOrdinal} treats the strength of the homological layer itself.

The proof-theoretic cost of the patching method is thus conditional on several distinct inputs. If the required arithmetic duality certificates are constructed and verified in \(\ACA\), then that cohomological and class-field-theoretic input has no further cost beyond arithmetical comprehension. The local deformation conditions, Hecke-module comparisons, selection procedures, and local algebra would still require their own internal proofs. A verification over \(\ATR\), \(\Pi^1_1\)-comprehension, or a stronger system would provide an upper bound for the chosen route. It would give no exact lower bound for patching. An exact lower bound would require a reversal for the relevant interface or its arithmetic restriction. We do not prove such a verification or reversal. We isolate the dependencies.

At the time of writing, the \(\BSD\) conjecture remains an open problem. The analysis offered here is therefore prospective. It maps the formal obligations inherited by future approaches that retain the proof interfaces of the existing partial results.

\chapter{The Birch and Swinnerton-Dyer Conjecture}\label{sec:BSD}

\section{Statement of the conjecture}
\label{subsec:BSDStatement}

Let \(E\) be an elliptic curve defined over~\(\Q\). The Hasse--Weil \(L\)-function of \(E\) is defined, for \(\operatorname{Re}(s)\) sufficiently large, by an Euler product
\[
  L(E,s)
  =
  \prod_p L_p(E,s)^{-1}.
\]
The local factors are determined by the reductions of~\(E\) at the rational primes.

The Birch and Swinnerton-Dyer conjecture, in its complete form over \(\Q\), advances three assertions~\cite{BirchSwinnertonDyer1965, SilvermanAEC2009}.

The first is the \textit{rank equality}. One expects that the analytic rank
\[
  r_{\mathrm{an}}(E/\Q)
  \coloneqq
  \operatorname{ord}_{s=1} L(E,s)
\]
coincides with the algebraic rank
\[
  r_{\mathrm{al}}(E/\Q)
  \coloneqq
  \operatorname{rank}_\Z E(\Q).
\]

The second is the finiteness of the \textit{Tate--Shafarevich group}, namely the assertion that
\[
  \Sha(E/\Q)
  \coloneqq
  \ker\!\Bigl(H^1(\Q,E)\longrightarrow \prod_v H^1(\Q_v,E)\Bigr)
\]
is finite.

The third assertion is the \textit{leading-term identity}. Writing \(r=r_{\mathrm{an}}(E/\Q)\), one has, under the standard normalizations over~\(\Q\),
\begin{equation}\label{eq:BSDLeadingTerm}
  \frac{L^{(r)}(E,1)}{r!}
  =
  \frac{\#\Sha(E/\Q)\cdot \Omega_E\cdot R_E
        \cdot \prod_p c_p(E)}
       {\bigl(\#E(\Q)_{\mathrm{tors}}\bigr)^2}.
\end{equation}
The product over primes is finite, since \(c_p(E)=1\) at every prime of good reduction, so only the finitely many primes dividing the conductor contribute. Here \(\omega_E\) is a N\'eron differential on a global minimal model, and the real period is
\[
  \Omega_E=\int_{E(\R)}|\omega_E|.
\]
The integral includes every connected component of \(E(\R)\). If \(\Omega_E^+\) denotes the integral over the identity component, then \(\Omega_E=\#\pi_0(E(\R))\,\Omega_E^+\). This convention is used in the period computation certificates below. The quantity \(R_E\) is the N\'eron--Tate regulator, \(c_p(E)\) is the Tamagawa number at~\(p\), and \(E(\Q)_{\mathrm{tors}}\) is the rational torsion subgroup.

All later normal forms in this paper are stated for elliptic curves over~\(\Q\). The more general number-field form of the conjecture requires additional normalization data for periods, regulators, Tamagawa factors, and measures. Those data are not used in the formal analysis below.

\begin{remark}[Dependent choice and iterated selection]
\label{rem:DependentChoice}

Sequential selection occurs in the construction of norm-compatible cohomology classes, auxiliary primes, and analytic approximation data. For a total arithmetical relation on natural-number codes, with fixed set parameters, \(\ACA\) forms the least-witness map and constructs the resulting sequence by recursion on~\(\N\). This applies to finite-level objects once their existence and compatibility conditions have been put in that form. Selection of completed names or other set-valued witnesses calls for a separate existence argument, and recursion along arbitrary coded well-orderings has its own calibration. No increase to~\(\ATR\) or~\(\PiCA\) is proved here.

The task is therefore to follow the finite-level selection relations. If they remain arithmetical after the cohomological objects have been coded, then the iteration itself should stay within~\(\ACA\), and any extra cost belongs to the higher-order coherence data. Example~\ref{ex:KolyvaginPrimeSelection} gives one finite-level selection relation of this form, and it shows where the existence theorem enters. The relation itself is decidable at a finite level, while the proof that a prime satisfying it exists is the Chebotarev input of Objective~\ref{q:Chebotarev}.
\end{remark}

\begin{example}[Auxiliary-prime selection as an arithmetical relation]
\label{ex:KolyvaginPrimeSelection}
Fix a coded elliptic curve~\(E/\Q\), an imaginary quadratic field \(\mathcal K\), a prime~\(p\), and a finite stage~\(m\). Suppose also that a finite Galois extension
\[
  F_m/\Q
\]
has been supplied, through which the relevant mod~\(p^m\) Galois data and local cohomology data factor. Let
\[
  G_m=\operatorname{Gal}(F_m/\Q)
\]
and let \(C_m\subseteq G_m\) be a prescribed conjugacy class.

At the level of codes, a typical finite-stage Kolyvagin prime-selection relation asks whether a rational prime~\(\ell\) satisfies the following finite list:
\begin{enumerate}[label=\textup{(\roman*)}]
\item \(\ell\nmid N_EpD_{\mathcal K}\), the curve \(E\) has good reduction at~\(\ell\), and \(\ell\) is unramified in~\(F_m\).
\item \(\ell\) is inert in~\(\mathcal K\).
\item
\[
  a_\ell(E)\equiv 0 \pmod{p^m}
  \qquad\text{and}\qquad
  \ell+1\equiv 0 \pmod{p^m}.
\]
\item the Frobenius element at~\(\ell\) in~\(G_m\) lies in~\(C_m\).
\item the relevant finite local cohomology condition at~\(\ell\) is
satisfied in the coded cochain tables.
\end{enumerate}

For a fixed~\(\ell\), each test is finite. Primality and congruence tests are elementary. The integer~\(a_\ell(E)\) is obtained by point-counting over~\(\mathbb F_\ell\). Inertness and the Frobenius condition are read from factorization modulo~\(\ell\) in the finite Galois data. The local cohomology clause is a finite computation in cochain tables. Hence the predicate
\[
  \mathsf{KolPrime}(E,\mathcal K,p,m,F_m,C_m,\ell)
\]
is~\(\Delta^0_1\) in the displayed codes.

The assertion that a suitable prime exists is therefore \(\Sigma^0_1\). Its arithmetic proof must establish that the prescribed conditions are compatible. In a Chebotarev argument, the finite extension is enlarged as required so that the conditions are represented by a non-empty conjugacy-stable subset of its Galois group. Chebotarev then supplies primes outside the finite excluded set. If the chosen subsystem proves this existence assertion for every admissible stage input, then least-prime search constructs the successive choices. An effective bound additionally gives a finite search range. The example isolates the verification predicate, while the compatibility and existence assertions remain arithmetic inputs.
\end{example}

\section{Principal partial results}
\label{subsec:BSDPartialResults}

Every elliptic curve over $\Q$ is modular by the results of~\cite{Wiles1995Modular, TaylorWiles1995, BCDT2001}. The analytic continuation of $L(E/\Q, s)$ to all of $\C$ and the functional equation follow from this modularity.

In the Heegner rank-one case, the Gross--Zagier formula~\cite[\S I.6]{GrossZagier1986} furnishes a Heegner point of infinite order whose N\'eron--Tate height is proportional to $L'(E/K, 1)$. The theorem of Kolyvagin~\cite[\S 3, Theorem~1]{Kolyvagin1990} further establishes that the Mordell--Weil group has rank one and that $\Sha(E/K)$ is finite.

The Skinner--Urban theorem on the cyclotomic Iwasawa main conjecture provides the reverse divisibility, and under its stated hypotheses gives the main conjecture for many elliptic curves over~\(\Q\) with good ordinary reduction at~\(p\) and irreducible residual representation~\cite[Theorems~3.6.4 and~3.6.9]{SkinnerUrban2014}. This result supplies an Iwasawa-theoretic bridge between the analytic and algebraic sides in the cases to which its hypotheses apply. The \(p\)-parity theorem of Dokchitser and Dokchitser~\cite{Dokchitser2010} gives, for every elliptic curve over~\(\Q\) and every prime~\(p\), the congruence of the \(\Z_p\)-corank of \(\operatorname{Sel}_{p^\infty}(E/\Q)\) with the analytic rank modulo two. If \(\Sha(E/\Q)[p^\infty]\) is finite, then that corank is the Mordell--Weil rank, and the parities of the analytic and algebraic ranks then coincide. The theorem of Serre~\cite{Serre1972} guarantees that for a non-CM elliptic curve, the residual representation \(\bar\rho_{E,\ell}\) is surjective for all but finitely many primes~\(\ell\).

Each of these results was proved within the framework of $\ZFC$, and some of the presentations pass through categorical apparatus, with the older language of Grothendieck universes in the background of \'etale cohomology. Chapter~\ref{sec:EtaleCohomology} takes up that apparatus.

\chapter{Expressibility within Second-Order Arithmetic}
\label{sec:ArithmeticFormulation}

A convention governs the normal forms below.

\begin{convention}[Modularity convention]
\label{conv:ModularityConvention}
Throughout Chapter~\ref{sec:ArithmeticFormulation}, and in all later normal forms that use central derivatives, modularity of elliptic curves over~\(\Q\) is treated as a precondition for coding the real numbers
\[
  L^{(k)}(E,1).
\]
Thus the modular form attached to~\(E\) supplies the analytic continuation, the functional equation, and the effective Cauchy names for the central derivatives.
\end{convention}

Under this convention, the fixed-curve rank equality is \(\Pi^0_2\), as proved in Proposition~\ref{prop:RankEqualityArithmeticComplexity}. If analytic continuation is made part of the statement, then one must add either a code for the relevant modular form or an effective continuation certificate in the sense of Definition~\ref{def:EffectiveContinuationCertificate}. The results in this chapter keep these tasks separate.

\section{Subsystems of second-order arithmetic}
\label{subsec:SubsystemsSOA}

The framework for the present investigation is provided by the reverse mathematics programme~\cite{Simpson2009Subsystems}. One works within the language of second-order arithmetic, which has two sorts of variables: number variables ranging over $\N$ and set variables ranging over subsets of $\N$. The principal subsystems, arranged in ascending strength, are $\RCA$, $\WKL$, $\ACA$, $\ATR$, and $\PiCA$.

The base system $\RCA$ provides recursive comprehension and $\Sigma^0_1$ induction. The system $\WKL$ extends $\RCA$ by the assertion that every infinite binary tree has an infinite path -- a compactness principle equivalent, over $\RCA$, to the Heine--Borel theorem for $[0,1]$ and to the existence of prime ideals in countable commutative rings.

The system $\ACA$ permits the formation of any subset of $\N$ definable by an arithmetical formula, that is, by a formula whose quantifiers range only over natural numbers. Its proof-theoretic ordinal is~$\varepsilon_0$, and it is conservative over Peano arithmetic~$\PA$ for arithmetical sentences \cite[Corollary~IX.1.6]{Simpson2009Subsystems}. Every sentence of the first-order language of arithmetic that is provable in~$\ACA$ is therefore provable in~$\PA$.

This conservation theorem is the one used in the present paper, and it applies to the parameter-free arithmetical conclusions considered here. If \(\ACA\) proves one of the fixed-curve forms of the $\BSD$ conjecture of Theorem~\ref{thm:FixedCurveBSDNormalForms}, with its computation and adequacy hypotheses discharged, then $\PA$ proves the same arithmetical sentence. The witnessed full form, of complexity \(\Sigma^0_3\), and the uniform arithmetical formulation fall under the same conservation. A derivation relative to supplied packages retains those hypotheses until they have been discharged. This observation concerns the arithmetical conclusions. It does not lower the proof-theoretic cost of the published strategies that pass through second-order or set-theoretic machinery.

Above $\ACA$ lies $\ATR$, which admits transfinite recursion along countable well-orderings and possesses ordinal $\Gamma_0$. Above this lies $\PiCA$, with ordinal $\psi_0(\Omega_\omega)$, and then the full system $\mathsf{Z}_2$ of second-order arithmetic.

The published arithmetic developments considered here admit an ambient formulation in~$\ZFC$ after universe elimination, and that formulation is a set-theoretic upper bound for them. The present analysis asks how much of their proof apparatus may be reconstructed inside the subsystems just named.

\section{Coding elliptic curves and their invariants}
\label{subsec:CodingEllipticCurves}

An elliptic curve $E$ over $\Q$ may be presented by a Weierstrass equation
\[
  y^2 + a_1 xy + a_3 y = x^3 + a_2 x^2 + a_4 x + a_6
\]
with coefficients $a_1, \ldots, a_6 \in \Q$. Since every rational number admits a unique representation as a pair of coprime integers with positive denominator, the curve $E$ is encoded by a finite tuple of integers. Within $\RCA$, this tuple is a number-theoretic object, and the basic operations -- computing the discriminant $\Delta$, the $j$-invariant, the group law on $E(\Q)$ -- are given by primitive recursive operations on the code.

The conductor \(N_E\) is determined by the local reduction types at each prime. Each local reduction type is computed by Tate's algorithm~\cite{SilvermanAEC2009}. In the use made here, the local computation is treated through its finite transcript, consisting of the valuation tests and coordinate changes performed at the relevant prime. Thus Proposition~\ref{prop:CodingWithinRCA} uses termination at this finite-transcript level, and no optimized uniform bound on the number of local steps is claimed.

\begin{definition}[Torsion table code]
\label{def:TorsionTableCode}
Let \(E/\Q\) be given by a Weierstrass equation. A \emph{torsion table code} for \(E\) is a finite record
\[
  \mathscr T=(T_1,\ldots,T_h,+_{\mathscr T},0_{\mathscr T})
\]
with the following data:
\begin{enumerate}[label=\textup{(\roman*)}]
\item \(h\geq 1\), each \(T_i\) is a rational point on \(E\), the points \(T_1,\ldots,T_h\) are pairwise distinct, and one of them is the point at infinity.

\item \(+_{\mathscr T}\) is a finite abelian group table on these \(h\) points, with identity \(0_{\mathscr T}=O_E\), checked against the group law on \(E(\Q)\).

\item for each \(T_i\), the record gives a positive integer \(m_i\)
such that
\[
  [m_i]T_i=O_E.
\]

\item the list is complete for rational torsion, in the arithmetical
sense that
\[
  \forall P\,\forall m\,
  \Bigl(
    P\in E(\Q)\wedge m>0\wedge [m]P=O_E
    \rightarrow
    \exists i\,
    \bigl(1\le i\le h\wedge P=T_i\bigr)
  \Bigr).
\]
\end{enumerate}
We write
\[
  \mathsf{TorsTable}(E,\mathscr T)
\]
for the conjunction of these clauses.

The first three clauses are finite checks in the curve code and the displayed table. The final clause is arithmetical. It asserts, using a bounded existential quantifier over the finite list coded by \(\mathscr T\), that every rational torsion point occurs in the table. Its two leading quantifiers are unbounded, so the clause is \(\Pi^0_1\) in the form written here, and the definition keeps it in that form. Remark~\ref{rem:TorsionCompletenessSearch} shows that for a fixed curve the clause is equivalent to a bounded check over a computed candidate list, and that equivalence rests upon the theorem of Nagell and Lutz, which is held apart from the definition. In the later finite certificate formulas, an occurrence of \(E(\Q)_{\mathrm{tors}}\) is read through a fixed supplied torsion table code satisfying \(\mathsf{TorsTable}(E,\mathscr T)\), unless a separate formalization of the rational-torsion algorithm has been given.
\end{definition}
\begin{proposition}[Coding within \(\RCA\)]
\label{prop:CodingWithinRCA}
Let \(E/\Q\) be a fixed elliptic curve presented by a Weierstrass equation. For the local calculations, first pass by a rational change of variables to an integral Weierstrass equation, retaining the change and its inverse in the finite data, and write \(\Delta\) for the discriminant of this integral equation. The following data are represented by explicit finite procedures, and their finite transcripts are verified in~\(\RCA\): the discriminant \(\Delta\), the \(j\)-invariant, the finite set of bad primes, the local Tate-algorithm transcripts at the primes dividing \(\Delta\), the conductor \(N_E\), the local Tamagawa numbers \(c_p\), and the Euler factors
\[
  a_p=p+1-\#E(\mathbb F_p)
\]
for each prime \(p\) of good reduction, computed from a smooth reduction of a local minimal equation.

Equality of rational points is a bounded check. A point is coded by normalized projective integer coordinates, and two codes name the same point exactly when the coordinate triples agree, so the group law and the equality relation on \(E(\Q)\) are \(\Delta^0_0\) in the codes. The matrix of the Mordell--Weil generation clause of Proposition~\ref{prop:ShaFiniteComplexity} carries no hidden search on that account. The torsion subgroup is used in this paper through a torsion table code in the sense of Definition~\ref{def:TorsionTableCode}. If such a code \(\mathscr T\) is supplied, then \(\RCA\) verifies its finite group table, its listed torsion orders, and all computations in the finite group represented by \(\mathscr T\). The completeness of the torsion list is the arithmetical clause in \(\mathsf{TorsTable}(E,\mathscr T)\). No formalization of Mazur's rational-torsion theorem is included in this proposition.
\end{proposition}

\begin{proof}
Clearing denominators by a rational change of variables gives the integral equation through a finite calculation on the input code. The discriminant is a polynomial expression in its coefficients, and the \(j\)-invariant is a rational expression in them, with the discriminant as denominator. The bad primes are among the prime divisors of this integral discriminant. At each prime dividing \(\Delta\), the local Tate-algorithm record consists of a finite list of valuation tests and coordinate changes, including those which give a local minimal equation. Once this transcript is displayed, \(\RCA\) checks the local reduction type, the local conductor exponent, and the local Tamagawa number by finite arithmetic.

For a prime \(p\nmid\Delta\), the integral equation has smooth reduction. For a prime \(p\mid\Delta\) at which \(E\) has good reduction, the integral equation need not be minimal at \(p\), and its reduction may be singular, so one uses the smooth equation supplied by the local transcript. In either case, the integer \(a_p\) is obtained by enumerating the finite set of pairs \((x,y)\in\mathbb F_p^2\) that satisfy that smooth equation, together with the point at infinity. This is a finite computation.

Now suppose that a torsion table code \(\mathscr T\) is supplied. The assertion that each listed point lies on \(E\), the entries of the addition table, and the identities \([m_i]T_i=O_E\) are finite calculations with rational numbers. Thus the finite part of \(\mathsf{TorsTable}(E,\mathscr T)\) is checked in~\(\RCA\). The completeness clause is an arithmetical assertion over rational point codes and positive integers. Hence the torsion computations used later are represented in the arithmetical framework once \(\mathscr T\) is fixed.
\end{proof}

\begin{remark}[Bounds in Tate's algorithm]
\label{rem:TateAlgorithmBounds}
Proposition~\ref{prop:CodingWithinRCA} operates at the \(\RCA\)-level of finite computation. Tate's algorithm terminates at each prime by a finite local analysis, and for a fixed curve the relevant primes are among the divisors of~\(\Delta\). The number of local steps is controlled by local valuation data that determine the reduction type and the conductor exponent.

For a fully formal proof in~\(\RCA\), one may take the standard local step bound in terms of \(v_p(\Delta)\) as part of the checked transcript, the algorithm and its termination being set out in Silverman~\cite[Ch.~IV, \S 9]{SilvermanATAEC1994} and in Tate's original account~\cite{Tate1975}. Since this bound is primitive recursive in the local valuation data, \(\RCA\) verifies the termination argument using only its \(\Sigma^0_1\)-induction. A sharper calibration would record an explicit primitive-recursive step bound, or a displayed transcript whose correctness is checked inside the base theory.
\end{remark}

\begin{remark}[The completeness clause has a finite search space]
\label{rem:TorsionCompletenessSearch}
The completeness clause of \(\mathsf{TorsTable}(E,\mathscr T)\) quantifies over all rational points. For a fixed curve, the theorem of Nagell and Lutz reduces it to a finite check. One first passes to an integral model \(y^2=x^3+Ax+B\), with \(A,B\in\Z\), by a rational coordinate change. Completing the square and the cube clears \(a_1,a_3\) and \(a_2\), and scaling by a common denominator \(d\) through \((x,y)\mapsto(d^2x,d^3y)\) brings the coefficients into \(\Z\); a factor \(2^43^6d^6\) suffices. The transformation is a finite calculation on the Weierstrass code, and it carries rational points to rational points in both directions. Every rational torsion point other than \(O_E\) has integer coordinates with \(y=0\) or \(y^2\) dividing the discriminant~\cite{Nagell1935,Lutz1937}, \cite[Ch.~VIII]{SilvermanAEC2009}. The admissible values of \(y\) form a finite list, and the integer roots of \(x^3+Ax+B-y^2\) are bounded by its coefficients. This gives a finite candidate set \(\mathcal C_E\), including \(O_E\), which contains every rational torsion point.

The candidate set may also contain points of infinite order. Put \(H=\#\mathcal C_E\). If a rational point \(P\) is torsion, then its cyclic subgroup is contained in \(\mathcal C_E\), and its order is at most \(H\). Consequently
\[
  P\in E(\Q)_{\mathrm{tors}}
  \quad\Longleftrightarrow\quad
  P\in\mathcal C_E\ \wedge\
  \exists m\,(1\leq m\leq H\ \wedge\ [m]P=O_E).
\]
The group law therefore identifies the torsion points among the candidates by finitely many calculations. Completeness of a supplied torsion table is equivalent to containment of this computed torsion list in the table, after transport to the original model.

The reduction uses the theorem of Nagell and Lutz. The normal forms retain torsion completeness as a hypothesis so that their quantifier calculations stand independently of an internal proof of that theorem. The classification of the groups that occur over \(\Q\) is used nowhere in this paper.
\end{remark}

\section{Computability of \texorpdfstring{\(L\)}{L}-values and the role of error bounds}
\label{subsec:ComputabilityLValues}

The \(L\)-function \(L(E/\Q, s)\) is defined by an Euler product that converges absolutely for \(\operatorname{Re}(s) > 3/2\). At the central point \(s = 1\), the Euler product is defined solely by continuation, and the value must instead be drawn from the analytic extension granted by the modularity theorem.

For a modular elliptic curve \(E/\Q\) with associated weight-two newform \(f = \sum a_n q^n\), the \(L\)-function coincides with the Hecke \(L\)-function \(L(f, s) = \sum_{n=1}^{\infty} a_n n^{-s}\). The functional equation provides rapidly convergent expressions for the central derivatives \(L^{(k)}(E,1)\), uniformly in \(k\), in terms of the coefficients \(a_n\).

With \(N=N_E\), we use the normalization
\[
  \Lambda(E,s)=N^{s/2}(2\pi)^{-s}\Gamma(s)L(E,s).
\]
For \(f(z)=\sum_{n\geq 1}a_n e^{2\pi i n z}\), the Mellin formula is
\[
  (2\pi)^{-s}\Gamma(s)L(E,s)
  =
  \int_0^\infty f(iy)\,y^{s-1}\,dy.
\]
Equivalently, after rescaling the Mellin variable,
\[
  \Lambda(E,s)
  =
  \int_0^\infty f(i y/\sqrt N)\,y^{s-1}\,dy.
\]
This is the standard normalization used by Dokchitser~\cite[\S 3]{Dokchitser2004}.

The functional equation \(\Lambda(E, s) = w\, \Lambda(E, 2-s)\), with \(w = \pm 1\), then yields the required rapidly convergent central expansions.

\begin{definition}[Central Mellin computation data]
\label{def:CentralMellinComputationData}
Let \(E/\Q\) be a modular elliptic curve, and let
\[
  f_E(z)=\sum_{m\geq 1} a_m e^{2\pi i m z}
\]
be the associated weight-two newform of level \(N=N_E\). A \emph{central Mellin computation datum} for \(E\) consists of the following data:
\begin{enumerate}[label=\textup{(\roman*)}]
\item the integer \(N\) and the sign \(w=\pm 1\) in the completed
functional equation
\[
  \Lambda(E,s)=w\,\Lambda(E,2-s).
\]

\item a recursive procedure which, given \(m\), returns the integer
\(a_m\).

\item integers \(A\geq 0\) and \(C_E>0\) such that
\[
  |a_m|\leq C_E m^A
  \qquad (m\geq 1).
\]

\item a rational number \(b>0\) such that
\[
  b<\frac{2\pi}{\sqrt N}.
\]
This \(b\) is a fixed rational lower approximation to \(2\pi/\sqrt N\). It supplies the exponential rate in the tail estimates of Proposition~\ref{prop:ComputabilityLValues} and is not recomputed there.

\item the split Mellin identity, valid near \(s=1\),
\[
  \Lambda(E,s)
  =
  \int_1^\infty
  f_E(i y/\sqrt N)
  \bigl(y^{s-1}+w y^{1-s}\bigr)\,dy.
\]
Here \(w\in\{1,-1\}\) is the root number, that is, the sign in the functional equation \(\Lambda(E,s)=w\,\Lambda(E,2-s)\), in the normalization of Dokchitser~\cite[\S 3]{Dokchitser2004}.
\end{enumerate}
The modularity convention of Convention~\ref{conv:ModularityConvention} is used in this paper precisely to supply this datum. The coefficient-growth bound in \textup{(iii)} follows, for modular elliptic curves, from the Hasse bound and Hecke multiplicativity, with the finitely many bad Euler factors treated separately \cite{SilvermanAEC2009,DiamondShurman2005}. The Mellin identity and the functional equation are the analytic input supplied by modularity \cite[\S 3]{Dokchitser2004}.
\end{definition}

\begin{lemma}[Equality for fast Cauchy names]
\label{lem:FastCauchyEqualityPiOne}
Work in \(\RCA\). Let
\[
  x=(q_n)_{n\in\N}
  \qquad\text{and}\qquad
  y=(r_n)_{n\in\N}
\]
be fast Cauchy names for real numbers, with
\[
  |x-q_n|\leq 2^{-n}
  \qquad\text{and}\qquad
  |y-r_n|\leq 2^{-n}.
\]
Then equality of the represented real numbers is expressed by the \(\Pi^0_1\) formula
\[
  x=y
  \quad\Longleftrightarrow\quad
  \forall n\,
  |q_{n+2}-r_{n+2}|\leq 2^{-n}.
\]
Consequently, non-equality is expressed by a \(\Sigma^0_1\) formula.

The shift by two indices is a matter of convention. Simpson states the equality condition as \(|q_k-r_k|\leq 2^{-k+1}\)~\cite[\S II.4, following Definition~II.4.4]{Simpson2009Subsystems}. The displayed form is equivalent to that one, each implying the other for fast Cauchy sequences, although the constants in the two inequalities do not agree term by term.
\end{lemma}

\begin{proof}
If \(x=y\), then
\[
  |q_{n+2}-r_{n+2}|
  \leq |q_{n+2}-x|+|y-r_{n+2}|
  \leq 2^{-(n+2)}+2^{-(n+2)}
  \leq 2^{-n}.
\]
Conversely, suppose that the displayed \(\Pi^0_1\) condition holds. Then
\[
  |x-y|
  \leq |x-q_{n+2}|+|q_{n+2}-r_{n+2}|+|r_{n+2}-y|
  \leq 2^{-(n+2)}+2^{-n}+2^{-(n+2)}
\]
for every \(n\). The right hand side tends to zero, hence \(x=y\).

If \(x\neq y\), then choose \(n\) such that
\[
  2^{-n}+2^{-(n+1)}<|x-y|.
\]
The two approximations satisfy \(|x-q_{n+2}|\leq 2^{-(n+2)}\) and \(|y-r_{n+2}|\leq 2^{-(n+2)}\), so
\[
  |q_{n+2}-r_{n+2}|
  \geq |x-y|-2^{-(n+1)}
  >2^{-n}.
\]
So non-equality is witnessed by one natural number.
\end{proof}

\begin{lemma}[Elementary exponential tails]
\label{lem:ElementaryExponentialTails}
Over \(\RCA\), the following estimates are provable. For every rational \(\theta>0\), every \(r\in\N\), and every integer \(X\geq 0\),
\[
  \int_X^\infty y^r e^{-\theta y}\,dy
  \leq
  r!\,2^{r+1}\theta^{-(r+1)}e^{-\theta X/2}.
\]
For every \(A\in\N\) and every \(M\in\N\),
\[
  \sum_{m>M} m^A e^{-\theta m}
  \leq
  A!\left(\frac{2}{\theta}\right)^A
  \frac{e^{-\theta(M+1)/2}}{1-e^{-\theta/2}}.
\]
\end{lemma}

\begin{proof}
The elementary inequality
\[
  y^r\leq r!\left(\frac{2}{\theta}\right)^r e^{\theta y/2}
\]
follows from the power series for the exponential, since
\[
  e^{\theta y/2}\geq \frac{(\theta y/2)^r}{r!}.
\]
Multiplying by \(e^{-\theta y}\) and integrating gives
\[
  \int_X^\infty y^r e^{-\theta y}\,dy
  \leq
  r!\left(\frac{2}{\theta}\right)^r
  \int_X^\infty e^{-\theta y/2}\,dy
\]
which is the first displayed bound.

The second estimate applies the same inequality with \(r=A\) and \(y=m\), so that \(m^Ae^{-\theta m}\leq A!(2/\theta)^Ae^{-\theta m/2}\), followed by the geometric series
\[
  \sum_{m>M} e^{-\theta m/2}
  =
  \frac{e^{-\theta(M+1)/2}}{1-e^{-\theta/2}}.
\]
All comparisons are comparisons of rational approximations to elementary fast Cauchy names. This is formalized in \(\RCA\), using the standard coding of real numbers by fast Cauchy sequences \cite[Ch.~II]{Simpson2009Subsystems}.
\end{proof}

\begin{lemma}[Compact elementary integration]
\label{lem:CompactElementaryIntegration}
Over \(\RCA\), the following operation is uniform. Given integers \(M,j,Y\) with \(Y\geq 1\), the finite sum
\[
  F_{M,j,Y}(y)
  =
  \sum_{m=1}^{M}
  a_m e^{-(2\pi m/\sqrt N)y}
  \bigl((\log y)^j+w(-\log y)^j\bigr)
  \qquad (1\leq y\leq Y)
\]
has a fast Cauchy name for its Riemann integral
\[
  \int_1^Y F_{M,j,Y}(y)\,dy
\]
uniformly in \(M,j,Y\).
\end{lemma}

\begin{proof}
On the compact interval \([1,Y]\), the maps
\[
  y\longmapsto e^{-(2\pi m/\sqrt N)y}
  \qquad\text{and}\qquad
  y\longmapsto (\log y)^j
\]
have explicit moduli of uniform continuity obtained from the power series for \(\exp\) and \(\log\), together with elementary derivative bounds on \([1,Y]\). Finite sums and products of maps with displayed moduli again have displayed moduli. Hence \(F_{M,j,Y}\) has a recursive modulus of uniform continuity and a recursive bound.

Choose a rational upper bound \(L\) for the absolute value of the derivative of \(F_{M,j,Y}\) on \([1,Y]\), using the elementary bounds just described. For a requested error \(\varepsilon=2^{-n}\) and \(Y>1\), choose a uniform rational mesh of width \(\delta\) with \((Y-1)L\delta<\varepsilon/2\). Approximate each value at a sampling point by a rational with error less than \(\varepsilon/(2(Y-1))\). The resulting rational Riemann sum has quadrature error less than \(\varepsilon/2\) and evaluation error less than \(\varepsilon/2\). For \(Y=1\), the integral is zero. These choices give rational approximations with error less than \(2^{-n}\), uniformly in the supplied data, and the construction is formalizable in \(\RCA\) \cite[Ch.~II]{Simpson2009Subsystems}.
\end{proof}

\begin{lemma}[The gamma factor at the central point]
\label{lem:GammaFactorCentralFast}
Work in~\(\RCA\). Fix a positive integer~\(N\), and put
\[
  G_E(s)=N^{s/2}(2\pi)^{-s}\Gamma(s).
\]
Let \(z=s-1\), and write \([z^j]F(z)\) for the coefficient of \(z^j\) in a power series \(F\). There are uniform algorithms which, given \(j,n\in\N\), produce rational numbers \(g_{j,n}\) and \(h_{j,n}\) such that
\[
  \left|
    [z^j]\,G_E(1+z)-g_{j,n}
  \right|
  <2^{-n}
\]
and
\[
  \left|
    [z^j]\,G_E(1+z)^{-1}-h_{j,n}
  \right|
  <2^{-n}.
\]
Moreover, these algorithms provide fast Cauchy names for the Taylor coefficients of \(G_E(s)\) and \(G_E(s)^{-1}\) at \(s=1\), uniformly in the coefficient order. They also provide a positive rational lower bound for \(G_E(1)\). All constructions are formalizable in~\(\RCA\).
\end{lemma}

\begin{proof}
We work on the rational disk
\[
  |z|\leq \frac14.
\]
The constants \(\pi\), \(\log N\), and \(\log(2\pi)\) have the standard fast Cauchy names in~\(\RCA\). The exponential series has a primitive-recursive remainder bound on every rational disk. Hence the Taylor coefficients of
\[
  N^{-z/2}(2\pi)^z
\]
and of its reciprocal have fast Cauchy names, uniformly in the order of the coefficient.

It remains to treat the gamma factor. We use the Weierstrass product
\[
  \frac{1}{\Gamma(1+z)}
  =
  e^{\gamma z}
  \prod_{m=1}^{\infty}
  \left(1+\frac{z}{m}\right)e^{-z/m}
\]
on \(|z|\leq 1/4\). The Euler constant has a fast Cauchy name from
\[
  \gamma=\lim_{M\to\infty}(H_M-\log M)
\]
with the elementary estimate
\[
  0<
  H_M-\log M-\gamma
  <\frac{1}{M}.
\]
For the infinite product, take logarithms. The tail after \(M\) is bounded on \(|z|\leq 1/4\) by
\[
\begin{aligned}
\sum_{m>M}
\left|
  \log\left(1+\frac{z}{m}\right)-\frac{z}{m}
\right|
&\leq
\sum_{m>M}\sum_{r\geq 2}\frac{|z|^r}{r m^r}  \\
&\leq
\frac{4}{3}|z|^2\sum_{m>M}\frac{1}{m^2}  \\
&\leq
\frac{1}{12M}.
\end{aligned}
\]
Thus the logarithm of the product has an effective uniform Cauchy modulus on the disk. Exponentiating its truncated Taylor expansion gives fast Cauchy names for the coefficients of
\[
  \frac{1}{\Gamma(1+z)}
\]
uniformly in the coefficient order. The coefficient error is obtained by the Cauchy estimate on the rational circle \(|z|=1/4\), together with the displayed uniform tail bound. This use of Cauchy estimates is the elementary compact complex analysis available in~\(\RCA\) for explicit power series with displayed moduli.

Now
\[
  G_E(1+z)^{-1}
  =
  N^{-(1+z)/2}(2\pi)^{1+z}\frac{1}{\Gamma(1+z)}.
\]
The coefficient of \(z^j\) in this product is a finite Cauchy product of the first \(j+1\) coefficients of the three factors. Finite sums and products of fast Cauchy names are formalized in~\(\RCA\), so this gives the coefficients of \(G_E(1+z)^{-1}\).

The constant term is
\[
  G_E(1)=\frac{\sqrt N}{2\pi}.
\]
It is positive. A rational upper approximation to \(2\pi\), together with the inequality \(\sqrt N\geq 1\), gives a positive rational lower bound for \(G_E(1)\). Its reciprocal \(2\pi/\sqrt N\) satisfies \(2\pi/\sqrt N>1/N\), since \(2\pi N>\sqrt N\) for \(N\geq 1\), so the constant term of \(G_E(1+z)^{-1}\) is bounded away from zero by an explicit rational. Formal reciprocal formation for power series with a non-zero constant term is recursive in the requested initial segment of coefficients. Applying this operation to \(G_E(1+z)^{-1}\) gives the Taylor coefficients of \(G_E(1+z)\).

All estimates above are rational estimates on fast Cauchy names or finite formal power-series operations. Hence the construction is formalizable in~\(\RCA\), uniformly in \(j\) and \(n\).
\end{proof}

\begin{proposition}[Computability of central derivatives]
\label{prop:ComputabilityLValues}
Let \(E/\Q\) be a modular elliptic curve, and suppose that the central Mellin computation datum of Definition~\ref{def:CentralMellinComputationData} is supplied by the modularity convention. Then, relative to this datum, for each \(k\in\N\), the central derivative \(L^{(k)}(E,1)\) is a computable real number, uniformly in~\(k\). More precisely, there is an algorithm which, given \(k,n\in\N\), produces a rational number \(q_{k,n}\) satisfying
\[
  |L^{(k)}(E,1)-q_{k,n}|<2^{-n}.
\]
Relative to the central Mellin computation datum, this construction is formalizable in \(\RCA\). Consequently, the use made of this construction in the present paper is formalizable in \(\ACA\).

For the fast Cauchy names produced by this construction, the statement
\[
  L^{(k)}(E,1)=0
\]
is a \(\Pi^0_1\) sentence of arithmetic and the statement
\[
  L^{(k)}(E,1)\neq 0
\]
is a \(\Sigma^0_1\) one, both uniformly in \(k\).

This is a computation theorem relative to the central Mellin computation datum. It does not assert that \(\RCA\), or \(\ACA\), produces that datum from the Weierstrass equation. The production of the datum is exactly the modularity input fixed in Convention~\ref{conv:ModularityConvention}, or else an effective modular-form certificate in the sense of Definition~\ref{def:ModularFormCertificate}.
\end{proposition}

\begin{proof}
We first compute the central derivatives of the completed \(L\)-function. Put
\[
  \beta=\frac{2\pi}{\sqrt N}.
\]
For \(j\in\N\), the split Mellin identity gives
\[
  \Lambda^{(j)}(E,1)
  =
  \int_1^\infty
  f_E(i y/\sqrt N)
  \bigl((\log y)^j+w(-\log y)^j\bigr)\,dy.
\]
The identity is the analytic input supplied by modularity. The formal work is to give a fast Cauchy name for the right hand side.

Let \(A,C_E,b\) be as in Definition~\ref{def:CentralMellinComputationData}. For \(y\geq 1\), the coefficient bound and Lemma~\ref{lem:ElementaryExponentialTails} give
\[
\begin{aligned}
  |f_E(i y/\sqrt N)|
  &\leq
  C_E\sum_{m\geq 1}m^A e^{-\beta m y}  \\
  &\leq
  D_{A,b} e^{-b y/2}
\end{aligned}
\]
where \(b\) is the constant of Definition~\ref{def:CentralMellinComputationData}\textup{(iv)}, so that \(b<2\pi/\sqrt N\), and where the passage to the last line first absorbs the polynomial factor, using \(m^A\leq A!\,(2/b)^A e^{bm/2}\) for \(m\geq 1\), which follows from the term of order \(A\) in the series for \(e^{bm/2}\). For \(y\geq 1\) one then has \(m^Ae^{-\beta my}\leq A!\,(2/b)^A e^{-by/2}e^{-b(m-1)/2}\), and the geometric series is summed by
\[
  \sum_{m\geq 1}e^{-b(m-1)/2}
  =
  \frac{1}{1-e^{-b/2}}.
\]
Here
\[
  D_{A,b}
  =
  C_E A!\left(\frac{2}{b}\right)^A
  \frac{1}{1-e^{-b/2}}.
\]
The constant \(D_{A,b}\) has rational upper approximations that are recursive in the displayed data.

Also, for \(y\geq 1\),
\[
  \bigl|(\log y)^j+w(-\log y)^j\bigr|
  \leq 2y^j.
\]
Therefore, for \(Y\geq 1\),
\[
\begin{aligned}
&\left|
  \int_Y^\infty
  f_E(i y/\sqrt N)
  \bigl((\log y)^j+w(-\log y)^j\bigr)\,dy
 \right|  \\
&\qquad\leq
  2D_{A,b}
  \int_Y^\infty y^j e^{-b y/2}\,dy  \\
&\qquad\leq
  2D_{A,b}\,
  j!\,2^{j+1}\left(\frac{b}{2}\right)^{-(j+1)}
  e^{-bY/4}.
\end{aligned}
\]
The right hand side tends effectively to zero. Hence, given \(j\) and \(n\), \(\RCA\) proves that an integer \(Y=Y(j,n)\) may be effectively found for which this tail is less than \(2^{-(n+3)}\).

For this fixed \(Y\), we truncate the Fourier expansion. On \([1,Y]\), again by Lemma~\ref{lem:ElementaryExponentialTails},
\[
\begin{aligned}
&\int_1^Y
  \sum_{m>M}
  |a_m|e^{-\beta my}
  \bigl|(\log y)^j+w(-\log y)^j\bigr|\,dy  \\
&\qquad\leq
  \frac{2C_EY^{j+1}}{j+1}
  \sum_{m>M}m^A e^{-bm}  \\
&\qquad\leq
  \frac{2C_EY^{j+1}}{j+1}
  A!\left(\frac{2}{b}\right)^A
  \frac{e^{-b(M+1)/2}}{1-e^{-b/2}}.
\end{aligned}
\]
This bound tends effectively to zero. Hence \(\RCA\) proves that an integer \(M=M(j,n,Y)\) may be effectively found for which the Fourier tail on \([1,Y]\) is less than \(2^{-(n+3)}\).

It remains to approximate the finite compact integral
\[
  \int_1^Y
  \sum_{m=1}^{M}
  a_m e^{-\beta my}
  \bigl((\log y)^j+w(-\log y)^j\bigr)\,dy.
\]
By Lemma~\ref{lem:CompactElementaryIntegration}, this integral has a fast Cauchy name, uniformly in \(M,j,Y\). Choose a rational approximation to it with error less than \(2^{-(n+3)}\).

The three errors just estimated are the tail in \(y\), the tail in the Fourier expansion, and the compact integration error, each less than \(2^{-(n+3)}\). The resulting rational number \(Q_{j,n}\) therefore satisfies
\[
  |\Lambda^{(j)}(E,1)-Q_{j,n}|<3\cdot 2^{-(n+3)}<2^{-n}.
\]
Thus the completed central derivatives have fast Cauchy names, uniformly in \(j\).

We now pass from \(\Lambda(E,s)\) to \(L(E,s)\). Write
\[
  \Lambda(E,s)=G_E(s)L(E,s)
  \qquad\text{where}\qquad
  G_E(s)=N^{s/2}(2\pi)^{-s}\Gamma(s).
\]
By Lemma~\ref{lem:GammaFactorCentralFast}, the Taylor coefficients at \(s=1\) of \(G_E(s)^{-1}\) have fast Cauchy names, uniformly in the order. The Taylor coefficient of order \(j\) of \(\Lambda(E,s)\) at \(s=1\) is \(\Lambda^{(j)}(E,1)/j!\), and hence has a fast Cauchy name uniformly in \(j\). For a fixed \(k\), the coefficient of \((s-1)^k\) in
\[
  L(E,s)=G_E(s)^{-1}\Lambda(E,s)
\]
is a finite Cauchy product of the first \(k+1\) Taylor coefficients of \(G_E(s)^{-1}\) and \(\Lambda(E,s)\). Finite sums and products of fast Cauchy names are constructed in \(\RCA\). Multiplying the coefficient by \(k!\) gives a fast Cauchy name for \(L^{(k)}(E,1)\).

The construction is uniform in \(k\) and \(n\), proving the computability assertion.

It remains only to record the arithmetical complexity assertions. For the fast Cauchy names just constructed, Lemma~\ref{lem:FastCauchyEqualityPiOne} shows that the assertion
\[
  L^{(k)}(E,1)=0
\]
is \(\Pi^0_1\), uniformly in \(k\). Its negation,
\[
  L^{(k)}(E,1)\neq 0
\]
is therefore \(\Sigma^0_1\), uniformly in \(k\). This proves the proposition.
\end{proof}

\begin{definition}[Period and height computation certificate]
\label{def:PeriodHeightComputationCertificate}
Let \(E/\Q\) be fixed, and let
\[
  \vec P=(P_1,\ldots,P_r)
\]
be a finite list of rational points. Fix procedures for the real period and for the N\'eron--Tate height pairing, together with their normalization conventions, as in \S\ref{subsec:RankEqualityArithmetic}. Assume that these procedures are total, and that their rational outputs approximate the indicated quantities within the prescribed error bounds, uniformly in the rational point inputs and in the requested precision. These correctness assertions belong to the computation hypotheses of this section.

A \emph{period and height computation certificate} for \((E,\vec P)\) is a finite code \(\mathscr H(E,\vec P)\) with the following data:
\begin{enumerate}[label=\textup{(\roman*)}]
\item the inputs to the fixed period procedure, the chosen period normalization, and the rational integration and tail parameters it requires.

\item for every pair \(P_i,P_j\), the inputs to the fixed height procedure, together with the local height transcripts at the finite places, the archimedean integration parameters, and the rational error bounds it requires.

\item finite transcripts showing that the displayed inputs conform to the standard local-height decomposition of the canonical height and to the chosen real-period normalization.
\end{enumerate}
The code describes an approximation procedure for \(\Omega_E\) and for each entry \(\langle P_i,P_j\rangle_{\mathrm{NT}}\). A fast Cauchy name is obtained by running that procedure through the requested precisions, and the name is not itself part of the finite code.

We write
\[
  \mathsf{PHCert}(E,\vec P,\mathscr H)
\]
for the assertion that the finite code has the prescribed format, uses the fixed procedures and normalization, and carries valid finite input transcripts. Each clause is then a finite computation on displayed rational data, so the predicate is decidable on the codes, and the complexity statements that read periods and regulators through it depend upon that decidability. Totality and correctness of the procedures stand among the hypotheses and lie outside this finite verification predicate, since a finite check on inputs settles neither property for an arbitrary program. This is a certificate-verification predicate. It does not assert that the period and height algorithms are formalized from the bare Weierstrass equation in the present paper.
\end{definition}

\begin{lemma}[Verification of period and height names]
\label{lem:PeriodHeightFastNames}
Work in \(\RCA\), with the totality and correctness hypotheses on the fixed procedures of Definition~\ref{def:PeriodHeightComputationCertificate}. If
\[
  \mathsf{PHCert}(E,\vec P,\mathscr H)
\]
holds, then the real period \(\Omega_E\), the height-pairing entries
\[
  \langle P_i,P_j\rangle_{\mathrm{NT}}
\]
and the determinant
\[
  D_E(\vec P)=\det\bigl(\langle P_i,P_j\rangle_{\mathrm{NT}}\bigr)_{i,j}
\]
have fast Cauchy names, uniformly in the supplied certificate. If \(\vec P\) is a basis modulo torsion, then \(D_E(\vec P)=R_E\).

Consequently, equality between any two real expressions built from these names and from the central derivative names of Proposition~\ref{prop:ComputabilityLValues} is a \(\Pi^0_1\) condition, and positivity is a \(\Sigma^0_1\) condition. Division is included whenever a rational bound away from zero has been supplied or obtained.
\end{lemma}

\begin{proof}
The totality hypothesis and recursive comprehension give the graphs of the fixed procedures on the inputs displayed in the certificate. Their error guarantees then give fast Cauchy names for the period and for every height-pairing entry. Finite sums, products, and determinants of fast Cauchy names are constructed in~\(\RCA\). Hence \(D_E(\vec P)\) has a fast Cauchy name, and it is the regulator when \(\vec P\) is a basis modulo torsion.

Equality of fast Cauchy names is \(\Pi^0_1\) by Lemma~\ref{lem:FastCauchyEqualityPiOne}. Positivity is witnessed by a rational approximation bounded away from zero, and is therefore \(\Sigma^0_1\). A rational bound away from zero permits the formation of a reciprocal with an explicit error estimate.
\end{proof}

\begin{remark}[The analytic floor and the first threshold]
\label{rem:AnalysisFloor}
Three analytic tasks should be kept apart. First, there are compactness theorems for arbitrary coded continuous maps, such as those in Proposition~\ref{prop:CompactnessBoundary}, whose strength is \(\WKL\). A particular computation on a compact interval may instead carry its own modulus of continuity and error bounds. With such data supplied, the integration procedure of Lemma~\ref{lem:CompactElementaryIntegration} is available in~\(\RCA\).

Second, there is the certified computation, for a fixed elliptic curve and each~\(k\), of a Cauchy name for \(L^{(k)}(E,1)\) with explicit error bounds. Proposition~\ref{prop:ComputabilityLValues} gives a stronger statement than is needed for the present paper. Relative to the central Mellin computation datum supplied by modularity, the construction of these Cauchy names is formalizable in~\(\RCA\). This paper keeps~\(\ACA\) as the ambient ceiling because the surrounding coefficient data, inverse systems, and arithmetical searches are elsewhere treated in~\(\ACA\).

Third, there are uniform analytic tasks across families of modular forms or elliptic curves. These include family-level continuation, uniform estimates for \(L\)-functions, zero-density arguments, and the analytic prerequisites of effective Chebotarev. The present paper does not prove that these tasks require~\(\ATR\), nor does it place them in~\(\ACA\). Their reverse-mathematical level remains open, with \(\ATR\) and \(\PiCA\) serving as candidates for further analysis.
\end{remark}

\begin{remark}[The role of modularity in computability]
\label{rem:ModularityInComputability}
The Cauchy names of Proposition~\ref{prop:ComputabilityLValues} use modularity, since the Euler product converges only on \(\operatorname{Re}(s)>3/2\) and the central point lies outside that range. With the attached newform in hand, the analytic continuation, the functional equation, and the truncation and tail estimates are arithmetical in the code of the curve, the derivative order, and the requested precision. The predicate \(L^{(k)}(E,1)=0\) is then \(\Pi^0_1\) and its negation \(\Sigma^0_1\).

A self-contained alternative augments the fixed-curve statement with an effective modular-form certificate in the sense of Definition~\ref{def:ModularFormCertificate}. Once this certificate is supplied, the analytic continuation, the functional equation, and the central derivative names are included in the arithmetical data. The added existential block gives a \(\Sigma^0_3\) upper bound for the rank equality, and this is absorbed by the \(\Sigma^0_3\) bound from the witnessed finiteness assertion for~\(\Sha\) when one passes to the full fixed-curve sentence.
\end{remark}

\section{The rank equality as a \texorpdfstring{$\Pi^0_2$}{Pi02} sentence}
\label{subsec:RankEqualityArithmetic}

The statement-level calculation uses fixed uniformly correct procedures for the central derivatives and the canonical height pairing. The central derivative procedure is supplied by Convention~\ref{conv:ModularityConvention}. For the height pairing, fix a total recursive procedure which, from a rational point tuple and a requested precision, gives a rational approximation to its height determinant with a certified error bound. The arithmetic basis of such procedures is developed by Cremona~\cite{Cremona1997} and by Silverman~\cite{SilvermanAEC2009}.

This convention concerns the choice and correctness of the procedure. It does not place an arbitrary certificate-verification predicate inside a \(\Sigma^0_1\) witness. An internal proof in a weak subsystem must separately establish the correctness of the chosen procedure.

Let
\[
  \mathsf{An}_{\geq r}(E)
  \quad\Longleftrightarrow\quad
  \forall j<r\,
  L^{(j)}(E,1)=0.
\]
By Proposition~\ref{prop:ComputabilityLValues}, this is a \(\Pi^0_1\) predicate, uniformly in \(r\).

For a tuple \(\vec P=(P_1,\ldots,P_r)\), let \(D_E(\vec P)\) be the determinant of its N\'eron--Tate height matrix. The canonical height pairing is positive definite modulo torsion. Thus
\[
  \vec P\text{ is independent modulo torsion}
  \quad\Longleftrightarrow\quad
  D_E(\vec P)>0.
\]
The fixed approximation procedure makes positivity recursively enumerable. A witness consists of a finite computation giving an approximation \(q\), an error bound \(\varepsilon\), and the rational inequality \(q>\varepsilon\).

Consequently,
\[
  \mathsf{Al}_{\geq r}(E)
  \quad\Longleftrightarrow\quad
  \exists\vec P\in E(\Q)^r\,
  D_E(\vec P)>0
\]
is \(\Sigma^0_1\). For \(r=0\) the tuple is empty, the height matrix is the \(0\times 0\) matrix, and its determinant is~\(1\). The convention therefore makes this assertion true, and the regulator attached to the empty tuple is likewise~\(1\), so that the \(\Pi^0_1\) leading-term formula of Proposition~\ref{prop:LeadingTermArithmeticComplexity} remains uniformly defined in the rank-zero case.

\begin{proposition}[Arithmetic complexity of the rank equality]
\label{prop:RankEqualityArithmeticComplexity}
Relative to the fixed correct computation procedures just specified, the rank equality
\[
  r_{\mathrm{an}}(E/\Q)=r_{\mathrm{al}}(E/\Q)
\]
has a \(\Pi^0_2\) formulation.
\end{proposition}

\begin{remark}[Finiteness of the algebraic rank is forced by the sentence]
\label{rem:RankFinitenessForced}
The formulation quantifies over~\(r\) and does not presuppose the Mordell--Weil theorem. Nothing in the coding prevents \(\mathsf{Al}_{\geq r}(E)\) from holding for every~\(r\), and one may ask what the rank equality then asserts.

Suppose that \(\mathsf{Al}_{\geq r}(E)\) holds for every~\(r\). The displayed equivalence gives \(\mathsf{An}_{\geq r}(E)\) for every~\(r\) as well, so every derivative \(L^{(j)}(E,1)\) vanishes. Under Convention~\ref{conv:ModularityConvention} the \(L\)-function is the Mellin transform of a non-zero cuspidal eigenform, and its Dirichlet series tends to~\(1\) as \(\operatorname{Re}(s)\to\infty\), so it is not identically zero. A function holomorphic near \(s=1\) whose derivatives all vanish there is identically zero on the component containing that point. The passage from that component to the half-plane of absolute convergence is supplied by the Mellin identity under the modularity convention, and by the overlap and Euler-product clauses~\textup{(iii)} and~\textup{(iv)} of Definition~\ref{def:EffectiveContinuationCertificate}, together with the connectivity requirement stated there, when the certificate route of Remark~\ref{rem:ConditionalAnalyticContinuation} is taken instead. The supposition is therefore refuted.

The \(\Pi^0_2\) sentence consequently carries the finiteness of the algebraic rank as a consequence rather than as a presupposition, and the normal form requires no separate appeal to the Mordell--Weil theorem at this point.
\end{remark}

\begin{proof}
Write
\[
  \mathsf{An}_{\geq r}(E)
  \equiv\forall n\,A(E,r,n)
\]
and
\[
  \mathsf{Al}_{\geq r}(E)
  \equiv\exists w\,B(E,r,w)
\]
with recursive matrices.

The implication from algebraic rank at least \(r\) to analytic rank at least \(r\), universally quantified over \(r\), has the form
\[
  \forall r\,\forall w\,\forall n\,
  \bigl(B(E,r,w)\rightarrow A(E,r,n)\bigr).
\]
It is \(\Pi^0_1\).

The reverse implication has the form
\[
  \forall r\,
  \bigl(
    \forall n\,A(E,r,n)
    \rightarrow
    \exists w\,B(E,r,w)
  \bigr).
\]
For each \(r\), a witness either refutes one approximation condition \(A(E,r,n)\) or supplies a witness for \(B(E,r,w)\), so that the matrix of the implication is equivalent to
\[
  \exists n\,\exists w\,
  \bigl(\neg A(E,r,n)\vee B(E,r,w)\bigr).
\]
The passage to this prenex form is the classical equivalence of \(\forall n\,A\rightarrow\exists w\,B\) with \(\exists n\,\exists w\,(\neg A\vee B)\). It is available in \(\RCA\), whose underlying logic is classical, and it produces no witness for the existential quantifiers. The implication therefore has a \(\Pi^0_2\) form. Their conjunction expresses equality of the ranks.

The classification is accordingly a classical one. Over an intuitionistic base theory the same implication is not brought to the displayed prefix by this step, since the passage from \(\neg\forall n\,A\) to \(\exists n\,\neg A\) is unavailable there, and the assertion stands as written, with a \(\Pi^0_1\) antecedent and a \(\Sigma^0_1\) consequent. Section~\ref{subsec:ConstructiveReadings} takes up that reading. A reading of the rank equality in such a setting would have to be conducted separately, and the \(\Pi^0_2\) bound stated here is not asserted for it.

The computational reading of the displayed form should be stated with care. Its matrix is decidable, so for each fixed~\(r\) one may enumerate pairs \((n,w)\) until \(\neg A(E,r,n)\vee B(E,r,w)\) holds. The search is effective and needs no supplied bound. Its termination at every~\(r\) is conditional on the truth of the rank equality, and the form supplies no modulus for that termination.

A conditional rank algorithm follows from the same predicates. Search simultaneously, over all~\(r\), for an independent tuple of \(r\) rational points and for a non-vanishing certificate for \(L^{(r)}(E,1)\), the empty tuple covering \(r=0\). Independence gives \(r\leq r_{\mathrm{al}}(E/\Q)\) and the derivative certificate gives \(r_{\mathrm{an}}(E/\Q)\leq r\), so under rank equality both ranks equal~\(r\). Granting rank equality and the computation conventions, the common finite rank makes this search succeed. Production of a Mordell--Weil basis remains a separate matter, and Remark~\ref{rem:RankFinitenessForced} concerns the finiteness of the rank under those hypotheses rather than the rank equality itself.
\end{proof}

\begin{remark}[Selmer upper bounds]
\label{rem:SelmerRankBound}
A finite Selmer computation can provide an algebraic rank upper bound once its finite presentation and its Kummer interpretation have been justified. The quantifier calculation above avoids that input.

The existence of a finite Selmer upper bound, the production of a Mordell--Weil basis, and the verification of finiteness of \(\Sha\) remain distinct tasks. The witnessed analysis of Proposition~\ref{prop:ShaFiniteComplexity} retains its own descent and semantic adequacy hypotheses.
\end{remark}

\section{The \texorpdfstring{$\Pi^0_1$}{Pi\textasciicircum 0\_1} leading-term identity and the \texorpdfstring{$\Sigma^0_3$}{Sigma\textasciicircum 0\_3} finiteness assertion}
\label{subsec:LeadingTermArithmetic}

The leading-term formula~\eqref{eq:BSDLeadingTerm} compares two real numbers. The left-hand side is computable by Proposition~\ref{prop:ComputabilityLValues}. On the right-hand side, the period is computable by numerical integration with rigorous error bounds, the Tamagawa numbers and torsion order are computable integers, and the regulator is computable once a basis for the free part of the Mordell--Weil group is supplied.

\begin{proposition}[Arithmetic formulation of the numerical leading-term identity]
\label{prop:LeadingTermArithmeticComplexity}
Let \(E/\Q\) be a fixed modular elliptic curve. Suppose that the following data and hypotheses are supplied:
\begin{enumerate}[label=\textup{(\roman*)}]
\item a torsion table code \(\mathscr T\) satisfying
\(\mathsf{TorsTable}(E,\mathscr T)\).

\item rational points \(P_1,\ldots,P_r\) forming a basis of
\(E(\Q)/E(\Q)_{\mathrm{tors}}\), with torsion read through \(\mathscr T\).

\item a period and height computation certificate \(\mathscr H(E,\vec P)\), where \(\vec P=(P_1,\ldots,P_r)\), such that \(\mathsf{PHCert}(E,\vec P,\mathscr H)\) holds.

\item an integer~\(s\) intended to be the value of
\(\#\Sha(E/\Q)\) in the numerical leading-term formula.

\item the finite Tate-algorithm transcripts at the primes dividing the conductor, from which the numbers \(c_p(E)\) are computed as in Proposition~\ref{prop:CodingWithinRCA}. At the remaining primes \(c_p(E)=1\), so the product is finite.
\end{enumerate}
Then the numerical identity obtained from \eqref{eq:BSDLeadingTerm} by using this index~\(r\), the supplied integer~\(s\), and the torsion order \(\#\mathscr T\), is expressible as a~\(\Pi^0_1\) sentence of arithmetic.

The assertion that this numerical identity is the leading-term identity in the strict sense also includes the analytic-order conditions
\[
  L^{(j)}(E,1)=0 \quad (j<r)
  \qquad\text{and}\qquad
  L^{(r)}(E,1)\neq 0.
\]
These conditions are arithmetical. In the full fixed-curve normal form, they are included through the rank-equality component. For \(r=0\) the tuple \(\vec P\) is empty, the height determinant is that of the \(0\times 0\) matrix, so that \(R_E=1\), and the analytic conditions reduce to \(L(E,1)\neq 0\), which is \(\Sigma^0_1\).
\end{proposition}

\begin{proof}
With the basis and the certificate \(\mathscr H(E,\vec P)\) supplied, the N\'eron--Tate height-pairing matrix has fast Cauchy names for its entries, and its determinant has a fast Cauchy name by Lemma~\ref{lem:PeriodHeightFastNames}. The same certificate supplies the real period \(\Omega_E\). The Tamagawa numbers are obtained from the finite local transcripts of Proposition~\ref{prop:CodingWithinRCA}. The torsion order is the finite integer \(\#\mathscr T\). Hence all arithmetic factors on the right side of \eqref{eq:BSDLeadingTerm} have fast Cauchy names or are finite integers from the displayed data.

Relative to the central Mellin computation datum fixed in Proposition~\ref{prop:ComputabilityLValues}, the left side has a fast Cauchy name. The two sides of the numerical identity are therefore computable reals. Equality of two computable reals given by fast Cauchy names is~\(\Pi^0_1\).

For the final assertion, the vanishing conditions \(L^{(j)}(E,1)=0\) are~\(\Pi^0_1\), and the non-vanishing condition \(L^{(r)}(E,1)\neq 0\) is~\(\Sigma^0_1\), by Proposition~\ref{prop:ComputabilityLValues}. These analytic-order conditions are not part of the bare numerical identity. They enter the full \(\BSD\) sentence through the rank-equality normal form of Proposition~\ref{prop:RankEqualityArithmeticComplexity}.
\end{proof}

\begin{remark}[On the generator hypothesis]
\label{rem:GeneratorHypothesis}
The basis hypothesis in Proposition~\ref{prop:LeadingTermArithmeticComplexity} carries the weight of the result. No unconditional algorithm is known which, from an arbitrary Weierstrass equation, provably terminates and outputs a basis of the free part of~$E(\Q)$. The descent search may halt once the relevant Selmer groups have stabilized, and that stabilization is tied to the finiteness of the corresponding $p$-primary parts of~$\Sha$. In rank zero the regulator is defined to be~$1$. Verification that the rank is zero, and of the remaining arithmetic input, retains its separate role.
\end{remark}

\begin{definition}[Finite Selmer-layer codes]
\label{def:FiniteSelmerLayerCodes}
Fix an elliptic curve \(E/\Q\), a prime \(\ell\), and an integer \(n\geq 1\). A \emph{finite Selmer-layer code} for the \(\ell^n\)-Selmer group of~\(E\) is a finite record
\[
  \mathscr S_{\ell,n}
\]
with the following data:
\begin{enumerate}[label=\textup{(\roman*)}]
\item a finite Galois quotient
\[
  G_{\ell,n}
\]
through which the action on \(E[\ell^n]\) factors, together with a finite \(\Z/\ell^n\Z\)-module
\[
  A_{\ell,n}
\]
and a division-polynomial transcript identifying \(A_{\ell,n}\) with \(E[\ell^n]\) as a \(G_{\ell,n}\)-module. The quotient \(G_{\ell,n}\) is any finite Galois group through which the action factors, and it need not be the Galois group of \(\Q(E[\ell^n])/\Q\) itself. The division polynomials furnish a computable choice, and a larger quotient is admitted so that several layers may be read on a common group.

\item finite cochain tables
\[
  C^i(G_{\ell,n},A_{\ell,n})
  \qquad (i=0,1,2)
\]
with the inhomogeneous coboundary maps.

\item a finite set of places
\[
  S_{\ell,n}
\]
containing the archimedean place, the primes dividing \(N_E\ell\), and the primes ramified in the finite quotient used in the code.

\item for every \(v\in S_{\ell,n}\), a finite local quotient
\(G_{v,\ell,n}\), a restriction map on cochains, and a finite subgroup
\[
  L_{v,\ell,n}\subseteq H^1(G_{v,\ell,n},A_{\ell,n})
\]
representing the local Kummer image.

\item for \(v\notin S_{\ell,n}\), the unramified local condition,
represented by the inertia-invariant finite cochain condition in the chosen quotient.

\item a finite abelian group
\[
  \mathcal S_{\ell,n}
\]
together with representative cocycles
\[
  z_c\in Z^1(G_{\ell,n},A_{\ell,n})
  \qquad (c\in \mathcal S_{\ell,n})
\]
whose restrictions satisfy the local conditions above.
\end{enumerate}

The local Kummer subgroup in item~\textup{(iv)} is part of the finite record. A listed local Kummer cocycle is accompanied by a finite local division transcript. At a non-archimedean place this transcript consists of a finite extension of \(\Q_v\), finite residue data with a Hensel certificate for the required local points, a division point, and the table
\[
  g\longmapsto gR-R
\]
on the finite local quotient. At the archimedean place the relevant groups are finite. Thus the verification of the local Kummer table is a finite check on the displayed record.

We write
\[
  \mathsf{SelLayer}(E,\ell,n,\mathscr S)
\]
for the finite assertion that \(\mathscr S\) has the displayed form and that all cochain, restriction, local Kummer, and unramified conditions in the record are satisfied. We write
\[
  \mathsf{InSel}(\mathscr S,c)
\]
to mean that \(c\) is one of the listed elements of \(\mathcal S_{\ell,n}\).

The classical Kummer sequence and the finite-level Selmer group are recalled in Silverman~\cite[Ch.~X]{SilvermanAEC2009} and, in the language of Selmer structures, in Mazur and Rubin~\cite[Ch.~I]{MazurRubin2004}. For the computational finite descent presentations encoded here, Cremona~\cite{Cremona1997} gives the foundational algorithms and Cremona--Fisher--Stoll~\cite{CremonaFisherStoll2010} treats the higher-descent refinements. The finite cochain conventions are the same as those used later in \S\ref{subsec:CodedPoitouTate}, following the inhomogeneous cochains of Neukirch--Schmidt--Wingberg~\cite[Ch.~I]{NeukirchSchmidtWingberg2008} and the sign and cup-product normalizations of Milne~\cite[Ch.~I]{Milne2006}.

A family of predicates
\[
  \mathsf{SelLayer}(E,\ell,n,\mathscr S)
\]
is called \emph{complete for \(E\)} when the valid layer codes agree with the finite Selmer groups defined by the Kummer sequence in its classical form. Thus every listed class is a Selmer class in this classical sense, and every such Selmer class has a representative in some valid layer code. This is a semantic adequacy condition on the coding. The proposition below counts quantifiers after this finite presentation has been fixed.
\end{definition}

\begin{definition}[The syntactic Kummer predicate]
\label{def:SyntacticKummerPredicate}
Let \(E/\Q\) be fixed, and let
\[
  \vec P=(P_1,\ldots,P_r)
\]
be a finite list of rational points. Let \(\mathscr S\) be a finite Selmer-layer code for \((E,\ell,n)\), and let \(c\in\mathcal S_{\ell,n}\).

The predicate
\[
  R_{\mathrm{Kum}}(E,\vec P,\ell,n,\mathscr S,c,w)
\]
is defined as follows. The witness \(w\) consists of:
\begin{enumerate}[label=\textup{(\roman*)}]
\item residues
\[
  a_1,\ldots,a_r\in \Z/\ell^n\Z
\]
and a torsion point \(T\in E(\Q)_{\mathrm{tors}}\).

\item the rational point \(Q=\sum_{i=1}^r a_iP_i+T\), computed by the group law on \(E(\Q)\).

\item a finite Kummer transcript \(\mathscr K\) for \(Q\). This is a
finite Galois extension \(F/\Q\) containing a field of definition for the division point and a finite Galois field realizing \(G_{\ell,n}\), a point \(R\in E(F)\), the group \(G'=\operatorname{Gal}(F/\Q)\) together with its restriction map onto \(G_{\ell,n}\), and a cochain table
\[
  \kappa_Q\colon G'\longrightarrow E[\ell^n]
\]
such that
\[
  [\ell^n]R=Q
\]
and
\[
  \kappa_Q(g)=gR-R
\]
for every \(g\in G'\).

\item a \(0\)-cochain
\[
  b\in C^0(G',E[\ell^n])
\]
on the same finite quotient.
\end{enumerate}

The group \(G'\) is a finite Galois group of a number field containing both \(F\) and \(\Q(E[\ell^n])\), presented through multiplication tables and the action on \(E[\ell^n]\). It is not required to be the Galois group of the Galois closure of \(F(E[\ell^n])/\Q\), and no quotient of the absolute Galois group is formed. The inflation of \(z_c\) and the cochain identity below are therefore finite matrix computations.

The relation
\[
  R_{\mathrm{Kum}}(E,\vec P,\ell,n,\mathscr S,c,w)
\]
holds when, after inflating the cocycle \(z_c\) from \(G_{\ell,n}\) to \(G'\), one has the finite cochain identity
\[
  z_c-\kappa_Q=db
\]
in \(C^1(G',E[\ell^n])\).

All entries in this definition are finite tables, finite field operations, rational point computations, or algebraic number field computations. Hence \(R_{\mathrm{Kum}}\) is an arithmetical predicate on natural-number codes. It is the syntactic form of the statement that the Selmer class \(c\) lies in the global Kummer image of the subgroup generated by \(\vec P\) and by torsion.
\end{definition}

\begin{definition}[Kummer image tables]
\label{def:KummerImageTables}
Let \(E/\Q\), \(\vec P=(P_1,\ldots,P_r)\), \(\ell\), \(n\), and \(\mathscr S\) be as in Definition~\ref{def:SyntacticKummerPredicate}. A \emph{Kummer image table} for these data is a finite record
\[
  \mathscr K_{\ell,n}(\vec P,\mathscr S)
\]
with the following entries:

\begin{enumerate}[label=\textup{(\roman*)}]
\item for each tuple
\[
  (a_1,\ldots,a_r)\in(\Z/\ell^n\Z)^r
\]
and each torsion point \(T\in E(\Q)_{\mathrm{tors}}\), the table lists an element
\[
  \kappa(a_1,\ldots,a_r,T)\in \mathcal S_{\ell,n}
\]
together with a witness \(w\) for
\[
  R_{\mathrm{Kum}}
  \left(
    E,\vec P,\ell,n,\mathscr S,
    \kappa(a_1,\ldots,a_r,T),w
  \right)
\]
where the global point is
\[
  \sum_i a_iP_i+T.
\]

\item the finite subgroup
\[
  K_{\ell,n}(\vec P,\mathscr S)
  \subseteq \mathcal S_{\ell,n}
\]
generated by all listed elements \(\kappa(a_1,\ldots,a_r,T)\), with its addition table.

\item a quotient table for
\[
  \mathcal S_{\ell,n}/K_{\ell,n}(\vec P,\mathscr S)
\]
with a chosen representative for each quotient class.
\end{enumerate}

We write
\[
  \mathsf{KumImageTable}
  (E,\vec P,\ell,n,\mathscr S,\mathscr K)
\]
for the finite assertion that the displayed table has this form and that every listed Kummer witness satisfies the predicate \(R_{\mathrm{Kum}}\). This is a finite verification once \(\mathscr S\) and \(\mathscr K\) are supplied. Since \(\mathcal S_{\ell,n}\) and \(K_{\ell,n}\) are displayed as finite groups with their addition tables, the closure of \(K_{\ell,n}\) under the group operation, its containment in \(\mathcal S_{\ell,n}\), and the correctness of the chosen coset representatives are bounded checks, and the assertion that the table has the displayed form is \(\Delta^0_0\) in its code.

The table is a certificate for the Kummer image of the subgroup generated by \(\vec P\) and by torsion. It does not constitute a proof that such a table can be produced from an arbitrary curve without the surrounding descent input.
\end{definition}

\begin{definition}[Quotient and stabilization predicates for \(\Sha\)]
\label{def:ShaQuotientStabilizationPredicates}
Let \(E/\Q\), \(\ell\), \(n\), \(\vec P\), and \(\mathscr S\) be as above, and let
\[
  \mathscr K=\mathscr K_{\ell,n}(\vec P,\mathscr S)
\]
be a Kummer image table in the sense of Definition~\ref{def:KummerImageTables}.

We write
\[
  \mathsf{QuotOrd}
  (E,\vec P,\ell,n,\mathscr S,\mathscr K,t)
\]
for the finite assertion that
\[
  \mathsf{SelLayer}(E,\ell,n,\mathscr S)
\]
and
\[
  \mathsf{KumImageTable}
  (E,\vec P,\ell,n,\mathscr S,\mathscr K)
\]
hold, and that \(t\) is the number of classes in the finite quotient table
\[
  \mathcal S_{\ell,n}/K_{\ell,n}(\vec P,\mathscr S)
\]
contained in~\(\mathscr K\).

If \(n\leq m\), then a \emph{transition certificate}
\[
  u
\]
from
\[
  (\mathscr S_{\ell,n},\mathscr K_{\ell,n},n)
\]
to
\[
  (\mathscr S_{\ell,m},\mathscr K_{\ell,m},m)
\]
consists of a finite cochain table for the map induced by
\[
  E[\ell^n]\hookrightarrow E[\ell^m]
\]
together with finite tables proving that the induced map on the Kummer quotients is a bijection. The inverse tables are checked by finite quotient computations using the two Kummer image tables.

We write
\[
\begin{aligned}
  \mathsf{StableQuot}
  (&E,\vec P,\ell,n,\mathscr S_{\ell,n},\mathscr K_{\ell,n},
    m,\mathscr S_{\ell,m},\mathscr K_{\ell,m},u)
\end{aligned}
\]
for this finite verification.

For a bound \(B\), define the tail predicate
\[
\begin{aligned}
  \mathsf{TailZero}(E,\vec P,B)
  \quad\Longleftrightarrow\quad
  &\forall \ell\,\forall \mathscr S\,\forall c\,
  \Bigl(
    \mathsf{Prime}(\ell)\wedge \ell>B  \\
  &\qquad\wedge\mathsf{SelLayer}(E,\ell,1,\mathscr S)
    \wedge\mathsf{InSel}(\mathscr S,c)  \\
  &\qquad\rightarrow
    \exists w\,
    R_{\mathrm{Kum}}(E,\vec P,\ell,1,\mathscr S,c,w)
  \Bigr).
\end{aligned}
\]
This is a \(\Pi^0_2\) condition.

Its universal form over layer codes needs a comment. The variable \(\mathscr S\) ranges over all natural numbers, and the antecedent selects those that code a valid layer through the decidable check \(\mathsf{SelLayer}\). No supplied family restricts that range, so a presentation cannot narrow the predicate by withholding codes. At a prime for which no number codes a valid layer, the implication holds without content. The completeness condition of Definition~\ref{def:FiniteSelmerLayerCodes} excludes the case that would matter, since a Selmer class in the classical sense has a representative in some valid layer code, so a non-trivial Selmer group at \(\ell\) forces such a code to exist. Where the group is trivial, the clause holds and is intended to. A complete presentation supplies at such a prime the code of the trivial group, whose table carries the identity class alone, so that a valid code is available at every prime and the existence clause displayed below holds without exception.

Existence of the layer codes may also be asserted within the sentence, at no cost in complexity, by adjoining the separate clause
\[
  \forall \ell\,
  \Bigl(
    \mathsf{Prime}(\ell)
    \rightarrow
    \exists\mathscr S\,
    \mathsf{SelLayer}(E,\ell,1,\mathscr S)
  \Bigr).
\]
Under the decidability convention of Proposition~\ref{prop:ShaFiniteComplexity} this clause is \(\Pi^0_2\), and its conjunction with \(\mathsf{TailZero}(E,\vec P,B)\) is again \(\Pi^0_2\), so that the witnessed full form retains its \(\Sigma^0_3\) bound. The nested form \(\forall\ell\,\exists\mathscr S\,\forall c\,\exists w\), in which the layer code is quantified inside the tail condition, carries no greater complexity either. The class quantifier is bounded by the length of the finite list coded by \(\mathscr S\), and finite witness collection over \(\RCA\) replaces the inner block by a single finite tuple \(W\), giving \(\forall\ell\,\exists\mathscr S\,\exists W\,\forall c<h(\mathscr S)\,R\), again \(\Pi^0_2\). Semantic adequacy of the finite tables remains a separate hypothesis in either presentation, and a presentation supplying an effective procedure \(\ell\mapsto\mathscr S_{\ell,1}\) gives a third with the same bound.

For the stabilization clauses, fix a program code \(\mathscr A_{\mathrm{Sel}}\), a parameter of the definition standing for a recursive procedure, which, on input \((\ell,m,\vec P,\mathscr T)\), returns a full Selmer-layer code \(\mathscr S_{\ell,m}\) and a Kummer image table \(\mathscr K_{\ell,m}\) for the subgroup generated by \(\vec P\) and the supplied torsion table. Totality on the indicated inputs and correctness of the full-layer outputs belong to the hypotheses of the presentation, and completeness of an output is supplied by that hypothesis rather than by the local predicate \(\mathsf{SelLayer}\), which verifies the displayed local data alone. Put
\[
  \mathsf{FullLayerRun}(E,\vec P,\ell,m,\mathscr S',\mathscr K',t)
\]
for the decidable assertion that \(t\) is a halting transcript of the fixed program on the input \((\ell,m,\vec P,\mathscr T)\), that its output is the pair \((\mathscr S',\mathscr K')\), and that this output passes both \(\mathsf{SelLayer}\) and \(\mathsf{KumImageTable}\). The fixed program code and torsion table are suppressed in the notation.

For a prime \(\ell\leq B\), define stability by
\[
\begin{aligned}
&\mathsf{StableAt}(E,\vec P,\ell,n,\mathscr S,\mathscr K)\\
&\quad\Longleftrightarrow
\forall m\geq n\,\exists\mathscr S'\,\exists\mathscr K'\,\exists t\,\exists u\,
\Bigl(
\mathsf{FullLayerRun}(E,\vec P,\ell,m,\mathscr S',\mathscr K',t)\\
&\hspace{45mm}\wedge
\mathsf{StableQuot}(E,\vec P,\ell,n,\mathscr S,\mathscr K,
m,\mathscr S',\mathscr K',u)
\Bigr).
\end{aligned}
\]
The higher layer is the full layer returned by the fixed program. All output codes and calculation transcripts lie in the existential number block, so \(\mathsf{StableAt}\) is \(\Pi^0_2\). The same program supplies the initial full layers used as witnesses. Its totality and semantic correctness remain hypotheses throughout the quantifier calculation.

The fixed program cannot be replaced here by a search through the checking predicates. Decidability of the predicates that check individual tables does not make the family of full layers recursive, and a search for the first code passing \(\mathsf{SelLayer}\) may return a proper subcode, since that predicate is a local check. If the full-layer family is supplied only as an arbitrary set \(\mathscr F\), then the same calculation gives a relative \(\Pi^0_2(\mathscr F)\) condition, and the witnessed finiteness sentence has the relative bound \(\Sigma^0_3(\mathscr F)\), a formula with number quantifiers alone but with a set parameter retained.

\end{definition}

The finiteness of~$\Sha(E/\Q)$ is arithmetical, but its normal form has to be stated with care. The classification below is a statement-level result. It uses the arithmetical coding of finite Selmer groups, Kummer images, and local conditions. It does not include a proof, inside~$\ACA$, that these codes satisfy the cohomological exact sequences used in the classical theory.

\begin{certproposition}[Witnessed complexity of the finiteness of \(\Sha\)]
\label{prop:ShaFiniteComplexity}
Let \(E/\Q\) be a fixed elliptic curve. Work relative to the following formal input:
\begin{enumerate}[label=\textup{(\roman*)}]
\item a torsion table code \(\mathscr T\) satisfying
\(\mathsf{TorsTable}(E,\mathscr T)\).

\item a complete finite Selmer--Kummer descent presentation for \(E\).
This means the complete finite Selmer-layer presentation of Definition~\ref{def:FiniteSelmerLayerCodes}, together with the Kummer image tables of Definition~\ref{def:KummerImageTables} for the finite layers used as witnesses. Completeness is used in the form stated after Definition~\ref{def:ShaQuotientStabilizationPredicates}, where it supplies the layer codes over which the tail predicate quantifies.

\item the semantic adequacy of this presentation. This adequacy is
part of the hypothesis. It includes the finite-level Kummer exact sequences
\[
  0\longrightarrow
  E(\Q)/\ell^nE(\Q)
  \longrightarrow
  \operatorname{Sel}_{\ell^n}(E/\Q)
  \longrightarrow
  \Sha(E/\Q)[\ell^n]
  \longrightarrow 0
\]
the identification of the finite Kummer quotients with \(\Sha(E/\Q)[\ell^n]\), and the torsion property of \(\Sha(E/\Q)\) as used in the primary decomposition. The last of these is not a formality. Classically \(\Sha(E/\Q)\) is a subgroup of \(H^1(\Q,E)\), which is torsion by restriction and corestriction along finite extensions, so the group is exhausted by its \(\ell\)-primary parts. Without that property an element of infinite order would lie outside every finite layer \(\Sha(E/\Q)[\ell^n]\), and the finite Kummer quotients would no longer account for the whole group.

\item an effective presentation of the certificate predicates. The finite checks defining \(\mathsf{SelLayer}\), \(R_{\mathrm{Kum}}\), \(\mathsf{KumImageTable}\), \(\mathsf{QuotOrd}\), and \(\mathsf{StableQuot}\) are decidable on natural-number codes, with finite calculation transcripts included among those codes. Fix the full-layer program \(\mathscr A_{\mathrm{Sel}}\) of Definition~\ref{def:ShaQuotientStabilizationPredicates}, and assume its totality and correctness, uniformly in the prime, the positive exponent, the rational point tuple, and the supplied valid torsion table. Each Selmer-layer output models the whole finite Selmer group, and each Kummer table gives the image of the indicated subgroup. For a Mordell--Weil basis, semantic adequacy identifies its quotient with \(\Sha(E/\Q)[\ell^m]\). The transition maps agree with the natural inclusions between these torsion subgroups, and the presentation supplies finite comparison witnesses whenever these maps are bijective. These are hypotheses on a fixed recursive presentation. A presentation in which every class merely appears in some code, without any single code modeling the whole finite group, would not serve, since the stabilization predicates compare quotient tables.
\end{enumerate}
Under these hypotheses, and only relative to the displayed Selmer--Kummer presentation and its semantic adequacy, the assertion
\[
  \#\Sha(E/\Q)<\infty
\]
has a witnessed certificate formulation as an arithmetical sentence of complexity at most~\(\Sigma^0_3\).

The syntactic upper bound concerns the displayed witnessed sentence. Its classical equivalence with finiteness of~\(\Sha(E/\Q)\) uses the Mordell--Weil theorem in the converse direction, together with the complete presentation and its semantic adequacy. An internal equivalence in a chosen subsystem retains that theorem and the correctness of the fixed height procedure among its inputs until their proofs have been supplied. This is a certificate-checking statement. The production of the torsion table, the Selmer layers, the Kummer image tables, the basis, and the stabilization witnesses remains a separate question.
\end{certproposition}

\begin{proof}
We write the witnessed sentence explicitly. All quantifiers below range over natural-number codes. The predicates \(\mathsf{SelLayer}\), \(\mathsf{KumImageTable}\), \(\mathsf{QuotOrd}\), \(\mathsf{StableAt}\), and \(\mathsf{TailZero}\) are read in the fixed presentation named in the hypotheses. Thus the proof counts the quantifiers needed to verify supplied descent data. It does not construct the descent data.

The outer existential block contains:
\begin{enumerate}[label=\textup{(\roman*)}]
\item an integer \(r\).

\item rational points
\[
  P_1,\ldots,P_r\in E(\Q)
\]
together with a rational certificate that the N\'eron--Tate height determinant is positive.

\item a bound \(B\).

\item for every prime \(\ell\leq B\), coded as one finite list,
an integer \(n_\ell\), a finite Selmer-layer code \(\mathscr S_{\ell,n_\ell}\), a Kummer image table \(\mathscr K_{\ell,n_\ell}\), and an integer \(t_\ell\).

\item an integer \(s\).
\end{enumerate}
Let \(\vec P=(P_1,\ldots,P_r)\).

The matrix following this existential block consists of the following conditions.

First, the points \(\vec P\) generate \(E(\Q)\) modulo the supplied torsion table. This is written as
\[
  \forall P\in E(\Q)\,
  \exists (a_1,\ldots,a_r)\in\Z^r\,
  \exists i\leq h\,
  P=\sum_{j=1}^r a_jP_j+T_i
\]
where
\[
  \mathscr T=(T_1,\ldots,T_h,+_{\mathscr T},0_{\mathscr T}).
\]
The clause asserts that the supplied points generate, and not that a generating set exists. The Mordell--Weil theorem itself, which asserts the existence of a finite~\(r\) and of points~\(P_1,\ldots,P_r\) with this property, is~\(\Sigma^0_3\). The generation clause stays at~\(\Pi^0_2\) because \(\vec P\) is placed in the leading existential block of the witnessed sentence.

The equality is decidable on rational point codes. Hence this is a \(\Pi^0_2\) condition. The independence of the \(P_i\) has been put into the outer block by the positive height-determinant certificate.

Second, the tail of \(\Sha\) is required to vanish:
\[
  \mathsf{TailZero}(E,\vec P,B).
\]
By Definition~\ref{def:ShaQuotientStabilizationPredicates}, this has the form
\[
  \forall \ell\,\forall \mathscr S\,\forall c\,
  \exists w\,
  \Theta(E,\vec P,B,\ell,\mathscr S,c,w)
\]
with \(\Theta\) decidable in the fixed effective presentation. More explicitly, when \(\ell>B\), when \(\mathscr S\) is a valid \(\ell\)-Selmer-layer code, and when \(c\) is a listed Selmer class, the witness \(w\) is precisely the Kummer witness in Definition~\ref{def:SyntacticKummerPredicate}. It gives residues \(a_i\), a torsion point \(T\), a division point \(R\) over a finite extension, and a finite \(0\)-cochain \(b\) such that
\[
  z_c-\kappa_{\sum_i a_iP_i+T}=db
\]
on a common finite Galois quotient. Thus no quantifier over \(\overline{\Q}\), over \(\overline{\Q}_\ell\), or over a complete local field appears in the formula.

The index \(r\) in the outer block is pinned to the algebraic rank by the two clauses together. The certificate \(D_E(\vec P)>0\) makes \(P_1,\ldots,P_r\) independent modulo torsion, so \(r_{\mathrm{al}}(E/\Q)\geq r\), while the generation clause makes those points span \(E(\Q)\) modulo torsion, so \(r_{\mathrm{al}}(E/\Q)\leq r\). No larger or smaller index admits both.

Third, for every prime \(\ell\leq B\), the outer witness contains the output of \(\mathscr A_{\mathrm{Sel}}\) at \((\ell,n_\ell,\vec P,\mathscr T)\), together with its halting transcript, which \(\mathsf{FullLayerRun}\) checks by a finite calculation. The finite entry then satisfies the following conditions:
\[
  \mathsf{SelLayer}(E,\ell,n_\ell,\mathscr S_{\ell,n_\ell})
\]
\[
  \mathsf{KumImageTable}
  (E,\vec P,\ell,n_\ell,\mathscr S_{\ell,n_\ell},
   \mathscr K_{\ell,n_\ell})
\]
\[
  \mathsf{QuotOrd}
  (E,\vec P,\ell,n_\ell,
   \mathscr S_{\ell,n_\ell},
   \mathscr K_{\ell,n_\ell},t_\ell)
\]
\[
  \mathsf{StableAt}
  (E,\vec P,\ell,n_\ell,
   \mathscr S_{\ell,n_\ell},
   \mathscr K_{\ell,n_\ell})
\]
Each of these four predicates is arithmetical, by Definition~\ref{def:ShaQuotientStabilizationPredicates}. The certificate \(u\) is a finite transition certificate showing that the Kummer quotient at level \(n_\ell\) maps bijectively to the Kummer quotient at level \(m\).

Finally, one requires the finite product identity
\[
  s=\prod_{\ell\leq B} t_\ell
\]
where the product is taken over the primes \(\ell\leq B\). This is a bounded finite computation.

By the effective-presentation hypothesis, each finite certificate check is decidable. The generation clause, the tail clause, and the stabilization clauses may therefore each be written with a universal number block, an existential number block, and a decidable matrix, and their finite conjunction has the same form. After the initial existential block, the sentence is accordingly
\[
  \exists a\,\forall u\,\exists v\,\Xi(a,u,v)
\]
with \(\Xi\) decidable. Hence the displayed witnessed sentence is of complexity at most~\(\Sigma^0_3\). A declaration that the matrix is arithmetical would not suffice here, since an arithmetical matrix may carry further number-quantifier alternations of its own.

It remains to justify that this witnessed sentence expresses the finiteness of \(\Sha(E/\Q)\), relative to the complete presentation. For each prime \(\ell\) and each \(n\geq 1\), the Kummer sequence gives the standard exact sequence
\[
  0\longrightarrow
  E(\Q)/\ell^nE(\Q)
  \longrightarrow
  \operatorname{Sel}_{\ell^n}(E/\Q)
  \longrightarrow
  \Sha(E/\Q)[\ell^n]
  \longrightarrow 0.
\]
See Silverman~\cite[Ch.~X]{SilvermanAEC2009} and Mazur and Rubin~\cite[Ch.~I]{MazurRubin2004}. In the complete finite presentation, the quotient computed by
\[
  \mathsf{QuotOrd}
  (E,\vec P,\ell,n,\mathscr S_{\ell,n},\mathscr K_{\ell,n},t)
\]
is exactly the finite group \(\Sha(E/\Q)[\ell^n]\).

The predicate \(\mathsf{TailZero}(E,\vec P,B)\) says that for every prime \(\ell>B\), the group \(\Sha(E/\Q)[\ell]\) is zero. A non-zero \(\ell\)-primary torsion group has a non-zero element of order~\(\ell\). Hence the whole \(\ell\)-primary component of \(\Sha(E/\Q)\) is zero for every \(\ell>B\).

For \(\ell\leq B\), the predicate
\[
  \mathsf{StableAt}
  (E,\vec P,\ell,n_\ell,\mathscr S_{\ell,n_\ell},\mathscr K_{\ell,n_\ell})
\]
says that the finite quotients representing \(\Sha(E/\Q)[\ell^m]\) are all identified with the quotient at level~\(n_\ell\), for every \(m\geq n_\ell\). Therefore the \(\ell\)-primary part of \(\Sha(E/\Q)\) is finite of order \(t_\ell\). The product condition gives the total order~\(s\). Thus the witnessed sentence implies
\[
  \#\Sha(E/\Q)<\infty.
\]

Conversely, suppose that \(\Sha(E/\Q)\) is finite. Choose \(B\) larger than every prime dividing its order. For each prime \(\ell\leq B\), choose \(n_\ell\) large enough that
\[
  \Sha(E/\Q)[\ell^{n_\ell}]
  =
  \Sha(E/\Q)[\ell^\infty].
\]
The Mordell--Weil theorem supplies a basis \(\vec P\) for the free part of \(E(\Q)\). Completeness of the finite Selmer-descent presentation supplies valid layer codes \(\mathscr S_{\ell,n_\ell}\). Taking \(t_\ell\) to be the order of the corresponding Kummer quotient and taking
\[
  s=\prod_{\ell\leq B}t_\ell
\]
gives the required witnesses. Hence the witnessed sentence is equivalent to the finiteness assertion, relative to the chosen complete finite Selmer-descent presentation.
\end{proof}

\begin{remark}[Statement complexity and descent certificates]
\label{rem:ShaProvisional}
The hypotheses in Proposition~\ref{prop:ShaFiniteComplexity} are part of the formal input. The Kummer image tables make the finite quotients actual finite objects, since quotient order is computed from a displayed finite subgroup of a displayed finite Selmer layer.

For a particular curve, one still has to produce the Mordell--Weil basis, the finite Selmer presentations, the Kummer image tables, the stabilization indices, and the order of~\(\Sha\). These are arithmetic outputs of the descent theory. The proposition documents the quantifier complexity of checking such data once they have been supplied.

The torsion property carries a burden only in the aggregate. A class of \(H^1(\Q,E)\) presented through a finite Galois layer \(K/\Q\) is annihilated by \([K:\Q]\), since corestriction after restriction is multiplication by the degree, so the annihilator of a coded class is read from its field of definition by a finite computation. Proposition~\ref{prop:ShaFiniteComplexity} retains the exhaustion of the group by the displayed layers as a hypothesis. The torsion of an element presented within them is a finite matter.
\end{remark}

\begin{definition}[Modular-form certificate for a curve]
\label{def:ModularFormCertificate}
Let \(E/\Q\) be given by a Weierstrass equation. Fix a modular-symbol presentation of the weight-two cuspidal newspace of \(\Gamma_0(N)\), with fixed procedures for its finite presentation, its Hecke operators, and the associated normalized eigenforms. The correctness of this interpretation belongs to the modular-form coding conventions, following the theory in~\cite{DiamondShurman2005}. An internal use of the interpretation retains its correctness theorems until they have been proved in the chosen subsystem.

An \emph{effective modular-form certificate} for \(E\) is a number code
\[
  \mathscr M=(N,\mathscr H,\mathscr E,\mathscr A,\mathscr C)
\]
with the following data:
\begin{enumerate}[label=\textup{(\roman*)}]
\item the conductor \(N=N_E\), together with the finite Tate-algorithm transcripts from Proposition~\ref{prop:CodingWithinRCA}.

\item a finite presentation \(\mathscr H\) of the cuspidal newspace in the fixed modular-symbol construction, together with a halting transcript producing that presentation. Thus the module is tied to the specified construction at level~\(N\).

\item a coefficient field and a non-zero eigenvector \(\mathscr E\) in that presentation. The eigenvector specifies an eigenpacket, and the associated eigenform is normalized by \(a_1=1\). The field operations and the vector are given by finite algebraic-number data. For the eigenpacket attached to~\(E\), as clause~\textup{(v)} requires, the eigenvalues are rational integers, so the coefficient field may be taken to be~\(\Q\) and the eigenvector may be chosen with rational coordinates.

\item a finite program code \(\mathscr A\) for the Fourier coefficients, with the assertion
\[
  \forall m\geq 1\,\exists a\,\exists t\,
  \mathsf{EigenCoeffRun}(N,\mathscr H,\mathscr E,\mathscr A,m,a,t).
\]
Here \(t\) contains a halting transcript of \(\mathscr A\) on input~\(m\), with output~\(a\), a transcript of the fixed computation of the Hecke operator~\(T_m\), and the finite identity
\[
  T_m\mathscr E=a\mathscr E.
\]
The output \(a\) is an algebraic number code in the supplied coefficient field. All checks are finite computations on these codes, so \(\mathsf{EigenCoeffRun}\) is decidable. This clause gives both totality and agreement of the coefficient program with the eigenpacket. We write \(a_m(\mathscr M)\) for its output only after this clause has been imposed.

\item the good-prime comparison
\[
\begin{aligned}
  \forall p\,\forall t\,\forall a\,
  \Bigl(&\mathsf{Prime}(p)\wedge p\nmid N
  \wedge\mathsf{EigenCoeffRun}(N,\mathscr H,\mathscr E,\mathscr A,p,a,t)\\
  &\longrightarrow a=a_p(E)\Bigr).
\end{aligned}
\]
The integer \(a_p(E)\) is obtained by point-counting and is compared with \(a\) in the supplied coefficient field. This clause is \(\Pi^0_1\).

\item for every prime \(p\mid N\), a finite local Euler-factor transcript identifying the local factor of the supplied eigenpacket with the Hasse--Weil local factor of~\(E\), as computed from the Tate-algorithm transcript of Proposition~\ref{prop:CodingWithinRCA}.

\item the functional-equation sign and the numerical parameters for the central Mellin computation datum of Definition~\ref{def:CentralMellinComputationData}, obtained from this normalized eigenpacket and the local Euler factors. The finite calculation transcripts belong to~\(\mathscr C\). The growth estimate and the split Mellin identity have the interpretation supplied by the fixed modular-form theory and the Euler-factor comparison, as in Definition~\ref{def:CentralMellinComputationData}.
\end{enumerate}

We write \(\mathsf{ModFormCert}(E,\mathscr M)\) for the conjunction of the finite transcript checks, the totality and eigenpacket clause, and the Euler-factor comparisons. The finite checks are decidable, the eigenpacket clause has prefix \(\forall m\,\exists(a,t)\), and the good-prime comparison is \(\Pi^0_1\). Hence this certificate predicate has a \(\Pi^0_2\) upper bound. The modular-symbol and Mellin correctness theorems justify its analytic interpretation. Their internal proofs remain separate from this syntactic calculation. Existence of the certificate for the curve is the modularity assertion expressed in this presentation.
\end{definition}

\begin{remark}[Coefficient procedures as certified data]
\label{rem:CoefficientProceduresCertifiedData}
In Definition~\ref{def:ModularFormCertificate}, the coefficient procedure is not used as an oracle whose totality is taken on faith. The program code is accompanied by a totality and correctness assertion with finite halting transcripts. This keeps the certificate arithmetical and makes the complexity calculation in Theorem~\ref{thm:FixedCurveBSDNormalForms}\textup{(ii)} explicit.

Equivalently, one could replace the program by a second-order code for the graph of the coefficient map. The present paper uses the finite-program version, since it keeps the modular-form certificate in the same finite-transcript idiom as the other certificate definitions.

The bad-prime clause completes the Euler-factor comparison. Together with the good-prime comparison and the coefficient relations for the supplied eigenform, it identifies every Dirichlet coefficient with the coefficient obtained from the Euler factors of \(E\). For each specified index, this identification uses finitely many local factors and finite calculations. The assertion over all indices retains its universal number quantifier. The finite bad-prime transcripts therefore provide the local data needed for the coefficientwise comparison, while the totality clause controls the coefficient procedure.
\end{remark}

\section{Constructive readings of the conjecture}
\label{subsec:ConstructiveReadings}

The prefixes counted above are classical. They are read over \(\RCA\), whose underlying logic is classical, and the prenex passage of Proposition~\ref{prop:RankEqualityArithmeticComplexity} uses that logic. A second reading is available. Constructive mathematics in the sense of Bishop~\cite{Bishop1967, TroelstraVanDalen1988} asks of an existential statement a witness, and of an approximation procedure an explicit bound on its error. Under that reading, the paragraphs below divide the formulations of this chapter into parts which survive intact and parts which assert the existence of a number without producing it.

\parahead{The analytic terms denote} As \S\ref{subsec:ComputabilityLValues} notes, the central point lies outside the region where the Euler product converges. A statement about the order of vanishing there says nothing until the continuation has been supplied, and a continuation given only as a formation rule for a new term would leave the constructive reader without an object.

Modularity supplies more than a formation rule. Under Convention~\ref{conv:ModularityConvention} the continuation is given by the split Mellin integral of a weight-two cusp form, whose integrand decays exponentially. Proposition~\ref{prop:ComputabilityLValues} turns that integral into fast Cauchy names for every central derivative, uniformly in the order, and the construction is carried out in~\(\RCA\) from finitely many coefficients together with an explicit tail bound. A constructive analyst who accepts the modular form accepts each central derivative as a computable real. The terms compared by the rank equality therefore denote, and the constructive questions concern the comparison.

\parahead{Without modularity as an input: exhibition against the universal theorem} The paragraph above takes the modular form as a datum, and that assumption should be separated from the modularity theorem. The published proof of the theorem runs through the patching construction calibrated in~Chapter~\ref{sec:LowerBounds}, and it is classical throughout. A reader who declines classical logic declines that proof, so the theorem is unavailable as a constructive input, and citing it to secure the analytic terms would beg the question the present section asks.

The steps at which the proof departs from a construction can be named. The patching argument takes an infinite family of auxiliary levels and selects from it a compatible subsystem, with no rule accompanying the argument which produces that selection. Theorem~\ref{thm:FiniteTypeDiagonalACA} and Theorem~\ref{thm:UniformFiniteMLACA} calibrate unrestricted selection of this kind at~\(\ACA\), and Observation~\ref{obs:ResidualBurden} places the regularity of the patched limit beyond what the finite levels supply. The auxiliary primes are furnished by a density theorem whose effective form is the subject of Objective~\ref{q:Chebotarev}. Each of these steps asserts an object without producing it.

A theorem and a datum come apart here with particular force. To prove that a \emph{specific} elliptic curve \(E/\Q\) is modular, one does not require the machinery of Taylor--Wiles. Nor does a finite comparison of coefficients \(a_p(E)=a_p(f)\) suffice on its own, since Sturm's bound compares two modular forms rather than an elliptic curve with a form. Modularity for a fixed curve is instead exhibited by an explicit modular parametrization
\[
  \varphi\colon X_0(N)\longrightarrow E
\]
given by rational functions over~\(\Q\), together with the verification that \(\varphi^*(\omega_E)\) is a non-zero multiple of the differential attached to~\(f\). The pullback is computed by polynomial algebra, and the comparison takes place in the finite-dimensional space of weight-two cusp forms of level~\(N\), so both steps are finite. The identification of the two \(L\)-series then follows from the Eichler--Shimura relation for the exhibited parametrization. For curves of moderate conductor such a certificate is produced by explicit computation in the sense of Cremona~\cite{Cremona1997}, and a constructive reader may accept the resulting datum without accepting the classical proof asserting one for every curve.

For a curve with neither such a certificate nor an effective continuation certificate in the sense of Definition~\ref{def:EffectiveContinuationCertificate}, the present analysis supplies no constructive presentation of the central derivatives, and the rank equality has no analytic term to compare. The order of vanishing at \(s=1\) is then a name awaiting denotation. The universal assertion over all curves stands in that position until a procedure is supplied which, from the bare Weierstrass coefficients, produces the form and the rational map, or an effective continuation certificate, together with its verification.

\parahead{The two ranks and their witnesses} The analytic rank is the least \(k\) with \(L^{(k)}(E,1)\neq 0\), and its determination involves assertions of two kinds. Each disequality is \(\Sigma^0_1\) in the names, since it is witnessed by a positive rational lower bound for \(\lvert L^{(k)}(E,1)\rvert\), and each equality is \(\Pi^0_1\). Intuitionistically, the bare negation of an equality supplies no such bound, and the passage from that negation to a positive lower bound is an instance of Markov's principle. From the fast Cauchy names one may dovetail the searches for such lower bounds across all orders. If some derivative is apart from zero, then the search terminates with an order \(k\) and a lower bound, and this gives an upper bound for the analytic rank. The search settles none of the equalities \(L^{(j)}(E,1)=0\) for \(j<k\), and these \(\Pi^0_1\) conditions are required before \(k\) may be called the least order. Remark~\ref{rem:RankFinitenessForced} obtains the existence of a non-vanishing derivative from the Mellin representation, through the identity theorem, and that argument produces no lower bound. A constructive reading therefore asks for two things, a witness of non-vanishing at some order and a proof of vanishing below it. The conventions of this paper supply neither for a general curve, and the analytic rank remains a number whose existence is asserted and whose value is not produced.

The algebraic rank is in a comparable position. A descent computes a basis when it terminates, and its termination is not assured without the finiteness of \(\Sha(E/\Q)\). The generation clause of Proposition~\ref{prop:ShaFiniteComplexity} places the basis in an existential block for exactly this reason. A constructive reading of the rank equality would ask for a procedure which, from the Weierstrass data, returns the common value. That is the effectivity question raised in Remark~\ref{rem:UniformFullBSDSharpness}, where an effective bound on the heights of generators would supply the search range.

\parahead{Equality of the supplied real names} The leading-term identity of \eqref{eq:BSDLeadingTerm} asserts an equality between two real numbers given by fast Cauchy names. Lemma~\ref{lem:FastCauchyEqualityPiOne} gives the classical count, and its equality clause holds intuitionistically for these names. If \(x=y\) and the approximations \(q_n\) and \(r_n\) satisfy the prescribed error bounds of \(2^{-n}\), then \(\lvert q_{n+2}-r_{n+2}\rvert\leq 2^{-(n+1)}\), so the rate of agreement follows from the names themselves and calls for no further modulus. Equality remains a universal statement over the approximation index, and in the sense of Bishop it is the refutation of every separation. A constructive proof of the identity would establish the corresponding rational inequalities uniformly in the precision. The difficulty belongs to the proof of those inequalities, and the presentation of the reals adds none.

\parahead{The asymptotic form carries an analytic hypothesis} The relation observed on the EDSAC~2 and described in \S\ref{subsec:BSDHistory} compares the partial Euler product with \(C(\log X)^{r}\) as \(X\) grows. For primes \(p\) of good reduction, put \(N_p=\#E(\mathbb F_p)\). With the finitely many bad primes omitted, which changes the constant by a positive factor, the relation may be written as
\begin{equation}\label{eq:HistoricalEulerAsymptotic}
  \exists C\in\R_{>0}\,\forall\epsilon\in\Q_{>0}\,\exists X_0\in\N\,\forall X>X_0\,
  \Bigl\lvert
    \frac{\prod_{p\leq X,\,p\nmid N_E}N_p/p}{C(\log X)^{r}}-1
  \Bigr\rvert<\epsilon.
\end{equation}
As written, the leading quantifier ranges over a real constant, and an arithmetical normal form would call for a numerical presentation of \(C\) or for the elimination of its quantifier. The displayed prefix is longer than the \(\Pi^0_2\) form of the rank equality obtained in Theorem~\ref{thm:FixedCurveBSDNormalForms}. A longer written prefix establishes no strict comparison of complexity, since an equivalent sentence may admit a simpler normal form, and the comparison between the two formulations is left open here.

Beyond the prefix, convergence of the partial products past the region of absolute convergence is itself an analytic hypothesis about the curve. Goldfeld showed that the asymptotic in the displayed form forces the exponent \(r\) to equal the order of vanishing of \(L(E,s)\) at \(s=1\), and implies the non-vanishing of \(L(E,s)\) to the right of the critical line, and that the constant then carries a factor of \(\sqrt 2\)~\cite{Goldfeld1982}, and Conrad established the corresponding statement for a wider class of Euler products~\cite{Conrad2005PartialEuler}. The original relation accordingly carries an assertion about the zeros of \(L(E,s)\), and the constant takes its conjectural value only under that assertion. A constructive treatment of the asymptotic form inherits the difficulties attaching to a statement about zeros, and none of the relief which a supplied modular datum gives to the central derivatives.

\parahead{Four separable questions} A constructive calibration would take up four questions. First, whether the rank equality admits a formulation whose constructive reading is an algorithm returning the common rank, and what arithmetic input such an algorithm would require. Second, which non-classical principles the present prenex forms consume, with Markov's principle the natural candidate for the passage from the refutation of universal vanishing to a witness. Third, whether the leading-term identity admits a constructive proof of the rational inequalities which express it. Fourth, whether the asymptotic form and the order-of-vanishing form remain distinct once the analytic hypothesis is isolated. None of these is settled here.

The classical bounds of this chapter stand as counted. A constructive reading has its own subject matter, and the arithmetical hierarchy is a classical instrument. Each departure located above names an arithmetic obligation which the classical formulation absorbs without comment, and Objective~\ref{q:ConstructiveCalibration} takes them up as a programme.

\section{Normal forms for fixed-curve \texorpdfstring{$\BSD$}{BSD} statements}
\label{subsec:NormalFormsFixedCurveBSD}

The preceding propositions give a useful normal-form summary. This summary also distinguishes the fixed-curve and uniform formulations, which should not be conflated.

\begin{theorem}[Normal forms for fixed-curve \(\BSD\) statements]
\label{thm:FixedCurveBSDNormalForms}
Let \(E/\Q\) be a fixed elliptic curve given by a Weierstrass equation. Under the modularity convention of Chapter~\ref{sec:ArithmeticFormulation}, and with torsion read through a torsion table code as in Definition~\ref{def:TorsionTableCode}, the following arithmetical upper bounds hold.

These are syntactic upper bounds for the certificate languages fixed in the preceding sections. They do not assert that the witnesses are produced in~\(\ACA\). In particular, the clauses involving \(\Sha\) are relative to the finite Selmer--Kummer presentation and to the semantic adequacy and effective-presentation hypotheses of Proposition~\ref{prop:ShaFiniteComplexity}. The clauses involving periods and regulators are read through the period and height computation certificates of Definition~\ref{def:PeriodHeightComputationCertificate}, whose verification predicate is decidable on the codes, and through the fixed uniformly correct procedures of \S\ref{subsec:RankEqualityArithmetic}. For the unrelativized bounds involving \(\Sha\), the full-layer family is read through the fixed recursive program of Definition~\ref{def:ShaQuotientStabilizationPredicates}, with its totality and correctness among the hypotheses. The uniform full bound further requires the descent and period-height procedures, together with their adequacy hypotheses, uniformly in the curve code.

\begin{enumerate}[label=\textup{(\roman*)}]
\item The fixed-curve rank equality
\[
  r_{\mathrm{an}}(E/\Q)=r_{\mathrm{al}}(E/\Q)
\]
is~\(\Pi^0_2\).

\item When modularity is not treated as a precondition, and the existence of an associated modular form is built into the fixed-curve rank-equality sentence through an effective modular-form certificate \(\mathscr M\) for which \(\mathsf{ModFormCert}(E,\mathscr M)\) holds, then the resulting self-contained sentence is at most \(\Sigma^0_3\). The verification predicate of Definition~\ref{def:ModularFormCertificate} is bounded by \(\Pi^0_2\).

\item The fixed-curve finiteness assertion
\[
  \#\Sha(E/\Q)<\infty
\]
is at most~\(\Sigma^0_3\), relative to a torsion table code and to the complete finite Selmer--Kummer descent presentation, including the semantic adequacy hypotheses, specified in Proposition~\ref{prop:ShaFiniteComplexity}.

\item Once a torsion table code, a Mordell--Weil basis, a period and height
computation certificate, and an integer intended to be \(\#\Sha(E/\Q)\) are supplied, the numerical leading-term identity is expressible as a~\(\Pi^0_1\) sentence. The analytic order conditions that make it the leading-term identity in the strict sense are arithmetical and are accounted for by the rank-equality component.

\item The witnessed fixed-curve full \(\BSD\) assertion is at most
\(\Sigma^0_3\), relative to the certificate conventions above. Here the initial existential block supplies a torsion table code, a Mordell--Weil basis with its generation clause, finite Selmer-layer codes, Kummer image tables for the generated Mordell--Weil subgroup, stabilization data for the relevant Kummer quotients, and an integer intended to be \(\#\Sha(E/\Q)\). The finite Selmer groups, local conditions, Kummer images, and transition maps are read in the finite descent-layer coding of Definition~\ref{def:FiniteSelmerLayerCodes} together with the Kummer table coding of Definition~\ref{def:KummerImageTables}.

\item The uniform rank-equality assertion, obtained by universally
quantifying over elliptic curves and retaining the modularity convention, remains~\(\Pi^0_2\), provided that the modularity convention is read uniformly in the curve code. This is a normal-form statement after the uniform analytic data have been supplied. It is not a reverse-mathematical classification of the modularity theorem. The uniform full \(\BSD\) assertion is at most~\(\Pi^0_4\), since it is a universal quantification over fixed-curve~\(\Sigma^0_3\) sentences whose witnesses include the torsion table and the descent data named above.
\end{enumerate}
\end{theorem}

\begin{proof}
Clause~\textup{(i)} is Proposition~\ref{prop:RankEqualityArithmeticComplexity}.

For clause~\textup{(ii)}, one adds an existential code \(\mathscr M\) satisfying
\[
  \mathsf{ModFormCert}(E,\mathscr M).
\]
By Definition~\ref{def:ModularFormCertificate}, this certificate contains the finite Hecke-module presentation, the eigenpacket, the coefficient program with its totality transcripts, the Euler-factor comparison, and the central Mellin computation datum. The predicate \(\mathsf{ModFormCert}(E,\mathscr M)\) is bounded by~\(\Pi^0_2\). Once such a code is supplied, the analytic continuation to the central point and the derivative approximations are absorbed into the arithmetical Cauchy-estimate checking of Proposition~\ref{prop:ComputabilityLValues}. Placing the existential code \(\mathscr M\) before the rank-equality condition gives a \(\Sigma^0_3\) upper bound.

Clause~\textup{(iii)} is Proposition~\ref{prop:ShaFiniteComplexity}. Clause~\textup{(iv)} is Proposition~\ref{prop:LeadingTermArithmeticComplexity}.

For clause~\textup{(v)}, the witnesses named in the statement form the initial existential block. The Mordell--Weil generation clause is \(\Pi^0_2\). The tail-vanishing and stabilization clauses for \(\Sha\) are \(\Pi^0_2\) by Definition~\ref{def:ShaQuotientStabilizationPredicates} and Proposition~\ref{prop:ShaFiniteComplexity}. The leading-term identity contributes only a \(\Pi^0_1\) condition after the Mordell--Weil basis, the torsion table, and the order of~\(\Sha\) have been supplied. The rank-equality conjunct is \(\Pi^0_2\) by Proposition~\ref{prop:RankEqualityArithmeticComplexity}, and the completeness clause of the torsion table is \(\Pi^0_1\). A finite conjunction of \(\Pi^0_2\) conditions is \(\Pi^0_2\). Hence the witnessed fixed-curve full assertion is at most~\(\Sigma^0_3\).

For clause~\textup{(vi)}, the uniform modularity convention makes \(\mathsf{An}_{\ge r}(E)\) and \(\mathsf{Al}_{\ge r}(E)\) arithmetical predicates uniformly in the curve code and \(r\). The universal quantifier over the curve code is therefore absorbed into the leading universal block in the rank-equality case. This is a statement about the syntactic normal form after the analytic names have been supplied uniformly. It does not classify the proof-theoretic strength of producing those names from modularity. For the full conjecture, universal quantification over a fixed-curve \(\Sigma^0_3\) normal form gives a \(\Pi^0_4\) upper bound.
\end{proof}

\begin{remark}[Sharpness of the uniform bound]
\label{rem:UniformFullBSDSharpness}
The \(\Pi^0_4\) classification in Theorem~\ref{thm:FixedCurveBSDNormalForms}\textup{(vi)} is only an upper bound. One may ask whether the leading existential block in the fixed-curve~\(\Sigma^0_3\) normal form can be absorbed into the universal quantifier over curve codes, thereby lowering the uniform bound to~\(\Pi^0_3\).

The present normal form does not make such an absorption, and the dependence of the witnesses on the curve is not by itself the obstacle. The uniform prefix is \(\forall e\,\exists a\,\forall u\,\exists v\), which does not reduce to \(\Pi^0_3\) without a further equivalence or a different presentation. The witnesses in Theorem~\ref{thm:FixedCurveBSDNormalForms}\textup{(v)} -- a Mordell--Weil basis, stabilization indices for Selmer quotients, and the proposed order of~\(\Sha\) -- are supplied by no uniform choice in the coding. If a fixed total recursive procedure returned valid outer witnesses from a curve code, then substituting it would leave a \(\Pi^0_2\) verification condition under its correctness hypothesis. An effective bound on the heights of Mordell--Weil generators in terms of the conductor would supply the basis part of such a procedure, the search for the basis becoming bounded. No such bound is available, and the remaining witnesses would call for their own uniform production. No lower bound, and no sharpness claim, is made here.
\end{remark}

\begin{corollary}[Expressibility of fixed-curve and uniform $\BSD$]
\label{cor:BSDinACA}
Let \(E/\Q\) be a fixed elliptic curve. Let \(\mathscr T\) be a torsion table code in the sense of Definition~\ref{def:TorsionTableCode}, and let \(\mathscr P\) denote the fixed program codes for the recursive Selmer--Kummer descent presentation of Theorem~\ref{thm:FixedCurveBSDNormalForms}, with their totality and semantic adequacy assumed. With these number parameters \((\mathscr T,\mathscr P)\), the witnessed fixed-curve full \(\BSD\) formula
\[
  \Phi_{\BSD}(E;\mathscr T,\mathscr P)
\]
is arithmetical and is syntactically expressible in the language of second-order arithmetic. In particular, it may be written over \(\RCA\).

If the finite witnesses named in Theorem~\ref{thm:FixedCurveBSDNormalForms}\textup{(v)} are placed in the leading existential block, then the resulting witnessed fixed-curve assertion has complexity at most~\(\Sigma^0_3\), under the modularity convention of Convention~\ref{conv:ModularityConvention}.

Under the uniform computation and adequacy hypotheses of Theorem~\ref{thm:FixedCurveBSDNormalForms}, the full \(\BSD\) assertion obtained by universally quantifying over curve codes is arithmetical and has upper bound~\(\Pi^0_4\). This follows from universal quantification over the fixed-curve \(\Sigma^0_3\) form, and Remark~\ref{rem:UniformFullBSDSharpness} concerns its possible sharpness.
\end{corollary}

\begin{proof}
The first claim follows from Theorem~\ref{thm:FixedCurveBSDNormalForms}. Every quantifier in the fixed-curve formula ranges over~\(\N\), and the predicates are arithmetical predicates on codes, once the torsion table and the finite Selmer--Kummer descent presentation have been fixed as parameters.

If the witnesses named in Theorem~\ref{thm:FixedCurveBSDNormalForms}\textup{(v)} are instead included in the leading existential block, then the Mordell--Weil generation clause, the tail-vanishing clause, and the stabilization clauses are all bounded by~\(\Pi^0_2\), while the leading-term identity contributes only a~\(\Pi^0_1\) condition after the relevant data have been supplied. Hence the witnessed fixed-curve assertion is at most~\(\Sigma^0_3\).

The final claim follows by universally quantifying the fixed-curve normal form over curve codes. This gives the displayed \(\Pi^0_4\) upper bound.
\end{proof}

\begin{definition}[Effective continuation certificate]
\label{def:EffectiveContinuationCertificate}
For a fixed elliptic curve \(E/\Q\), an \emph{effective continuation certificate} is a natural-number code \(C\). It is a finite tuple of rational data, codes for primitive-recursive procedures, and primitive-recursive execution bounds. Each procedure in \(C\) therefore has its termination bound included in the certificate.

The certificate contains the following components:
\begin{enumerate}[label=\textup{(\roman*)}]
\item a connected finite analytic atlas. This consists
of rational disks
\[
  D_1,\ldots,D_m\subseteq \C,
  \qquad
  D_i=\{\,s:|s-c_i|<r_i\,\},
\]
with centers \(c_i\in\Q[i]\) and radii \(r_i\in\Q_{>0}\), so that the atlas is finite arithmetical data, listed so that consecutive disks overlap, that is \(D_i\cap D_{i+1}\neq\varnothing\) for \(i<m\), with \(D_1\) containing a rational neighborhood of~\(s=1\) and \(D_m\) contained in the half-plane \(\operatorname{Re}(s)>3/2\). The chain therefore crosses the critical strip, and the comparison of clause~\textup{(iv)} is made along it. For each disk \(D_i\), the code gives a primitive-recursive procedure giving fast Cauchy names for the coefficients of a power series
\[
  F_i(s)=\sum_{j\geq 0} a_{i,j}(s-c_i)^j.
\]
The code also gives a rational radius of convergence larger than the radius of~\(D_i\).

\item effective Cauchy estimates. For each disk \(D_i\), the code
contains rational majorants that prove convergence on each rationally smaller disk and which give a primitive-recursive modulus for the Taylor remainder.

\item overlap certificates. Whenever \(D_i\cap D_j\neq\varnothing\),
the code contains a finite chain of rational disks in the overlap, together with Taylor-comparison estimates that prove
\[
  F_i=F_j
\]
on that overlap.

\item agreement with the Euler product in the half-plane of absolute
convergence. On a finite family of rational disks contained in \(\operatorname{Re}(s)>3/2\), and meeting the terminal disk \(D_m\) of the atlas, the certificate gives Cauchy names for the Euler product of~\(E\), explicit tail bounds for the product, and overlap certificates identifying these names with \(F_m\). The identification is carried back to \(F_1\) by the overlap certificates of clause~\textup{(iii)} along the chain.

\item a completed functional equation certificate. The code gives
fast Cauchy names for the Taylor coefficients of
\[
  N_E^{s/2}(2\pi)^{-s}\Gamma(s)F_i(s)
\]
near~\(s=1\), and finite checks proving the stated functional equation on the analytic atlas, with explicit Taylor remainder bounds.

\item a primitive-recursive procedure which, given \(k\) and a
requested precision, returns a fast Cauchy approximation to
\[
  L_C^{(k)}(E,1)
\]
obtained from the atlas and the Taylor remainder estimates.
\end{enumerate}

We write
\[
  \mathsf{ContCert}(E,C)
\]
for the assertion that all displayed rational estimates, overlap checks, Euler-product tail bounds, functional-equation checks, and central Taylor remainder checks succeed. Since the procedures in~\(C\) come with primitive-recursive execution bounds, this predicate has the form
\[
  \forall t\,\mathsf{Check}(E,C,t)
\]
with \(\mathsf{Check}\) decidable.

Thus an effective continuation certificate is stronger than the existence of a holomorphic continuation. It is a finite arithmetical certificate designed for the comparison of central Taylor coefficients.
\end{definition}

\begin{remark}[Conditional analytic continuation without modularity]
\label{rem:ConditionalAnalyticContinuation}
A second route presents itself for the fixed-curve rank equality, one that neither takes modularity as a precondition nor attempts a proof of analytic continuation. One may instead work relative to an effective continuation certificate in the sense of Definition~\ref{def:EffectiveContinuationCertificate}.

Such a certificate is stronger than bare analytic continuation. It is tailored to the logical task of comparing the order of vanishing at \(s=1\), since it supplies fast Cauchy names for the central Taylor coefficients within an analytic atlas, and furnishes the overlap certificates and effective identity-theorem transcript that make those names compatible with the completed \(L\)-function. The finite rational checks in Definition~\ref{def:EffectiveContinuationCertificate} are not used alone. They are part of an analytic atlas with Cauchy estimates, overlap certificates, and an effective identity-theorem transcript.

Relative to such a certificate~\(C\), the proof of Proposition~\ref{prop:RankEqualityArithmeticComplexity} goes through without change. The predicates
\[
  L_C^{(k)}(E,1)=0
  \qquad\text{and}\qquad
  L_C^{(k)}(E,1)\neq 0
\]
remain respectively \(\Pi^0_1\) and \(\Sigma^0_1\). Hence, for a fixed curve and a fixed certificate, the rank equality remains a \(\Pi^0_2\) sentence, now with~\(C\) as an extra parameter.

Since the certificate predicate
\[
  \mathsf{ContCert}(E,C)
\]
has the \(\Pi^0_1\) form fixed in Definition~\ref{def:EffectiveContinuationCertificate}, the universal conditional form
\[
  \forall C\,
  \bigl(
    \mathsf{ContCert}(E,C)
    \rightarrow
    \mathsf{RankEq}(E,C)
  \bigr)
\]
remains bounded by~\(\Pi^0_2\). The point deserves a line of calculation, since a conditional with a \(\Pi^0_1\) antecedent and a \(\Pi^0_2\) consequent is often taken to be \(\Sigma^0_3\). Write \(\mathsf{ContCert}(E,C)\) as \(\forall t\,P(E,C,t)\) and \(\mathsf{RankEq}(E,C)\) as \(\forall x\,\exists y\,Q(E,C,x,y)\), with \(P\) and \(Q\) recursive. The variable~\(x\) does not occur in the antecedent, so the inner universal quantifier passes outward, and
\[
  \forall C\,
  \bigl(\forall t\,P(E,C,t)\rightarrow\forall x\,\exists y\,Q(E,C,x,y)\bigr)
\]
is equivalent to
\[
  \forall C\,\forall x\,\exists t\,\exists y\,
  \bigl(\neg P(E,C,t)\vee Q(E,C,x,y)\bigr)
\]
whose prefix is~\(\forall\forall\exists\exists\). A failed check on the atlas, the overlap data, the Cauchy estimates, or the central Taylor remainders supplies the finite witness on the negative side of the implication, while a valid certificate leaves the original \(\Pi^0_2\) rank comparison in place.

If, however, one states only that some holomorphic continuation exists, without supplying an analytic atlas with effective overlap data and central Taylor estimates of the kind set out in Definition~\ref{def:EffectiveContinuationCertificate}, then the clean arithmetical classification is no longer available from the present analysis. Such a statement quantifies over codes for analytic objects, and the resulting bound depends on the chosen coding of those objects. This is one reason that this paper adopts the modularity convention in~Chapter~\ref{sec:ArithmeticFormulation}. Modularity supplies a canonical effective route to the central derivatives through a single analytic construction, while the conditional certificate formulation captures what is logically needed -- atlas, overlap transcript, Cauchy estimates, and central Taylor remainders -- whenever that route is replaced by an explicit analytic hypothesis.
\end{remark}

\chapter{The Encoding Capacity of Second-Order Arithmetic}
\label{sec:EncodingCapacity}

Before examining the set-theoretic apparatus of the published proof strategies of the principal inputs to the~$\BSD$ programme, we first survey what the subsystems of second-order arithmetic can encode. Reverse mathematics has demonstrated, over four decades, that a large body of countable mathematics admits development within~$\ACA$ or within neighboring subsystems~\cite{Simpson2009Subsystems}. The present chapter outlines the encodings most relevant to the~$\BSD$ programme.

A methodological distinction governs the entirety of the analysis that follows. For any mathematical object or construction, one may speak of its relation to a subsystem of second-order arithmetic at three strata.

\begin{definition}[Three strata of encoding]
\label{def:EncodingStrata}
Let~$S$ be a subsystem of second-order arithmetic.
\begin{enumerate}[label=\textup{(\roman*)}]
\item \textit{Arithmetic coding.}
The objects in question admit a representation as subsets of~$\N$ or as number-theoretic data, definable by an arithmetical formula.
\item \textit{Definability of operations.}
The relevant algebraic, analytic, or cohomological operations on the coded objects are themselves arithmetically definable as maps on the codes.
\item \textit{Internal provability.}
The theorems that the published proofs invoke about these objects can be \textit{proved} within~$S$.
\end{enumerate}
\end{definition}

\begin{remark}[Encoding, internal provability, and strategy]
\label{rem:EncodingStrategyDistinction}
Definition~\ref{def:EncodingStrata} concerns what a fixed subsystem can code, define, and prove internally. The lower bounds of Chapter~\ref{sec:LowerBounds}, by contrast, concern the published proof \textit{strategies} in the sense of level~\textup{(ii)} of Definition~\ref{def:ThreeLevelsProvenance}. They are not to be read as intrinsic lower bounds on the theorem statements, nor as a reformulation of the internal-provability clause~\textup{(iii)} of Definition~\ref{def:EncodingStrata}.
\end{remark}

\begin{convention}[Finite transcripts and completed names]
\label{conv:FiniteTranscriptsCompletedNames}
A distinction will be used silently in many later sections unless it is made explicit here.

A \emph{finite transcript} is a natural-number code for a finite calculation. Examples include a finite cochain table, a finite local Kummer calculation, and a matrix identity over a finite ring. Its verification checks the displayed steps. A finite matrix whose entries are arbitrary completed names instead carries set parameters. Equality of such matrices is arithmetical relative to those parameters and may call for agreement at every precision. An internal verification must derive the required identities from the supplied hypotheses and transcripts, arithmetical definability of a statement being no substitute for its proof.

A \emph{completed name} is a second-order code for an object obtained as a limit. Examples include a fast Cauchy name for a real or \(p\)-adic number, a path through a compatible-sequence tree, and a power series in a completed local ring. When a predicate is said to be arithmetical in such a completed name, the completed name is being used as a set parameter. When we say that \(\ACA\) constructs such a completed name from earlier data, it means that the graph of the name is obtained by arithmetical comprehension from those data.

A \emph{package} is a family of transcripts and completed names together with the arithmetical checks that they have the claimed properties. Verification of a supplied package is different from an internal proof that such a package exists. Whenever the later text uses a package, the internal production of that package is a separate clause-\textup{(iii)} obligation in the sense of Definition~\ref{def:EncodingStrata}, unless the production is proved there.
\end{convention}

\begin{convention}[Relative certificate-verification results]
\label{conv:RelativeCertificateVerification}
A result whose environment name begins with ``certificate-verification'' is read in the following relative sense. The package named in the hypotheses is part of the input. The conclusion says that the downstream finite checks, arithmetical predicates, and completed names are verified inside the stated subsystem from that package.

Such a result does not assert that the package is produced from the bare arithmetic data, unless this production is stated separately. If a later theorem invokes a package such as \(\mathsf{IwAlg}(\Lambda)\), \(\mathsf{BCoh}(\mathscr D)\), a complete Selmer--Kummer presentation, or an effective analytic certificate, then the internal construction of that package remains a separate proof obligation.
\end{convention}

\noindent The passage from the first stratum to the third is not a formality. A countable object may admit a natural arithmetic coding, and the relevant operations may be arithmetically definable, yet the proof that the coded object possesses the desired properties may require principles beyond those available in~$\ACA$.

\medskip

The sections that follow treat, in turn, the principal classes of objects that appear in the~$\BSD$ programme and their status with respect to these three strata. Sections~\ref{subsec:AlgebraicClosuresCountable}--\ref{subsec:ProfiniteGroups} examine the algebraic infrastructure -- the construction of algebraic closures of countable fields (\S\ref{subsec:AlgebraicClosuresCountable}), the avoidance of Zorn's lemma for Noetherian rings (\S\ref{subsec:NoetherianRings}), and the coding of profinite groups and countable inverse systems (\S\ref{subsec:ProfiniteGroups}). Section~\ref{subsec:SeparableFunctionSpaces} treats the analytic infrastructure -- the separable function spaces and complex-analytic constructions through which the $L$-function theory and the spectral theory of automorphic forms are developed.

\section{Algebraic closures of countable fields}
\label{subsec:AlgebraicClosuresCountable}

In the published proofs of the principal inputs to the \(\BSD\) programme, the absolute Galois group \(G_K=\operatorname{Gal}(\overline K/K)\) is invoked throughout. For arbitrary fields, the existence and uniqueness of an algebraic closure admit proofs using Zorn's lemma. The Boolean ultrafilter theorem suffices for both assertions~\cite{Banaschewski1992Closure}. Thus the use of Zorn's lemma in a presentation supplies an upper bound on the choice principle employed. The countable-field analysis below distinguishes the existence of a closure, its uniqueness, and the availability of the base-field image as a set.

For countable fields, the reverse-mathematical picture is more favorable. The weak existence of algebraic closures of countable fields is available in~\(\RCA\). Uniqueness up to isomorphism over the base field has the strength of~\(\WKL\). The strong algebraic-closure package, in which the image of the base field is itself available as a coded subfield and the associated embedding operations are uniform, belongs to~\(\ACA\) and is equivalent to arithmetical comprehension over~\(\RCA\). The paper uses this last package as an \(\ACA\)-upper bound for the coherent algebraic closures needed in the Galois-cohomological applications.

\begin{proposition}[Algebraic closures of countable fields in second-order arithmetic]
\label{prop:AlgebraicClosureACA}
Let \(K\) be a countable field given by a code in the language of second-order arithmetic.
\begin{enumerate}[label=\textup{(\roman*)}]
\item \emph{Weak existence.}
\(\RCA\) proves that \(K\) has a coded algebraic closure \(L\), together with an embedding
\[
  h\colon K\hookrightarrow L
\]
such that every element of \(L\) is algebraic over \(h(K)\).

\item \emph{Uniqueness.}
Over \(\RCA\), the assertion that algebraic closures of countable fields are unique up to isomorphism over the base field is equivalent to~\(\WKL\). Hence uniqueness is available in~\(\ACA\), though it does not represent an \(\ACA\)-lower-bound phenomenon.

\item \emph{Strong algebraic-closure package.}
If one also requires the image \(h(K)\) to be available as a coded subfield of \(L\), together with uniform arithmetical procedures for extending finite partial embeddings, splitting finite extensions, and choosing primitive elements in finite separable subextensions, then \(\ACA\) supplies the required package. Separability is needed for the last of these, since a finite purely inseparable extension need not be simple. The corresponding strong algebraic-closure principle is equivalent to~\(\ACA\) over~\(\RCA\).

\item \emph{The case of \(\Q\).}
For \(K=\Q\), the weak construction is effective and is formalizable in~\(\RCA\). The later use made in this paper is the stronger \(\ACA\)-package from \textup{(iii)}, since the Galois-cohomological applications require uniform embeddings, splitting transcripts, and coherent finite subfield data.
\end{enumerate}
\end{proposition}

\begin{proof}
Clauses~\textup{(i)}--\textup{(iii)} separate three assertions. Weak existence of an algebraic closure of a countable field is provable in~\(\RCA\), and uniqueness over the base field is equivalent to~\(\WKL\); both belong to the analysis of Friedman--Simpson--Smith~\cite{FriedmanSimpsonSmith1983}, presented also by Simpson~\cite{Simpson2009Subsystems}. The strong algebraic-closure principle, in which the image of the base field is available as a set, is equivalent to~\(\ACA\) over~\(\RCA\). Within~\(\ACA\), the further finite-extension operations of the package stated above are obtained by arithmetical searches on these coded fields, separability supplying the primitive-element assertion for the finite separable subextensions.

For the characteristic-zero fields used later in the paper, one may describe the weak construction explicitly. Starting with the given countable field, enumerate the non-constant polynomials over the successive finite extensions. At each stage, if the next polynomial has no root in the present field, then one adjoins a root of an irreducible factor. Polynomial arithmetic, quotients by irreducible polynomials, and the finite extension operations are effective for the fields used here. The general weak-existence theorem cited above is the formal result that covers arbitrary countable fields.

Clause~\textup{(iv)} is the specialization to \(K=\Q\). The base field has a primitive recursive presentation, and the weak construction is effective. The stronger package is the one used later, because the global-to-local and Galois-cohomological arguments require more than the existence of one algebraic closure.
\end{proof}

\begin{remark}[Algebraic closures in countable algebra]
\label{rem:AlgebraicClosureCaveat}
Proposition~\ref{prop:AlgebraicClosureACA} distinguishes three reverse-mathematical levels in its first three clauses, the fourth specializing the analysis to~\(\Q\). The weak construction of an algebraic closure of a countable field is available in~\(\RCA\). Uniqueness of algebraic closures lies at the level of~\(\WKL\), and hence is also available in~\(\ACA\). The strong algebraic-closure package used in this paper lies at the level of~\(\ACA\).

Thus the caveat for the present paper does not concern the mere existence of \(\overline{\Q}\). It concerns the coherent use of a fixed algebraic closure with the local completions, decomposition groups, Frobenius elements, and localization maps that enter the Galois-cohomological arguments. This is the obligation noted in Remark~\ref{rem:UniformityAlgebraicClosure}.
\end{remark}

\begin{remark}[Global-to-local coherence and the role of $\AC$]
\label{rem:UniformityAlgebraicClosure}
A single algebraic closure \(\overline{\Q}\), constructed once within \(\ACA\) as in Proposition~\ref{prop:AlgebraicClosureACA}, provides the ambient field for the Galois representations attached to elliptic curves over~\(\Q\). Thus a universal statement over all elliptic curves does not require a separate coherent family of algebraic closures.

The more delicate matter is global-to-local coherence. The theory of Galois representations uses, at each place \(v\) of~\(\Q\), an embedding
\[
  \iota_v\colon \overline{\Q}\hookrightarrow \overline{\Q}_v
\]
into an algebraic closure of the completion. These embeddings define the decomposition groups \(D_v\subset G_\Q\), and hence the local representations used in Euler systems, modularity lifting, and Iwasawa-theoretic descent.

The construction of these embeddings requires a specified presentation of the local targets. A countable algebraically closed target with an enumeration and decidable field operations permits root searches once the algebraic relations over the embedded finite subfields can be computed. If such presentations and extension procedures are supplied uniformly in \(v\), then their finite stages may be dovetailed to construct the family. The fields \(\overline\Q_v\) themselves require completed names at the non-archimedean places. A construction through countable subfields must therefore also supply their embeddings into those completed targets and the required valuation compatibility. Proposition~\ref{prop:AlgebraicClosureACA} gives the countable algebraic-closure input, while these local presentations and comparisons retain their own internal proof obligations.

Those arguments require compatibility of Frobenius elements, localization maps, \(\ell\)-adic and \(p\)-adic realizations, and the Euler product attached to the Galois representation. The published literature treats these compatibilities as part of the natural background. A formalization within~\(\ACA\) would have to record them explicitly. This is a clause-\textup{(iii)} obligation in the sense of Definition~\ref{def:EncodingStrata}, and it remains open.
\end{remark}

\section{Noetherian rings and the avoidance of Zorn's lemma}
\label{subsec:NoetherianRings}

The axiom of choice, through its equivalent form as Zorn's lemma, enters the algebraic infrastructure of the $\BSD$ chain at several points. The existence of maximal ideals in commutative rings is a classical consequence of Zorn's lemma, and it is invoked in the construction of residue fields, in the localization at primes, and in the formation of completions.

For an arbitrary commutative ring, the existence of maximal ideals relies upon the axiom of choice. The rings that appear in the $\BSD$ programme afford a more favorable descent. The constructive algebraic theory of such Noetherian domains~\cite{Richman1974, MinesRichmanRuitenburg1988} demonstrates that if effective ideal membership is available, then one may often bypass arbitrary choices.

The classical commutative-algebra background behind the Noetherian arguments used later is drawn from several sources. Localization and Nakayama's lemma follow the treatment in Atiyah--Macdonald~\cite[Chs.~2--3]{AtiyahMacdonald1969}. For the Artin--Rees lemma and the theory of completions we rely on Matsumura~\cite[\S 8]{Matsumura1989}. Hilbert--Samuel multiplicities and the associated graded-ring machinery are developed in Eisenbud~\cite[Ch.~12]{Eisenbud1995}.

\begin{proposition}[Maximal ideals and finite generating lists]
\label{prop:MaximalIdealsNoetherian}
Let \(R\) be a countable commutative ring with a fixed enumeration \(r_0,r_1,r_2,\ldots\), satisfying the following computability hypotheses:
\begin{enumerate}[label=(\alph*)]
\item The ring operations and equality are computable from the codes of their inputs.

\item Membership in finitely generated ideals is decidable, uniformly in an element and a finite generating list.
\end{enumerate}
The totality and correctness of these procedures are included among the hypotheses. For every finitely generated proper ideal \(I\subsetneq R\), the greedy construction below defines a maximal ideal \(\mathfrak m\) containing \(I\), and \(\RCA\) constructs its membership set from the supplied procedures.

Suppose in addition that the following stabilization hypothesis holds:
\begin{enumerate}[label=(\alph*),start=3]
\item Within \(\ACA\), the greedy ascending chain of finitely generated ideals defined below has an index \(N\) such that \(I_n=I_N\) for every \(n\geq N\).
\end{enumerate}
Then \(\ACA\) proves that \(\mathfrak m\) has a finite generating list. An internal ascending chain condition for the arithmetically defined chains of finitely generated ideals supplies hypothesis~\textup{(c)}. If a stabilization bound is supplied, then the finite generating list is computed by running the construction to that bound.

Put \(I_0=I\), and define
\[
  I_{n+1}=
  \begin{cases}
    I_n+(r_n) & \text{when }1\notin I_n+(r_n)\\
    I_n & \text{otherwise.}
  \end{cases}
\]
Every stage carries a finite generating list. The properness test is decidable by hypothesis~\textup{(b)}.
\end{proposition}

\begin{proof}
Work first in \(\RCA\). The recursion constructs the finite generating lists, and induction preserves \(1\notin I_n\) at every stage. For an element \(r\in R\), let \(j(r)\) be its least index in the supplied enumeration. Define membership in \(\mathfrak m\) by the decidable condition
\[
  r\in\mathfrak m
  \quad\Longleftrightarrow\quad
  1\notin I_{j(r)}+(r).
\]
Recursive comprehension gives this set.

We verify that
\[
  r\in\mathfrak m
  \quad\Longleftrightarrow\quad
  \exists n\,r\in I_n.
\]
If \(r\in\mathfrak m\), then the construction places \(r\) in \(I_{j(r)+1}\). Conversely, suppose that \(r\in I_n\). If \(r\notin\mathfrak m\), then \(1\in I_{j(r)}+(r)\). With \(q=\max\{n,j(r)\}\), both \(I_{j(r)}\) and \(r\) lie in \(I_q\), so \(1\in I_q\), contradicting properness. This proves the equivalence. Thus the decidably defined set \(\mathfrak m\) is the union of the increasing chain. It is an ideal containing \(I\), and it is proper because no \(I_n\) contains \(1\).

Let \(r\notin\mathfrak m\). The membership definition gives
\[
  1\in I_{j(r)}+(r)\subseteq\mathfrak m+(r).
\]
Hence every element outside \(\mathfrak m\) generates the unit ideal together with \(\mathfrak m\), proving maximality in \(\RCA\).

Now work in \(\ACA\) and assume hypothesis~\textup{(c)}. Choose a stabilization index \(N\). Since the chain is increasing and is constant from \(N\) onward, its union is \(I_N\). Therefore \(\mathfrak m=I_N\), and the finite generating list carried by stage \(N\) generates \(\mathfrak m\). A supplied stabilization bound permits the same finite computation. The stabilization hypothesis thus supplies the finite generating list after the membership set has been constructed.
\end{proof}

\begin{remark}[Applicability to Taylor--Wiles quotient rings]
\label{rem:ApplicabilityDerivedRings}
For polynomial rings over a computable field, Buchberger--Gr\"obner methods supply decidable membership in finitely generated ideals. More general coefficient rings call for effective coefficient-ideal membership and the relation computations used by the chosen basis algorithm. Computable ring operations and Noetherianity alone do not supply these procedures.

For complete power series rings such as \(\mathcal O\llbracket x_1,\ldots,x_g\rrbracket\), standard bases with a chosen local monomial order provide an algebraic route to membership calculations~\cite[Chs.~6--7]{GreuelPfister2008}. Arbitrary completed coefficient names call for additional input for zero tests, leading terms, and the production of the reductions, membership in the zero ideal containing the zero test discussed in Definition~\ref{def:EffectiveIwasawaLocalAlgebraPackage}. The applicability of this route is therefore relative to a supplied correct algebra package. Proposition~\ref{prop:FixedVariableMonomial} and Corollary~\ref{cor:UniformMonomialLowerBound} calibrate the stated monomial principles within that analysis.

Proposition~\ref{prop:MaximalIdealsNoetherian} requires a countable ring with a supplied enumeration. A complete local ring such as \(\mathcal O\llbracket x_1,\ldots,x_g\rrbracket\) is uncountable, and a presentation through completed names supplies no such enumeration. For the completed rings of the Taylor--Wiles construction, the maximal ideal is to be supplied by the local presentation, or by a construction verified separately. A passage through a countable subring or through finite quotients keeps its comparison with the completed ring as a clause-\textup{(iii)} obligation in the sense of Definition~\ref{def:EncodingStrata}.
\end{remark}

The phrase ``Noetherian ring'' admits several presentations over a weak base theory. A condition on ideals supplied as sets, a condition on enumerated ideals, and a condition on ascending chains should be distinguished before a reversal is stated~\cite{Barrett2021Rings}.

\begin{proposition}[A parametric Hilbert basis upper bound]
\label{prop:ParametricHBT}
Work in \(\ACA\). Let \(R\) be a countable commutative ring such that every enumerated ideal has a finite generating list. Then every enumerated ideal of \(R[x]\) has a finite generating list.
\end{proposition}

\begin{proof}
Arithmetical comprehension forms the coefficient ideals used in the leading-coefficient proof of the Hilbert basis theorem. For an enumerated ideal \(I\subseteq R[x]\), let \(C_d\) consist of the coefficients of \(x^d\) in elements of \(I\) of degree at most \(d\). These ideals form an ascending chain. Their union is an ideal of \(R\), and a finite generating list for the union shows that the chain stabilizes at some \(d_0\).

For each \(d\leq d_0\), choose a finite generating list for \(C_d\) and polynomial witnesses in \(I\). These choices form one finite list. For a polynomial in \(I\), its leading coefficient can be cancelled by a combination of the chosen polynomials, multiplied by appropriate powers of \(x\). Repetition decreases the degree and terminates. The chosen polynomial witnesses therefore generate \(I\).
\end{proof}

\begin{remark}[Scope of the parametric upper bound]
\label{rem:ParametricPolynomialEnvelope}
Proposition~\ref{prop:ParametricHBT} supplies an upper bound relative to an explicit presentation of Noetherianity. A reversal would have to use the same presentation in its hypothesis and in its conclusion, and none is asserted here.

For the power series rings that occur after completion, the calibration of the ascending chains is the coefficient-independent monomial one of Section~\ref{subsec:MonomialCore}, where the sequential monomial principle has the exact strength \(\mathrm{WO}(\omega^\omega)\) over a fixed finite coefficient field.
\end{remark}

\section{Profinite groups and countable inverse systems}
\label{subsec:ProfiniteGroups}

A profinite object is represented through its finite quotients and their transition maps. Its individual elements are compatible paths. The code for the system, the existence of a path, and the production of stabilization witnesses are separate tasks.

\begin{proposition}[Coding finite inverse systems]
\label{prop:InverseLimitsACA}
Let \((A_n,\alpha_n)_{n\in\N}\) be a coded inverse system of finite sets, with each finite domain and transition map supplied explicitly. In \(\RCA\), form the tree
\[
  T_A=
  \left\{
  \sigma:
  \forall i<\operatorname{lh}(\sigma)\,
  \sigma(i)\in A_i
  \ \wedge\
  \forall i+1<\operatorname{lh}(\sigma)\,
  \alpha_i(\sigma(i+1))=\sigma(i)
  \right\}.
\]
The empty string belongs to \(T_A\). Paths through this recursively bounded tree represent elements of the inverse limit.

If every transition map is surjective and \(A_0\neq\varnothing\), then \(\RCA\) constructs a path by least-preimage recursion. If \(T_A\) is infinite, then \(\WKL\) supplies a path without the surjectivity hypothesis.
\end{proposition}

\begin{proof}
Membership in \(T_A\) is a finite computation relative to the supplied system. The finite domains give a bound at each level. The two path constructions follow from recursive comprehension and weak Kőnig's lemma, respectively.
\end{proof}

\begin{remark}[Coding and comprehension]
\label{rem:InverseLimitsWKLvsACA}
The formation of the compatible-sequence tree requires only the supplied finite system. Additional arithmetical comprehension may enter when the finite layers themselves must be extracted from arithmetic definitions, or when one forms stable images.

No set containing all paths is formed in second-order arithmetic. Each path is an individual set, and algebraic operations on paths are induced by the compatible finite-level operations.
\end{remark}

\begin{definition}[Witnessed sequential Mittag--Leffler condition]
\label{def:WitnessedSequentialMittagLeffler}
Let \((A_n,\alpha_n)\) be a coded inverse system of countable abelian groups. For \(m\geq n\), let \(\alpha_{m,n}\) denote the composite transition map.

A witnessed sequential Mittag--Leffler condition consists of a supplied total map \(\lambda\colon\N\to\N\), with \(\lambda(n)\geq n\), such that
\[
  \forall n\,\forall m\geq\lambda(n)\,
  \operatorname{im}(\alpha_{m,n})
  =
  \operatorname{im}(\alpha_{\lambda(n),n}).
\]
The map \(\lambda\) is part of the second-order input unless its construction has been proved in the chosen subsystem.
\end{definition}

\begin{remark}[Production of stabilization witnesses]
\label{rem:WitnessedMLProduction}
For finite groups, each individual image chain eventually stabilizes. Uniform production of a map witnessing permanent stabilization is a further requirement.

Equality of consecutive images can be followed by a later strict decrease. A search that stops at the first equality therefore supplies no permanent stabilization witness. The unrestricted witness-production principle has the exact calibration given in Theorem~\ref{thm:UniformFiniteMLACA}.
\end{remark}

\begin{proposition}[Witnessed sequential Mittag--Leffler exactness]
\label{prop:WitnessedSequentialMittagLefflerExactness}
Work in \(\ACA\). Let
\[
  0\longrightarrow A_n
  \longrightarrow B_n
  \longrightarrow C_n
  \longrightarrow 0
\]
be a coded short exact sequence of inverse systems of countable abelian groups. Suppose that a Mittag--Leffler witness for \((A_n)\) is supplied. Then
\[
  0\longrightarrow\varprojlim A_n
  \longrightarrow\varprojlim B_n
  \longrightarrow\varprojlim C_n
  \longrightarrow 0
\]
is exact.

For finite groups with explicit tables and a supplied stabilization map, the lifting construction is available in \(\RCA\).
\end{proposition}

\begin{proof}
Left exactness follows coordinatewise. Let \(c=(c_n)\) be a compatible element of \(\varprojlim C_n\), and let
\[
  B'_n=\{b\in B_n:b\mapsto c_n\}.
\]
Each \(B'_n\) is non-empty. Replace the supplied witness by a larger one when necessary, and put
\[
  P_n=\operatorname{im}(B'_{\lambda(n)}\to B'_n).
\]
For \(m\geq\lambda(n)\), the image of \(B'_m\) is a non-empty coset of the image of \(A_m\) in \(A_n\). The Mittag--Leffler hypothesis makes these cosets equal. Hence \(P_n\) is the permanent image.

The maps \(P_{n+1}\to P_n\) are surjective. To lift an element of \(P_n\), choose a stage at least \(\lambda(n)\), \(\lambda(n+1)\), and \(n+1\), and use a representative at that stage. Its image in \(B'_{n+1}\) lies in \(P_{n+1}\).

Arithmetical comprehension forms the sets \(P_n\). Least-preimage recursion then gives a compatible lifting of \(c\). For finite groups, the sets \(P_n\) are computed from finite tables and the supplied witness, so the same construction lies in \(\RCA\).
\end{proof}

\begin{remark}[Surjective systems in arithmetic]
\label{rem:SurjectiveTransitionMaps}
The transition maps defining Tate modules are surjective. The restriction maps between finite Galois groups in a nested Galois tower are also surjective.

For Selmer groups and their duals, surjectivity depends upon the transition maps and control statements being used. It must be proved for the particular presentation. No general surjectivity assertion for every finite-layer Selmer system is assumed here.
\end{remark}

The coding of a cyclotomic Selmer module as a compact module and its presentation as a finitely generated torsion \(\Lambda\)-module belong to different stages. A finite presentation over \(\Lambda\), and a witness for its torsion property, remain arithmetic inputs to Theorem~\ref{thm:IwasawaStructureACA}.

\section{Separable function spaces and complex analysis}
\label{subsec:SeparableFunctionSpaces}

The analytic theory of $L$-functions, the spectral decomposition of automorphic forms, and the construction of $p$-adic $L$-functions all invoke function spaces -- $L^2$-spaces, spaces of holomorphic functions, spaces of $p$-adic measures. In the classical presentation, these function spaces are constructed using the power set axiom (to form the space of all measurable or holomorphic maps satisfying given bounds) and the axiom of countable choice (to construct completions).

Within reverse mathematics, the treatment of function spaces proceeds through the theory of complete separable metric spaces (``Polish spaces''). A complete separable metric space is coded by a countable dense subset together with the metric restricted to that subset. A point of the space is a Cauchy name, that is, a sequence drawn from the dense subset with a prescribed rate of convergence, and equality of points is the induced relation between names. No set of equivalence classes is formed. This representation and the elementary operations upon it are available in $\RCA$. The development of continuous maps, integration, and basic spectral theory on coded Polish spaces has been carried out within $\ACA$ and within $\PiCA$ in the literature on reverse analysis~\cite{Simpson2009Subsystems}.

For the analytic theory of \(L\)-functions, the relevant spaces of holomorphic functions are separable in the topology of uniform convergence on compact subsets. Proposition~\ref{prop:ComputabilityLValues} gives the central derivative computation for a fixed modular elliptic curve in \(\RCA\), relative to its Mellin datum. Proposition~\ref{prop:CompactnessBoundary} below supplies a comparison with general compactness principles for coded continuous maps.

A formal demarcation of what the subsystems of second-order arithmetic provide in the way of compactness -- and where they cease to provide it -- will be useful for the analysis that follows in Chapter~\ref{sec:Gap}.

\begin{proposition}[The compactness boundary at $\WKL$]
\label{prop:CompactnessBoundary}
Over $\RCA$, the following are equivalent to $\WKL$~\textup{\cite{Simpson2009Subsystems}}:
\begin{enumerate}[label=\textup{(\roman*)}]
\item The Heine--Borel covering property for $[0,1]$ -- every sequence
of open intervals covering $[0,1]$ admits a finite subcovering.

\item Every continuous real-valued map on a non-empty coded compact
separable metric space is bounded and attains its bounds. Here the code for compactness is part of the input, for instance through a displayed total-boundedness modulus.

\item Every continuous real-valued map on $[0,1]$ is uniformly
continuous.
\end{enumerate}
\end{proposition}

These equivalences delineate a sharp boundary. The compactness principles of \(\WKL\) apply to continuous maps on compact separable metric spaces and suffice for bounded computations on compact domains, such as certified integration on a fixed interval and uniform estimates for exponentially convergent series.

For the Mellin integral attached to a fixed modular elliptic curve, one first truncates to a compact interval and bounds the remaining tail by exponential decay. The compact integral has an explicit modulus, and the tail is controlled by the elementary majorants of Lemma~\ref{lem:ElementaryExponentialTails}. Proposition~\ref{prop:ComputabilityLValues} therefore carries out this calculation in~\(\RCA\), relative to the supplied Mellin datum. The general compactness equivalences retain their role as comparisons for analytic constructions whose moduli have yet to be obtained.

The principles above do not by themselves supply estimates on non-compact domains. The Phragm\'en--Lindel\"of estimates that control holomorphic maps on unbounded strips, and the density theorems for zeros in the critical strip, require additional analysis whose reverse-mathematical cost is not determined here.

Whether the broader analytic apparatus -- the meromorphic continuation as a global object, uniform estimates over families, the construction of $p$-adic $L$-functions -- admits treatment at this level is a separate and more difficult question (see Remark~\ref{rem:AnalysisFloor}).

For a fixed modular elliptic curve, the computability of the central derivatives~\(L^{(k)}(E,1)\), uniformly in~\(k\), is established in Proposition~\ref{prop:ComputabilityLValues}. Relative to the central Mellin computation datum supplied by modularity, the proof there gives the convergence and correctness of the algorithm in~\(\RCA\), and therefore also in~\(\ACA\). The open analytic work begins at the family level, with uniform continuation, non-compact estimates, and the analytic input to effective Chebotarev.

\begin{remark}[The Mellin decomposition for fixed curves]
\label{rem:ExactSubsystemAnalytic}
The fixed-curve Mellin decomposition described above -- compact piece plus exponentially small tail -- governs the pointwise central-value computation. The family-level analytic questions named in Remark~\ref{rem:AnalysisFloor} are not touched by this decomposition.
\end{remark}

\begin{remark}[Spectral theory and automorphic forms]
\label{rem:SpectralTheoryAutomorphicForms}
A deeper question arises for the spectral decomposition of automorphic forms. The relevant operators are unbounded and act on non-compact quotients. The obstruction lies in the unboundedness of the operators and in the non-compactness of the quotient, rather than in the presence of continuous spectrum, which the bounded theory accommodates. The bounded spectral theorems formalized in reverse mathematics concern coded separable Hilbert spaces and bounded operators \cite{Brown1987, AvigadSimic2006}. Those methods do not transfer directly to the automorphic decomposition on a non-compact arithmetic quotient. There the Laplacian is unbounded and requires a specified domain, the quotient has cuspidal ends, and the Eisenstein spectrum is controlled by analytic continuation and growth estimates on unbounded domains. The Maass--Selberg relations govern the growth of integral kernels along these cuspidal regions, and the poles of the intertwining operators are tied to the analytic behavior of automorphic \(L\)-functions. Whether this passage lies within \(\ATR\), within \(\PiCA\), or beyond the presently studied systems remains undetermined.
\end{remark}

\chapter{The Iwasawa Side: The Structure Theorem}
\label{sec:IwasawaStructureACA}

The preceding chapter establishes that the inverse systems appearing in Iwasawa theory admit natural codings in second-order arithmetic. One algebraic theorem remains too important to leave at the level of expectation. In the cyclotomic main conjecture, once the arithmetic and automorphic constructions have produced a finitely generated torsion module over the Iwasawa algebra
\[
  \Lambda=\mathcal{O}\llbracket\Gamma\rrbracket
  \cong \mathcal{O}\llbracket T\rrbracket
\]
where \(\Gamma\cong\Z_p\) is the Galois group of the cyclotomic \(\Z_p\)-extension and \(T=\gamma-1\) for a chosen topological generator~\(\gamma\) of~\(\Gamma\), the descent then rests upon the structure theorem for such modules up to pseudo-isomorphism.

This theorem is purely algebraic. Its proof uses Weierstrass preparation, localization at height-one primes, and elementary divisors over discrete valuation rings. The spectral theory and the comparison theorems enter earlier, when the Selmer module, the \(p\)-adic \(L\)-function, and the divisibility of characteristic ideals are constructed.

The purpose of this chapter is to separate that algebraic Iwasawa layer from the analytic and automorphic burdens. The result below is an \(\ACA\)-upper-bound theorem relative to the effective local algebra package \(\mathsf{IwAlg}(\Lambda)\) and a witnessed torsion presentation. It does not give a reversal to \(\ACA\), and the exact lower bound may well be smaller because the ring has fixed Krull dimension two. It does show that the passage from the supplied operations to the elementary decomposition need not remain among the open spectral-theoretic or sheaf-theoretic dependencies, while production of the package remains open.

\section{Coded Iwasawa algebras and torsion presentations}
\label{subsec:CodedIwasawaAlgebras}

Let \(p\) be a prime and let \(\mathcal O\) be the ring of integers in a finite extension of~\(\Q_p\), with uniformizer~\(\varpi\) and finite residue field~\(k\). We use the standard code for \(\mathcal O\) as a complete discrete valuation ring. An element of \(\mathcal O\) is represented by a fast \(p\)-adic Cauchy name, and the valuation, addition, multiplication, and equality predicates are arithmetical in this code.

The one-variable Iwasawa algebra is
\[
  \Lambda=\mathcal O\llbracket T\rrbracket
\]
with maximal ideal
\[
  \mathfrak m=(\varpi,T).
\]
An element of~\(\Lambda\) is coded by a sequence
\[
  a=(a_0,a_1,a_2,\ldots)
  \qquad a_i\in\mathcal O
\]
representing the series \(\sum_i a_iT^i\). Addition and multiplication are given coefficientwise and by the Cauchy product. The coefficient of~\(T^n\) in a product involves only finitely many summands, and so the ring operations are arithmetical in the codes.

\begin{definition}[Torsion presentations over the Iwasawa algebra]
\label{def:IwasawaTorsionPresentation}
A \emph{coded finitely presented \(\Lambda\)-module} is a finite matrix
\[
  A\in M_{b\times a}(\Lambda)
\]
together with the quotient presentation
\[
  \Lambda^a
  \xrightarrow{\;A\;}
  \Lambda^b
  \longrightarrow X_A
  \longrightarrow 0.
\]

A choice of \(b\) columns calls for \(a\geq b\), and that inequality is carried as an explicit conjunct below, so the search over \(J\) runs over a bounded and non-empty range. When \(a<b\) the image of~\(A\) has \(\Lambda\)-rank at most~\(a\), so \(X_A\) has positive rank and is not torsion. For a choice \(J\) of \(b\) columns of \(A\), write
\[
  \Delta_J(A)\in \Lambda
\]
for the corresponding \(b\times b\) minor. We write
\[
  \mathsf{NZMinor}(A,J,n,\nu)
\]
for the finite assertion that the coefficient of \(T^n\) in \(\Delta_J(A)\) has \(\varpi\)-adic valuation exactly~\(\nu\). This assertion is checked by congruences modulo \(\varpi^{\nu+1}\).

The presentation satisfies the \emph{full-rank torsion condition} if
\[
  \mathsf{TorsPres}(A)
  \quad\Longleftrightarrow\quad
  a\geq b
  \;\wedge\;
  \exists J\,\exists n\,\exists \nu\,
  \mathsf{NZMinor}(A,J,n,\nu).
\]
A \emph{torsion witness} for \(A\) is such a triple
\[
  (J,n,\nu)
\]
or, equivalently, the displayed non-zero minor together with its non-vanishing certificate.

If \(\mathsf{TorsPres}(A)\) holds, then \(\ACA\) chooses the least torsion witness in the fixed enumeration of triples. With this witness, the matrix~\(A\) has rank~\(b\) over \(\operatorname{Frac}(\Lambda)\), and therefore
\[
  X_A\otimes_\Lambda \operatorname{Frac}(\Lambda)=0.
\]
Thus the module \(X_A\) is torsion.

Conversely, if the co-kernel of \(A\) is torsion, then the map
\[
  \Lambda^a\longrightarrow \Lambda^b
\]
has rank~\(b\) after tensoring with \(\operatorname{Frac}(\Lambda)\). Hence some \(b\times b\) minor is non-zero. The predicate \(\mathsf{TorsPres}(A)\) is therefore the arithmetical form of the torsion condition for the displayed presentation.
\end{definition}

\begin{definition}[Finite modules and pseudo-isomorphisms]
\label{def:IwasawaPseudoIsomorphism}
A finitely generated \(\Lambda\)-module~\(N\) is \emph{finite} if there is an integer~\(r\) and a finite list of representatives showing that
\[
  \mathfrak m^r N=0
\]
and that \(N\) is finite as a module over the finite ring \(\Lambda/\mathfrak m^r\).

A homomorphism
\[
  u\colon X\longrightarrow Y
\]
between finitely generated torsion \(\Lambda\)-modules is a \emph{pseudo-isomorphism from~\(X\) to~\(Y\)} if its kernel and co-kernel are finite in the sense above. This is a directed relation, and we call \(X\) and \(Y\) \emph{pseudo-isomorphic} when the relation it generates holds between them. On the finitely generated torsion modules considered here the directed relation is classically symmetric, as Remark~\ref{rem:IwasawaStructureScope} discusses, while the arrow constructed in Theorem~\ref{thm:IwasawaStructureACA} runs from the elementary module to the presented one.
\end{definition}

\begin{remark}[Pseudo-null and finite modules]
\label{rem:PseudoNullFiniteIwasawa}
For the ring \(\Lambda=\mathcal O\llbracket T\rrbracket\), the pseudo-null finitely generated modules are precisely the finite modules. In the coded proof this is the dimension-two fact that a finitely generated module whose localization at every height-one prime vanishes is supported only at~\(\mathfrak m\), hence is killed by some power of~\(\mathfrak m\). Since the residue field is finite, finite length then means finite underlying set.
\end{remark}

\begin{definition}[Effective one-variable Iwasawa local algebra package]
\label{def:EffectiveIwasawaLocalAlgebraPackage}
Let
\[
  \Lambda=\mathcal O\llbracket T\rrbracket
\]
where \(\mathcal O\) is a coded complete discrete valuation ring with uniformizer~\(\varpi\). An \emph{effective one-variable Iwasawa local algebra package}, denoted \(\mathsf{IwAlg}(\Lambda)\), is a collection of operations and finite transcript formats with the following components. The operations are read relative to supplied arithmetical name data for the completed coefficients, and their totality and correctness stand among the hypotheses of the package.

\begin{enumerate}[label=\textup{(\roman*)}]
\item Weierstrass division by a distinguished polynomial, with finite
congruence transcripts for the quotient and remainder at every requested \(\varpi\)-adic precision.

\item Weierstrass preparation and factorization of distinguished
polynomials into irreducible distinguished polynomials, with Hensel-lifting transcripts and uniqueness checks.

\item standard-basis reduction for finitely generated ideals and
submodules of finite free \(\Lambda\)-modules, with termination transcripts for the fixed two-parameter monomial order on exponent pairs
\[
  (\alpha,\beta)\in\N^2
\]

\item algorithms, with finite verification transcripts, for kernels,
images, co-kernels, syzygies, sums, intersections, ideal quotients, annihilators, Fitting ideals, and membership certificates for finitely generated ideals and submodules.

\item height-one localization at \(\varpi\) and at irreducible
distinguished polynomials, with Smith reduction over the resulting discrete valuation rings.

\item denominator clearing for height-one localized module data. More
explicitly, if \(f\) is a height-one prime generator, if \(x/s\) is a localized element with \(s\notin(f)\), and if a localized relation
\[
  f^e(x/s)=0
\]
holds in a localized finitely presented module, then the package produces an element \(t\notin(f)\) and a finite membership transcript proving
\[
  t f^e x=0
\]
in the original module. The same operation is supplied for finite lists of localized generators and for maps obtained from Smith normal form.

\item a zero-dimensional support test. From a finitely presented
module whose localization at every height-one prime vanishes, the package produces positive integers \(c,d\) and membership certificates
\[
  \varpi^c\in\operatorname{Ann}_\Lambda(N)
  \qquad\text{and}\qquad
  T^d\in\operatorname{Ann}_\Lambda(N).
\]
\end{enumerate}

For the internal use of \(\mathsf{IwAlg}(\Lambda)\), each operation has a specified arithmetical formula \(R_{\mathrm{op}}(X,Y)\) relating codes for its input and output. A finite list of completed names is represented by one joined set, with \(X_i=\{n:\langle i,n\rangle\in X\}\). The package supplies the existence and correctness assertions for the operations in their uniform finite-list form
\[
  \forall r\,\forall X\,
  \Bigl(
    \forall i<r\,\mathsf{In}_{\mathrm{op}}(X_i)
    \longrightarrow
    \exists Y\,\forall i<r\,R_{\mathrm{op}}(X_i,Y_i)
  \Bigr).
\]
Number parameters and fixed set parameters are suppressed. Each input section contains the ring, prime, presentation, and other data required by that operation. The specification includes the interpretation of the output and the identities used in the subsequent arguments. These assertions belong to the hypotheses of the package.
\end{definition}

\parahead{Scope of the package} The operations of Definition~\ref{def:EffectiveIwasawaLocalAlgebraPackage} are not claimed to be ordinary uniform terminating algorithms on arbitrary completed names. Such a claim would fail already for the zero test, since a name whose \(\varpi\)-adic approximations are computed by simulating a machine through the corresponding number of steps is zero exactly when that machine does not halt. The internal derivation of the existence and correctness assertions from the bare presentation of \(\Lambda\) remains a separate obligation.

In the finite-list assertion, the case \(r=1\) supplies an individual output. For larger \(r\), the assertion supplies one joined output for all entries of an internally finite input list, including lists whose length depends upon the presentation matrix. The proof of Theorem~\ref{thm:IwasawaStructureACA} uses a fixed succession of these finite-list operations. In particular, the local Smith data are supplied together for the height-one primes in the factorization of a chosen minor, and the denominator-clearing data are supplied together for the resulting list of elementary generators. The joined outputs permit the formation of the global matrix and its certificates within the same second-order code.

For identities over completed coefficients, the finite transcript at a requested precision verifies the corresponding congruence. Equality in \(\Lambda\) requires agreement at every precision, or an internal derivation of that agreement from the supplied correctness hypotheses. This distinction is retained throughout the local algebra construction.

\section{The commutative algebra available in \texorpdfstring{$\ACA$}{ACA0}}
\label{subsec:IwasawaCommutativeAlgebraACA}

The structure theorem rests on algebraic facts about \(\Lambda\) whose classical development may be found in Washington~\cite[Chapter 13]{Washington1997} and Bourbaki~\cite[Chapter VII]{BourbakiCommutative1998}. The argument below uses these facts through the effective local algebra package of Definition~\ref{def:EffectiveIwasawaLocalAlgebraPackage}. Relative to that package and the completed coefficient names, the downstream construction is carried out in~\(\ACA\).

\begin{certproposition}[Verification of the Iwasawa local algebra package]
\label{prop:IwasawaWeierstrassACA}
Over~\(\ACA\), the supplied transcripts named in
\[
  \mathsf{IwAlg}(\Lambda)
\]
are verifiable from their codes. Thus, if the effective one-variable Iwasawa local algebra package \(\mathsf{IwAlg}(\Lambda)\) of Definition~\ref{def:EffectiveIwasawaLocalAlgebraPackage} is part of the input, then \(\ACA\) may use the following operations on \(\Lambda=\mathcal O\llbracket T\rrbracket\):
\begin{enumerate}[label=\textup{(\roman*)}]
\item Weierstrass division, preparation, and factorization.

\item standard-basis reduction for finitely generated ideals and
submodules.

\item the coherent algebra operations listed in
Definition~\ref{def:EffectiveIwasawaLocalAlgebraPackage}.

\item height-one Smith reduction, denominator clearing for localized
module data, and the zero-dimensional support test.
\end{enumerate}
This is a certificate-verification statement. It does not assert that \(\ACA\) produces the package \(\mathsf{IwAlg}(\Lambda)\) from the bare code of~\(\Lambda\).
\end{certproposition}

\begin{proof}
At each requested precision, the congruences, matrix calculations, and reduction steps in a supplied transcript are finite checks. An identity involving completed entries is read through all precisions, as in Convention~\ref{conv:FiniteTranscriptsCompletedNames}. Its validity follows from the corresponding correctness hypothesis of \(\mathsf{IwAlg}(\Lambda)\).

The finite-list existence assertions of Definition~\ref{def:EffectiveIwasawaLocalAlgebraPackage} supply joined output names for the finite families of operations used below. A fixed succession of these assertions supplies the local reductions, the cleared generators, and the kernel and co-kernel data. Arithmetical comprehension forms the matrices and completed names defined arithmetically from these joined outputs. The production of the finite-list existence and correctness assertions from the bare presentation of \(\Lambda\) remains outside this proposition.
\end{proof}

\begin{certlemma}[Elementary divisors after height-one localization]
\label{lem:IwasawaDVRSmithACA}
Work over~\(\ACA\), and assume the effective one-variable Iwasawa local algebra package
\[
  \mathsf{IwAlg}(\Lambda).
\]
Let \(f\) be either~\(\varpi\) or an irreducible distinguished polynomial. Then the localization
\[
  \Lambda_{(f)}
\]
is a coded discrete valuation ring with uniformizer~\(f\). Since \(\Lambda\) is an integral domain, a fraction is coded by a pair \((r,s)\) with \(s\notin(f)\), and \((r,s)\sim(r',s')\) exactly when \(rs'=r's\). The localization therefore adds no complexity beyond that of equality in \(\Lambda\) itself, which for completed names is \(\Pi^0_1\) and not decidable. This is not a countable coded ring with decidable equality in the sense of \S\ref{subsec:AlgebraicClosuresCountable}, and the reduction below acts on a finite matrix of such elements through the supplied operations of \(\mathsf{IwAlg}(\Lambda)\). Given a torsion presentation~\(A\) as in Definition~\ref{def:IwasawaTorsionPresentation}, \(\ACA\) proves that there are uniquely determined integers
\[
  e_{f,1}\geq e_{f,2}\geq \cdots \geq e_{f,r_f}>0
\]
such that
\[
  (X_A)_{(f)}
  \cong
  \bigoplus_{i=1}^{r_f}
  \Lambda_{(f)}/(f^{e_{f,i}}).
\]
\end{certlemma}

\begin{proof}
The localization operation in \(\mathsf{IwAlg}(\Lambda)\) supplies the coded discrete valuation ring \(\Lambda_{(f)}\) and its valuation properties. The Smith operation supplies the diagonal presentation and the row-and-column transformation matrices, together with their correctness identities. Its finite-list form supplies these data jointly when the prime \(f\) ranges over a supplied finite list.

The full-rank torsion condition excludes a free summand after localization. Diagonal entries that are units contribute zero modules, and the remaining entries give the positive exponents displayed in the statement. The supplied identities verify the decomposition over the discrete valuation ring. Uniqueness follows from uniqueness of its elementary divisors. Thus the argument uses the Smith outputs through the existence and correctness hypotheses of the package.
\end{proof}

\begin{lemma}[Effective finite-support certificate]
\label{lem:IwasawaFiniteSupportCertificateACA}
Over~\(\ACA\), let
\[
  \Lambda=\mathcal O\llbracket T\rrbracket
  \qquad\text{and}\qquad
  \mathfrak m=(\varpi,T).
\]
Let \(N\) be a coded finitely presented \(\Lambda\)-module, given by a presentation
\[
  \Lambda^a
  \xrightarrow{\;A\;}
  \Lambda^b
  \longrightarrow N
  \longrightarrow 0.
\]
Suppose that the code contains a finite-support certificate for~\(N\), consisting of the following data:
\begin{enumerate}[label=\textup{(\roman*)}]
\item elements
\[
  h_1,\ldots,h_s\in\Lambda
\]
and, for each \(j\), a matrix
\[
  B_j\in M_{a\times b}(\Lambda)
\]
such that
\[
  A B_j = h_j I_b
\]
Thus each \(h_j\) annihilates~\(N\).

\item positive integers \(c\) and \(d\), together with coefficients
\[
  u_1,\ldots,u_s,\ v_1,\ldots,v_s\in\Lambda
\]
such that
\[
  \varpi^c=\sum_{j=1}^s u_j h_j
  \qquad\text{and}\qquad
  T^d=\sum_{j=1}^s v_j h_j.
\]
\end{enumerate}
Then \(\ACA\) produces an explicit integer~\(r\) such that
\[
  \mathfrak m^rN=0.
\]
In fact one may take
\[
  r=c+d-1.
\]
Consequently \(N\) is finite in the sense of Definition~\ref{def:IwasawaPseudoIsomorphism}.

In applications, the displayed certificate may be obtained from height-one local vanishing by clearing the finitely many denominators that occur and then applying the standard-basis calculation in \(\mathcal O\llbracket T\rrbracket\). The lemma itself begins after that finite transcript has been supplied.
\end{lemma}

\begin{proof}
Let
\[
  e_1,\ldots,e_b
\]
be the standard basis of the free module~\(\Lambda^b\). The identity
\[
  A B_j=h_j I_b
\]
means that, for every~\(q\leq b\),
\[
  h_j e_q=A(B_j e_q).
\]
Thus the class of \(h_j e_q\) in the quotient module~\(N\) is zero. Since this holds for every basis element, multiplication by~\(h_j\) is zero on~\(N\). Hence the ideal
\[
  I=(h_1,\ldots,h_s)
\]
annihilates~\(N\).

The certificate also gives
\[
  \varpi^c=\sum_{j=1}^s u_jh_j
  \qquad\text{and}\qquad
  T^d=\sum_{j=1}^s v_jh_j
\]
so that
\[
  \varpi^c\in I
  \qquad\text{and}\qquad
  T^d\in I.
\]
Put
\[
  r=c+d-1.
\]
The ideal \(\mathfrak m^r=(\varpi,T)^r\) is generated by the monomials
\[
  \varpi^\alpha T^\beta
  \qquad\text{with}\qquad
  \alpha+\beta=r.
\]
If \(\alpha<c\), then \(\beta\geq d\). If \(\beta<d\), then \(\alpha\geq c\). Hence every such monomial is divisible either by \(\varpi^c\) or by~\(T^d\). It follows that
\[
  \mathfrak m^r\subseteq I.
\]
Since \(I\) annihilates~\(N\), one obtains
\[
  \mathfrak m^rN=0.
\]

It remains only to verify that the quotient is finite in the coded sense. The module~\(N\) is generated by the images of \(e_1,\ldots,e_b\), and \(\mathfrak m^rN=0\). Therefore \(N\) is a quotient of
\[
  (\Lambda/\mathfrak m^r)^b.
\]
The ring \(\Lambda/\mathfrak m^r\) is finite, since every class has a representative that is a finite sum of monomials
\[
  \varpi^\alpha T^\beta
  \qquad\text{with}\qquad
  \alpha+\beta<r
\]
with coefficients reduced modulo a finite power of~\(\varpi\). The residue field is finite, so there are only finitely many such representatives. Thus \(N\) is finite as a set.

All verifications are finite matrix identities, finite ideal membership checks, or finite reductions modulo~\(\mathfrak m^r\). They are arithmetical in the Cauchy names for the displayed elements. Hence \(\ACA\) verifies the certificate and produces the integer \(r=c+d-1\).
\end{proof}

\begin{definition}[Local-global pseudo-isomorphism transcript]
\label{def:IwasawaLocalGlobalTranscript}
Let \(X\) and \(Y\) be coded finitely presented torsion \(\Lambda\)-modules. A \emph{local-global pseudo-isomorphism transcript} from \(X\) to~\(Y\) consists of the following finite data:
\begin{enumerate}[label=\textup{(\roman*)}]
\item a matrix over~\(\Lambda\), compatible with the two
presentations, which gives a homomorphism
\[
  u\colon X\longrightarrow Y.
\]

\item finite presentation matrices for \(\ker(u)\) and
\(\operatorname{coker}(u)\), computed from the presentations of \(X\), \(Y\), and the matrix for~\(u\).

\item a finite-support certificate, in the sense of
Lemma~\ref{lem:IwasawaFiniteSupportCertificateACA}, for \(\ker(u)\).

\item a finite-support certificate, in the sense of
Lemma~\ref{lem:IwasawaFiniteSupportCertificateACA}, for \(\operatorname{coker}(u)\).
\end{enumerate}
The transcript is checked by finite matrix identities, finite standard-basis reductions in \(\mathcal O\llbracket T\rrbracket\), and the finite-support certificates just named.
\end{definition}

\begin{certlemma}[Witnessed local-global pseudo-isomorphism]
\label{lem:IwasawaLocalGlobalPseudoACA}
Over~\(\ACA\), let \(X\) and \(Y\) be coded finitely presented torsion \(\Lambda\)-modules. If a local-global pseudo-isomorphism transcript from \(X\) to~\(Y\), in the sense of Definition~\ref{def:IwasawaLocalGlobalTranscript}, is supplied, then \(X\) and \(Y\) are pseudo-isomorphic.
\end{certlemma}

\begin{proof}
The first part of the transcript gives a homomorphism
\[
  u\colon X\longrightarrow Y.
\]
The second part gives finite presentations for its kernel and co-kernel. The third and fourth parts give finite-support certificates for these two modules. By Lemma~\ref{lem:IwasawaFiniteSupportCertificateACA}, \(\ACA\) produces integers
\[
  r_{\ker}
  \qquad\text{and}\qquad
  r_{\operatorname{coker}}
\]
such that
\[
  \mathfrak m^{r_{\ker}}\ker(u)=0
  \qquad\text{and}\qquad
  \mathfrak m^{r_{\operatorname{coker}}}\operatorname{coker}(u)=0.
\]
Thus the kernel and co-kernel are finite in the sense of Definition~\ref{def:IwasawaPseudoIsomorphism}. Hence \(u\) is a pseudo-isomorphism.
\end{proof}

\begin{certlemma}[Effective coherent algebra from the Iwasawa package]
\label{lem:IwasawaEffectiveCoherentAlgebraACA}
Over~\(\ACA\), assume
\[
  \mathsf{IwAlg}(\Lambda).
\]
Then the following operations on finitely generated submodules of finite free \(\Lambda\)-modules are available from finite presentation matrices:

\begin{enumerate}[label=\textup{(\roman*)}]
\item kernels, images, co-kernels, and syzygy modules.

\item sums and intersections of finitely generated submodules.

\item ideal quotients and annihilator ideals.

\item Fitting ideals.

\item membership certificates for finitely generated ideals and
submodules.

\item finite presentations for the kernel and co-kernel of a
homomorphism between finitely presented modules.
\end{enumerate}

Moreover, when an element \(h\in\Lambda\) is produced as an element of the annihilator of a module
\[
  \Lambda^a
  \xrightarrow{\;A\;}
  \Lambda^b
  \longrightarrow N
  \longrightarrow 0
\]
the construction also produces a matrix
\[
  B_h\in M_{a\times b}(\Lambda)
\]
such that
\[
  AB_h=hI_b.
\]
\end{certlemma}

\begin{proof}
These are precisely the coherent algebra operations included in \(\mathsf{IwAlg}(\Lambda)\). Proposition~\ref{prop:IwasawaWeierstrassACA} shows that their finite transcripts are verified in~\(\ACA\).
\end{proof}

\begin{certlemma}[Finite support from height-one local vanishing]
\label{lem:IwasawaFiniteSupportFromLocalVanishingACA}
Work over~\(\ACA\), and assume
\[
  \mathsf{IwAlg}(\Lambda).
\]
Let \(N\) be a coded finitely presented \(\Lambda\)-module, given by
\[
  \Lambda^a
  \xrightarrow{\;A\;}
  \Lambda^b
  \longrightarrow N
  \longrightarrow 0.
\]
Suppose that
\[
  N_{(f)}=0
\]
for every height-one prime generator \(f\), where \(f\) is either \(\varpi\) or an irreducible distinguished polynomial. Then \(\ACA\) produces a finite-support certificate for \(N\) in the sense of Lemma~\ref{lem:IwasawaFiniteSupportCertificateACA}. In particular, \(\ACA\) produces positive integers \(c,d\) such that
\[
  \varpi^cN=0
  \qquad\text{and}\qquad
  T^dN=0
\]
and hence produces an integer \(r\) such that
\[
  \mathfrak m^rN=0.
\]
\end{certlemma}

\begin{proof}
By Lemma~\ref{lem:IwasawaEffectiveCoherentAlgebraACA}, \(\ACA\) computes the annihilator ideal
\[
  I=\operatorname{Ann}_\Lambda(N)
\]
together with generators
\[
  h_1,\ldots,h_s
\]
and matrices \(B_j\) satisfying
\[
  AB_j=h_jI_b.
\]

The local vanishing hypothesis says that the support of \(N\) has no height-one point. Since \(\Lambda\) is a two-dimensional regular local domain, the zero-dimensional support test included in \(\mathsf{IwAlg}(\Lambda)\) produces positive integers \(c,d\) and membership certificates
\[
  \varpi^c\in I
  \qquad\text{and}\qquad
  T^d\in I
\]
where
\[
  I=\operatorname{Ann}_\Lambda(N).
\]

The membership certificates for
\[
  \varpi^c\in (h_1,\ldots,h_s)
  \qquad\text{and}\qquad
  T^d\in (h_1,\ldots,h_s)
\]
give elements \(u_j,v_j\in\Lambda\) such that
\[
  \varpi^c=\sum_{j=1}^s u_jh_j
  \qquad\text{and}\qquad
  T^d=\sum_{j=1}^s v_jh_j.
\]
Together with the matrices \(B_j\), these form the finite-support certificate of Lemma~\ref{lem:IwasawaFiniteSupportCertificateACA}. That lemma then gives
\[
  \mathfrak m^{c+d-1}N=0.
\]
\end{proof}

\begin{remark}[The transcript as a certificate of local-global passage]
\label{rem:IwasawaLocalGlobalTranscriptBurden}
The transcript in Definition~\ref{def:IwasawaLocalGlobalTranscript} is a certificate format for the passage from height-one local elementary data to a global pseudo-isomorphism over~\(\Lambda\). It contains four pieces of finite information: the matrix defining the global homomorphism, the finite presentations of its kernel and co-kernel, and the finite-support certificates that show that those two modules are finite.

In the proof of Theorem~\ref{thm:IwasawaStructureACA}, this transcript is produced in \(\ACA\). Local Smith reduction at the finitely many height-one primes dividing a non-zero presentation minor gives the elementary local data. Denominator clearing turns these local generators into a global map from the elementary module. Finally, Lemma~\ref{lem:IwasawaFiniteSupportFromLocalVanishingACA} turns height-one local vanishing of the kernel and co-kernel into explicit powers of the maximal ideal that annihilate them.

The transcript represents the finite certificate by which the construction proves that the produced map is a pseudo-isomorphism, rather than an additional arithmetic hypothesis on the module. The only torsion datum needed at the start is the arithmetical condition \(\mathsf{TorsPres}(A)\) of Definition~\ref{def:IwasawaTorsionPresentation}, or equivalently the existence of a non-zero full-rank minor of the presentation matrix.
\end{remark}

\begin{certlemma}[Production of the local-global pseudo-isomorphism]
\label{lem:IwasawaLocalDataDeterminePseudoACA}
Work over~\(\ACA\), and assume
\[
  \mathsf{IwAlg}(\Lambda).
\]
Let
\[
  A\in M_{b\times a}(\Lambda)
\]
be a coded finite presentation satisfying \(\mathsf{TorsPres}(A)\), and let
\[
  X_A=\operatorname{coker}(A).
\]
Then \(\ACA\) produces the following data:
\begin{enumerate}[label=\textup{(\roman*)}]
\item finitely many height-one prime generators
\[
  f_1,\ldots,f_s
\]
each of which is either \(\varpi\) or an irreducible distinguished polynomial.

\item positive integers
\[
  e_{j,1}\geq e_{j,2}\geq \cdots \geq e_{j,r_j}
  \qquad (1\leq j\leq s).
\]

\item the elementary module
\[
  E_A=
  \bigoplus_{j=1}^{s}
  \bigoplus_{i=1}^{r_j}
  \Lambda/(f_j^{e_{j,i}}).
\]

\item a homomorphism
\[
  u\colon E_A\longrightarrow X_A.
\]

\item finite-support certificates for
\(\ker(u)\) and \(\operatorname{coker}(u)\).
\end{enumerate}
Consequently \(u\) is a pseudo-isomorphism. Equivalently, \(\ACA\) produces a local-global pseudo-isomorphism transcript from \(E_A\) to \(X_A\) in the sense of Definition~\ref{def:IwasawaLocalGlobalTranscript}.
\end{certlemma}

\begin{proof}
Since \(\mathsf{TorsPres}(A)\) holds, \(\ACA\) chooses the least torsion witness from Definition~\ref{def:IwasawaTorsionPresentation}. Let
\[
  \Delta_A\in\Lambda
\]
be the corresponding non-zero full-rank minor. By Proposition~\ref{prop:IwasawaWeierstrassACA}, factor
\[
  \Delta_A
  =
  u_0\prod_{j=1}^{s} f_j^{a_j}
\]
where \(u_0\) is a unit and the \(f_j\) are pairwise non-associated height-one prime generators. If the product is empty, then \(\Delta_A\) is a unit, the chosen minor is invertible over \(\Lambda\), and \(X_A=0\). In that case the result is immediate with \(E_A=0\).

Assume now that the list \(f_1,\ldots,f_s\) is non-empty. If \(f\) is a height-one prime generator not associated to one of the \(f_j\), then \(\Delta_A\) is a unit in \(\Lambda_{(f)}\). Hence
\[
  (X_A)_{(f)}=0.
\]

Apply the finite-list Smith operation of Definition~\ref{def:EffectiveIwasawaLocalAlgebraPackage} to the localized presentations at \(f_1,\ldots,f_s\). Lemma~\ref{lem:IwasawaDVRSmithACA} identifies the output at each prime. The local data are supplied as one joined code. The denominator-clearing operation below is likewise applied in its finite-list form to the elementary generators in this code. For each \(f_j\), the Smith output gives elementary divisors
\[
  e_{j,1}\geq e_{j,2}\geq \cdots \geq e_{j,r_j}>0
\]
and a local isomorphism
\[
  \phi_j\colon
  \bigoplus_{i=1}^{r_j}
  \Lambda_{(f_j)}/(f_j^{e_{j,i}})
  \xrightarrow{\;\sim\;}
  (X_A)_{(f_j)}.
\]
The Smith reduction is a finite row-and-column computation over the discrete valuation ring, and the transformation matrices are part of the output.

We now clear denominators. Let \(\epsilon_{j,i}\) be the standard generator of the summand
\[
  \Lambda/(f_j^{e_{j,i}}).
\]
The localized Smith transcript gives a representative
\[
  \phi_j(\epsilon_{j,i})=\frac{x_{j,i}}{s_{j,i}}
\]
with \(x_{j,i}\) represented by a vector in \(\Lambda^b\), and with \(s_{j,i}\notin(f_j)\). Since
\[
  f_j^{e_{j,i}}\phi_j(\epsilon_{j,i})=0
\]
in \((X_A)_{(f_j)}\), the denominator-clearing component of \(\mathsf{IwAlg}(\Lambda)\), specified in Definition~\ref{def:EffectiveIwasawaLocalAlgebraPackage}, produces an element
\[
  t_{j,i}\notin(f_j)
\]
and a finite membership certificate proving that
\[
  t_{j,i}f_j^{e_{j,i}}x_{j,i}=0
\]
in \(X_A\). Put
\[
  y_{j,i}=t_{j,i}x_{j,i}\in X_A.
\]
Then
\[
  f_j^{e_{j,i}}y_{j,i}=0.
\]
Thus the assignment
\[
  \epsilon_{j,i}\longmapsto y_{j,i}
\]
defines a homomorphism
\[
  \Lambda/(f_j^{e_{j,i}})\longrightarrow X_A.
\]
Taking the direct sum over all \(j\) and \(i\), one obtains a global map
\[
  u\colon E_A\longrightarrow X_A.
\]

We check this map after localizing at height-one primes. At the prime \((f_j)\), the elements \(s_{j,i}\) and \(t_{j,i}\) are units. Thus the localized map differs from \(\phi_j\) by multiplication by units on the elementary generators. Hence
\[
  u_{(f_j)}\colon (E_A)_{(f_j)}
  \longrightarrow
  (X_A)_{(f_j)}
\]
is an isomorphism. At a height-one prime not associated to one of the \(f_j\), both localizations are zero. Therefore
\[
  \ker(u)_{(f)}=0
  \qquad\text{and}\qquad
  \operatorname{coker}(u)_{(f)}=0
\]
for every height-one prime generator \(f\).

By Lemma~\ref{lem:IwasawaEffectiveCoherentAlgebraACA}, \(\ACA\) computes finite presentations for \(\ker(u)\) and \(\operatorname{coker}(u)\). Applying Lemma~\ref{lem:IwasawaFiniteSupportFromLocalVanishingACA} to these two modules gives finite-support certificates for both. Hence the kernel and co-kernel of~\(u\) are finite, and \(u\) is a pseudo-isomorphism.

The matrix for \(u\), the presentations of the kernel and co-kernel, and the two finite-support certificates form the local-global pseudo-isomorphism transcript of Definition~\ref{def:IwasawaLocalGlobalTranscript}.
\end{proof}

\section{The elementary decomposition}
\label{subsec:IwasawaElementaryDecomposition}

\begin{certtheorem}[Iwasawa structure theorem from a torsion presentation]
\label{thm:IwasawaStructureACA}
Work over~\(\ACA\), and suppose that the following input has been supplied:
\begin{enumerate}[label=\textup{(\roman*)}]
\item the effective one-variable Iwasawa local algebra package
\[
  \mathsf{IwAlg}(\Lambda)
\]
for
\[
  \Lambda=\mathcal O\llbracket T\rrbracket.
\]

\item a coded finite presentation
\[
  A\in M_{b\times a}(\Lambda)
\]
satisfying \(\mathsf{TorsPres}(A)\), together with a torsion witness in the sense of Definition~\ref{def:IwasawaTorsionPresentation}.
\end{enumerate}
Then \(\ACA\) verifies a pseudo-isomorphism between \(X_A\) and an elementary module. More precisely, there are finitely many elements
\[
  f_1,\ldots,f_s
\]
each of which is either~\(\varpi\) or an irreducible distinguished polynomial, and positive integers
\[
  e_{j,1}\geq e_{j,2}\geq \cdots \geq e_{j,r_j}
  \qquad (1\leq j\leq s)
\]
such that \(X_A\) is pseudo-isomorphic to
\[
  E_A
  =
  \bigoplus_{j=1}^{s}
  \bigoplus_{i=1}^{r_j}
  \Lambda/(f_j^{e_{j,i}}).
\]
The construction produces a homomorphism
\[
  E_A\longrightarrow X_A
\]
whose kernel and co-kernel are finite. The homomorphism and the finite kernel and co-kernel certificates are verified inside~\(\ACA\), relative to the supplied package.

Equivalently, after separating the uniformizer from the distinguished polynomial factors, one may write
\[
  E_A
  =
  \left(
    \bigoplus_i \Lambda/(\varpi^{\mu_i})
  \right)
  \oplus
  \left(
    \bigoplus_j \Lambda/(F_j(T)^{n_j})
  \right)
\]
where each \(F_j(T)\) is an irreducible distinguished polynomial. The two displays are the same decomposition. The summands with \(f_j=\varpi\) constitute the first bracket, with the exponents \(e_{j,i}\) written as the \(\mu_i\), and those with \(f_j\) an irreducible distinguished polynomial constitute the second, with the exponents written as the \(n_j\).

The elementary module is unique up to reordering of the summands and replacement of the \(f_j\) by associates. This is a certificate-verification statement relative to \(\mathsf{IwAlg}(\Lambda)\), and it does not produce that local algebra package from the bare code of~\(\Lambda\).
\end{certtheorem}

\begin{proof}
Assume \(\mathsf{IwAlg}(\Lambda)\) throughout the proof. The existence statement is Lemma~\ref{lem:IwasawaLocalDataDeterminePseudoACA}, read relative to that package. That lemma starts from the arithmetical torsion predicate \(\mathsf{TorsPres}(A)\), chooses the least non-zero full-rank minor, factors it by Weierstrass preparation, performs local Smith reduction at the finitely many height-one prime factors, clears denominators, and produces a global pseudo-isomorphism
\[
  E_A\longrightarrow X_A
\]
with finite-support certificates for its kernel and co-kernel.

It remains to prove uniqueness. Let \(E\) and \(E'\) be two elementary modules pseudo-isomorphic to \(X_A\). After localizing at a height-one prime generator \(f\), all finite modules vanish. Therefore
\[
  E_{(f)}\cong (X_A)_{(f)}\cong E'_{(f)}
\]
over the discrete valuation ring \(\Lambda_{(f)}\). By the uniqueness of elementary divisors over a discrete valuation ring, the multisets of exponents attached to \(f\) in \(E\) and in \(E'\) agree. Since this holds for every height-one prime generator \(f\), the elementary module is unique up to reordering and associates.
\end{proof}

\begin{remark}[Relative nature of the Iwasawa structure theorem]
\label{rem:IwasawaStructureRelativeNature}
Theorem~\ref{thm:IwasawaStructureACA} begins after the local algebra package \(\mathsf{IwAlg}(\Lambda)\) has been supplied. Its content is that the elementary decomposition, the pseudo-isomorphism transcript, and the finite kernel and co-kernel corrections are verified inside~\(\ACA\) from that package and from a torsion presentation.

Thus the theorem should not be read as an internal construction of Weierstrass preparation, standard bases, denominator clearing, and the zero-dimensional support test from the bare code of \(\Lambda=\mathcal O\llbracket T\rrbracket\). That production problem belongs to the local-algebra formalization left outside the theorem.
\end{remark}

\begin{certcorollary}[Characteristic ideals and Iwasawa invariants in
\(\ACA\)]
\label{cor:IwasawaCharacteristicIdealACA}
Work over~\(\ACA\), and assume
\[
  \mathsf{IwAlg}(\Lambda).
\]
Let \(X_A\) be a coded finitely presented \(\Lambda\)-module, and suppose that its presentation satisfies \(\mathsf{TorsPres}(A)\). Pseudo-isomorphism is not symmetric in general, yet the ideal defined below does not depend on the direction of the map. Localization at a height-one prime \((f)\) is exact and annihilates the finite kernel and co-kernel. It therefore turns the pseudo-isomorphism of Theorem~\ref{thm:IwasawaStructureACA} into an isomorphism \((E_A)_{(f)}\cong (X_A)_{(f)}\) over the discrete valuation ring \(\Lambda_{(f)}\). The characteristic ideal of \(X_A\) is defined from the elementary decomposition of that theorem by
\[
  \operatorname{char}_\Lambda(X_A)
  =
  \left(
    \prod_{j=1}^{s}
    f_j^{\sum_i e_{j,i}}
  \right)
\]
up to multiplication by a unit of~\(\Lambda\). The same construction gives the Iwasawa invariants
\[
  \mu(X_A)
  =
  \sum_{f_j\sim\varpi}
  \sum_i e_{j,i}
\]
and
\[
  \lambda(X_A)
  =
  \sum_{f_j\not\sim\varpi}
  \deg(f_j)\sum_i e_{j,i}
\]
Pseudo-isomorphic finitely generated torsion modules have the same characteristic ideal, the same \(\mu\)-invariant, and the same \(\lambda\)-invariant.
\end{certcorollary}

\begin{proof}
The characteristic ideal is the product of the height-one prime powers measured by the local elementary divisors. These local exponents are computed in Lemma~\ref{lem:IwasawaDVRSmithACA}, and Theorem~\ref{thm:IwasawaStructureACA} proves that they determine the module up to finite kernel and co-kernel. Finite modules vanish after localization at every height-one prime, so they contribute no height-one divisor. The formulas for \(\mu\) and \(\lambda\) are therefore arithmetical consequences of the same finite list of exponents.
\end{proof}

\begin{certcorollary}[Algebraic Iwasawa descent as an \(\ACA\)-input]
\label{cor:AlgebraicIwasawaDescentACA}
Work over~\(\ACA\), and assume
\[
  \mathsf{IwAlg}(\Lambda).
\]
Suppose that a Selmer module over the cyclotomic Iwasawa algebra has been supplied as a coded finite presentation over
\[
  \Lambda=\mathcal O\llbracket T\rrbracket
\]
and suppose that the presentation satisfies \(\mathsf{TorsPres}\). Then the following purely algebraic operations are available inside~\(\ACA\):
\begin{enumerate}[label=\textup{(\roman*)}]
\item replacing the module by its elementary module up to pseudo-isomorphism.

\item forming its characteristic ideal and its \(\lambda\)- and \(\mu\)-invariants.

\item computing the finite specializations of elementary factors at \(T=0\), whenever the specialization is finite. For instance, if \(F(0)\neq 0\), then
\[
  \operatorname{length}_{\mathcal O}
  \left(
    \Lambda/(F(T)^e,T)
  \right)
  =
  e\,v_\varpi(F(0))
\]
and
\[
  \operatorname{length}_{\mathcal O}
  \left(
    \Lambda/(\varpi^e,T)
  \right)
  =
  e.
\]

If an elementary factor is divisible by a power of~\(T\), then its specialization at \(T=0\) is not finite in this sense, and that factor must be separated before a length formula is applied.

\item transporting these computations across a pseudo-isomorphism, with the finite kernel and co-kernel corrections produced by Theorem~\ref{thm:IwasawaStructureACA}.
\end{enumerate}

A divisibility assertion between an element of \(\Lambda\) and the characteristic ideal is unaffected by the direction of the pseudo-isomorphism. By Corollary~\ref{cor:IwasawaCharacteristicIdealACA} the ideal is read from the height-one localizations, which are exact and annihilate the finite kernel and co-kernel, so it is common to the two modules. The comparison of a \(p\)-adic \(L\)-function with the characteristic ideal of the Selmer module therefore calls for no arrow from the presented module to the elementary one.

Thus, relative to \(\mathsf{IwAlg}(\Lambda)\), the algebraic structure-theorem component of the cyclotomic descent follows from a witnessed torsion presentation. Production of the package, coding of the arithmetic module, and the proof that its finite presentation is torsion retain their separate roles.
\end{certcorollary}

\begin{proof}
Clauses~\textup{(i)} and~\textup{(ii)} are Theorem~\ref{thm:IwasawaStructureACA} and Corollary~\ref{cor:IwasawaCharacteristicIdealACA}.

Clause~\textup{(iii)} is finite algebra over the discrete valuation ring~\(\mathcal O\). After quotienting by~\(T\), the factor \(\Lambda/(F(T)^e)\) becomes \(\mathcal O/(F(0)^e)\) when \(F(0)\neq 0\), which holds for an irreducible distinguished polynomial other than~\(T\) itself, and its length is \(e\,v_\varpi(F(0))\). The factor \(\Lambda/(\varpi^e)\) becomes \(\mathcal O/(\varpi^e)\), whose length is~\(e\). A factor divisible by~\(T\) does not give a finite specialization at \(T=0\) by this calculation, so it is first listed as a separate elementary factor.

For clause~\textup{(iv)}, write \(I=\operatorname{im}(u)\), \(K=\ker(u)\), and \(C=\operatorname{coker}(u)\), with \(K\) and \(C\) the supplied finite groups. Right exactness alone does not compute the specializations, since the induced map on coinvariants may fail to be injective even when \(K=0\). For \(\Lambda=\Z_p\llbracket T\rrbracket\) and \(E_A=X_A=\Lambda/(T-p)\) with \(u\) multiplication by~\(p\), both coinvariant modules at \(T=0\) are \(\mathbb F_p\) while the induced map is zero. Write the map as the two short exact sequences
\[
  0\longrightarrow K\longrightarrow E_A\longrightarrow I\longrightarrow 0,
  \qquad
  0\longrightarrow I\longrightarrow X_A\longrightarrow C\longrightarrow 0.
\]
Tensoring each by \(\Lambda/(T)\) gives
\[
  I[T]\xrightarrow{\ \delta_K\ }K/TK\longrightarrow E_A/TE_A\longrightarrow I/TI\longrightarrow 0
\]
and
\[
  C[T]\xrightarrow{\ \delta_C\ }I/TI\longrightarrow X_A/TX_A\longrightarrow C/TC\longrightarrow 0,
\]
where \(\operatorname{Tor}_1^\Lambda(N,\Lambda/(T))\cong N[T]\), computed from the projective resolution \(0\to\Lambda\xrightarrow{\ T\ }\Lambda\to\Lambda/(T)\to 0\), which also gives \(\operatorname{Tor}_i^\Lambda(N,\Lambda/(T))=0\) for \(i\geq 2\), so that no higher term enters the length count. The connecting maps are computed from the supplied presentations and from~\(u\), through the operations of \(\mathsf{IwAlg}(\Lambda)\). Put \(J_K=\operatorname{im}(\delta_K)\) and \(J_C=\operatorname{im}(\delta_C)\). The groups \(K\) and \(C\) are finite, so \(K[T]\), \(K/TK\), \(C[T]\), and \(C/TC\) are finite as well. If \(E_A/TE_A\) is finite, which is the hypothesis under which clause~\textup{(iii)} applies, then exactness gives finiteness of \(I/TI\) and then of \(X_A/TX_A\), so that every term displayed is finite and
\[
\begin{aligned}
  \operatorname{length}_{\mathcal O}(X_A/TX_A)
  ={}&\operatorname{length}_{\mathcal O}(E_A/TE_A)
  -\operatorname{length}_{\mathcal O}(K/TK)
  +\operatorname{length}_{\mathcal O}(J_K)\\
  &-\operatorname{length}_{\mathcal O}(J_C)
  +\operatorname{length}_{\mathcal O}(C/TC).
\end{aligned}
\]
The finite corrections therefore include the images of the connecting maps, and the presentations with their maps determine the specialization as a presented module. Factors divisible by~\(T\) remain subject to the separate treatment in clause~\textup{(iii)}.
\end{proof}

\begin{remark}[Scope of the Iwasawa formalization]
\label{rem:IwasawaStructureScope}
Theorem~\ref{thm:IwasawaStructureACA} is stated relative to the effective one-variable Iwasawa local algebra package
\[
  \mathsf{IwAlg}(\Lambda)
\]
for
\[
  \Lambda=\mathcal O\llbracket T\rrbracket.
\]
The input is a finite presentation satisfying \(\mathsf{TorsPres}\), together with the transcripts specified in Definition~\ref{def:EffectiveIwasawaLocalAlgebraPackage}. With these data in hand, \(\ACA\) verifies the elementary module, the pseudo-isomorphism to the presented module, and the finite kernel and co-kernel corrections.

The arithmetic origin of the module is not part of Theorem~\ref{thm:IwasawaStructureACA}. In applications to elliptic curves, the construction of the Selmer module, the proof of cotorsion, the construction of a \(p\)-adic \(L\)-function, and any characteristic-ideal divisibility are external inputs. Once \(\mathsf{IwAlg}(\Lambda)\) and a witnessed torsion presentation have been supplied, the remaining algebraic deduction lies inside~\(\ACA\).

A word about the direction of the arrow. Theorem~\ref{thm:IwasawaStructureACA} produces a map \(u\colon E_A\to X_A\) from the elementary module to the presented one. For arbitrary finitely generated \(\Lambda\)-modules, pseudo-isomorphism need not be symmetric. The maximal ideal \(\mathfrak m=(\varpi,T)\) includes into \(\Lambda\) with zero kernel and finite co-kernel, while no pseudo-isomorphism runs the other way. For finitely generated torsion modules, the relation is symmetric. A non-zero finite submodule presents no obstruction, since a pseudo-isomorphism may have a finite kernel. The projection \(\Lambda/(T)\oplus F\to\Lambda/(T)\) and the reverse inclusion are both pseudo-isomorphisms for finite \(F\). A map \(X_A\to E_A\) therefore exists classically. The present theorem leaves open its internal construction, a further obligation on the package of Definition~\ref{def:EffectiveIwasawaLocalAlgebraPackage}. Applications comparing characteristic ideals require no such object, by Corollary~\ref{cor:IwasawaCharacteristicIdealACA}.

This scope is one-variable. For multivariable Iwasawa algebras, pseudo-null modules need not be finite, so the passage from height-one local data to finite kernel and co-kernel corrections requires different input.
\end{remark}

\chapter{\'Etale Cohomology and the Set-Theoretic Foundations}
\label{sec:EtaleCohomology}

\section{Grothendieck universes and McLarty's elimination}
\label{subsec:UniversesMcLarty}

The \'etale cohomology of schemes, as developed by Grothendieck and collaborators~\cite{SGA4h1977, Milne1980}, provides the language in which the Galois representations, Euler systems, and Selmer groups of the $\BSD$ programme are constructed. In its original formulation (SGA~4), the theory introduced the axiom of Grothendieck universes -- sets $\mathcal{U}$ closed under the operations of $\ZFC$ -- to domesticate the large categories of sheaves on \'etale sites. This axiom is equivalent to the existence of arbitrarily large inaccessible cardinals, a statement that transcends $\ZFC$ proper.

The work of McLarty~\cite{McLarty2010} shows that Grothendieck universes may be eliminated from the cohomological foundations used in number theory. A later treatment places the large-structure tools of EGA and SGA, together with derived categories, at the strength of finite-order arithmetic~\cite{McLarty2020LargeStructures}. That foundational construction retains the categorical apparatus rather than dispensing with it. Finiteness of the particular cohomology groups at issue is a separate motivation for seeking more restricted arithmetic presentations.

This elimination is a significant result for the present inquiry. The use of Grothendieck universes by Kato~\cite{Kato2004} and by Bloch and Kato~\cite{BlochKato1990} is accordingly a matter of historical exposition rather than of mathematical necessity. The question that remains is whether the residual dependence on $\ZFC$ can be further reduced.

A separate analysis isolates Zariski cohomology within second-order arithmetic \cite{McLarty2012Zariski}. Macintyre \cite{Macintyre2011Godel} gives the parallel first-order background, discussing the scope of Peano arithmetic for number-theoretic applications.

\section{The power set axiom in sheaf theory}
\label{subsec:PowerSetBarrier}

Classical set-theoretic presentations of \'etale cohomology use power sets in constructing families of sheaves, subobjects, and coverings. A sheaf of abelian groups on the \'etale site of a scheme \(X\) is a contravariant functor satisfying descent. The construction of the surrounding category and the proof that it has enough injectives require a specified foundation. The finite-order treatment of \S\ref{subsec:UniversesMcLarty} provides such a foundation. For the present inquiry, the further question concerns a second-order presentation of the particular objects and comparison maps used in the arithmetic applications.

Within $\ACA$, the power set axiom is not available. One may form sets of natural numbers definable by arithmetical predicates, yet the full power set operation -- producing for each set $S$ the collection $\mathcal{P}(S)$ of all subsets -- lies outside the system.

The question is whether the sheaf-theoretic constructions used in the specific applications to the $\BSD$ programme admit a development within second-order arithmetic. For a separated variety $X$ of finite type over a number field $K$, the geometric groups $H^i_{\mathrm{\acute et}}(X_{\overline K},\mathcal F)$ attached to a constructible $\Q_\ell$-sheaf are finite-dimensional. Arithmetic cohomology over $K$ calls for further hypotheses, such as restricted ramification, before comparable finiteness statements may be invoked. Even $H^1(\Q,\mu_\ell)\cong\Q^\times/(\Q^\times)^\ell$ is infinite, as the classes of the rational primes show. The construction and comparison of the finite-dimensional groups used here pass through derived functors and spectral sequences, whose intermediate objects require their own codes and internal proofs~\cite{Milne1980,Milne2006}.

An alternative approach presents itself through \v{C}ech cohomology. For a quasi-projective variety over an algebraically closed field, Artin's comparison theorem identifies \'etale cohomology of a constructible torsion sheaf of order invertible in the field with the direct limit of \v{C}ech cohomology over \'etale coverings~\cite[Ch.~III, Theorem~2.17]{Milne1980}. The comparison includes varieties of higher dimension. It allows individual classes to be represented on suitable coverings, while the choice of a covering and the comparison across refinements retain their own mathematical content.

For the present inquiry, one must still obtain effective covering data, compute the relevant sheaf sections and differentials, and verify the comparison maps within the chosen subsystem. The comparison theorem alone supplies no single finite complex computing all the required groups and operations. Hypercovers offer a further route, with simplicial objects, coskeleta, and descent data made explicit. The passage from torsion coefficients to the compatible \(\ell\)-adic systems used in the arithmetic applications brings additional limit and compatibility requirements. Whether these constructions admit the required internal proofs remains open.

\begin{remark}[The predicativity barrier]
\label{rem:PredicativityBarrier}
Feferman~\cite{Feferman2013} examines the requirements for a foundation of unlimited category theory. For the cohomological inputs considered here, the question concerns the internal strength of a specified construction. The finite-order treatment of \S\ref{subsec:UniversesMcLarty} supplies the available upper bound. A predicative or second-order treatment of the particular arithmetic interfaces calls for further work. The presence of derived categories in a published proof supplies no lower bound for those interfaces.
\end{remark}

\section{Derived categories and the axiom of replacement}
\label{subsec:DerivedCategories}

Beyond the power set axiom, the theory of derived categories employs the axiom of replacement at the point where one localizes the homotopy category of chain complexes at the class of quasi-isomorphisms. The localization produces new morphism sets by forming equivalence classes of diagrams (roofs), and the verification that these morphism sets are sets -- rather than proper classes -- uses Replacement in the constructions ordinarily given, though the finite-order treatment of \S\ref{subsec:UniversesMcLarty} avoids it.

For the homological algebra of roofs, derived functors, injective resolutions, and spectral sequences, we refer to Weibel~\cite{Weibel1994}.

For bounded complexes of finitely presented modules occurring in the $\BSD$ programme -- such as those in $\mathcal{D}^b(\operatorname{Mod}_{\Z_\ell}(G_K))$ for a finite Galois module -- a presentation uses finitely many matrices. Over a countable ring their entries may be given by number codes. Over a completed coefficient ring the entries can call for completed names and thus set parameters, since already \(\operatorname{End}_{\Z_\ell}(\Z_\ell)\cong\Z_\ell\), whose elements are reached through the finite quotients~\(\Z/\ell^n\Z\). The bounded complex, the resolutions used to compute its derived maps, and the ambient category accordingly have separate coding requirements, and boundedness of the complex makes neither its resolutions bounded nor its coefficients finite.

Countability and finite generation do not by themselves give internal proofs of the associated theorems in \(\ACA\). The derivation of the arithmetic outputs may use categorical constructions whose second-order formalization remains to be supplied. Their required strength depends upon the precise assertions and the chosen construction.

One should note, however, that a countable presentation, even where the external observation of finite generation over a Noetherian ring makes one evident, is not trivially available \textit{within}~$\ACA$. The encoding of roofs as equivalence classes of diagrams requires quantification over intermediate objects and over quasi-isomorphisms, and the proof that these equivalence classes form well-defined sets must be carried out internal to the formal system. The boundedness and Noetherian hypotheses that control the size of the objects from outside must themselves be expressed and verified within~$\ACA$. This internal verification has not been performed.

A difficulty persists after this observation. One must first establish that the relevant abelian categories possess enough injectives -- a property whose classical proof invokes the Baer criterion and Zorn's lemma, and whose status without the axiom of choice in the specific categories of the $\BSD$ programme remains a matter of uncertainty.

The strain becomes visible from the outset along the standard route through Baer's criterion. To verify injectivity one quantifies over all ideals of the ring, or in the sheaf case over all subobjects of a sheaf. Such quantification is not arithmetical in the sense of~\(\ACA\), unless one has first replaced the ambient category by a coded finite or countable presentation in which the relevant subobjects are themselves enumerated. Without such a replacement, the standard proof of enough injectives points toward stronger comprehension, or toward a transfinite construction of resolutions of the kind associated with~\(\ATR\). No lower bound is claimed here.

One must then construct total derived functors from injective resolutions and verify the universality properties that dictate their existence. Beyond this, the construction of spectral sequences from exact couples or filtered complexes, the natural transformations between cohomological functors, and the comparison maps that mediate between different cohomological theories all require tracking a coherent system of derived maps across multiple levels of filtration and truncation. The formalization of this functorial apparatus within second-order arithmetic -- the encoding of the existence, universality, and coherence of the functors, beyond the encoding of the objects upon which they act -- is an undertaking whose difficulty exceeds that of encoding the static data by a considerable margin.

\begin{observation}[Three apparent strata of difficulty for derived categories]
\label{obs:DerivedCategoryStrata}
The following assessment of the situation is offered as a preliminary framework for further investigation rather than as a completed analysis. Three strata of difficulty may be discerned, though the boundaries between them are not sharp and the assessment at the second and third strata is necessarily tentative.
\begin{enumerate}[label=\textup{(\roman*)}]
\item \emph{Static encoding.} A bounded complex supplied with finite presentations of its terms and explicit differentials has a finite list of presentation data. Over a countable coefficient ring these data may have number codes. Over a completed coefficient ring they may require set parameters, since \(\operatorname{End}_{\Z_\ell}(\Z_\ell)\cong\Z_\ell\), whose elements are represented through completed names. Boundedness alone supplies neither finite presentations nor an effective procedure for producing them. The arithmetic applications therefore retain the required finiteness and presentation theorems as inputs.

A morphism in the derived category may be represented by a roof, consisting of two maps with a quasi-isomorphism on the designated side. The localization description calls for codes for these maps, the quasi-isomorphism condition, and equivalence under refinements. Injective or projective resolutions provide methods for computing derived morphisms and derived functors. A chosen method must supply the existence and correctness of its resolutions in the relevant coefficient category~\cite{Weibel1994}. The formal obligations depend upon that method, and a canonical resolution is an additional construction whose necessity must be established for the particular application.

\item \emph{Categorical infrastructure.} An internal development must specify the codes for roofs and their equivalence, the resolution constructions used to compute derived maps, and the relevant universality assertions. The present analysis leaves open a second-order treatment of the particular categories and spectral sequences required by the arithmetic applications.

\item \emph{Functorial coherence.} The construction must also provide the natural transformations, comparison maps, and compatibility identities used across filtrations and truncations. Each family of identities requires a precise coded statement and an internal proof. Their assembly for the arithmetic applications remains an open part of the present programme.
\end{enumerate}
\end{observation}

One is led to ask whether this difficulty is an artifact of the triangulated formalism. Passing to dg-categories or to stable $\infty$-categories in the sense of Lurie~\cite[Ch.~1, \S1.1, pp.~15--35]{Lurie2017} renders the coherence data more explicit without reducing its quantity, and the encoding of the ambient quasi-categorical machinery within second-order arithmetic presents difficulties at least as severe.

\begin{remark}[\(\infty\)-categorical coherence and simplicial codes]
\label{rem:InfinityCategoricalCoherence}
A stable \(\infty\)-category is commonly represented by a simplicial set equipped with horn-filling and composition data. Thus a code for such an object is not a single finite category with extra structure. It is a family of sets of \(n\)-simplices, face maps, degeneracy maps, and higher homotopies, indexed over all \(n\in\N\). The coherence conditions likewise range through all dimensions.

For a nearby mathematical occurrence of this coherence problem, simplicial sets appear in models of univalent type theory, where the simplicial data and their coherence are part of the model itself \cite{KapulkinLumsdaine2021}. The related \(\infty\)-topos semantics of homotopy type theory is discussed by Riehl~\cite{Riehl2024}.

This observation does not give a lower bound above \(\ACA\). It does, however, explain why the passage from triangulated categories to \(\infty\)-categories should not be regarded as a formal simplification for the present purpose. Once unconcealed by the triangulated formalism, the associativity and functoriality difficulties reappear as an arithmetical tower of higher-dimensional compatibility conditions. A reverse-mathematical treatment would have to prove, inside the chosen subsystem, that these simplicial data, their horn fillers, and the comparison maps between them cohere uniformly through all dimensions.
\end{remark}

\chapter{The Foundational Cost of the Principal Inputs}
\label{sec:Calibration}

\section{Three levels of foundational provenance}
\label{subsec:ThreeLevelsProvenance}

As one navigates the lineage of theorems imported from the classical literature, it becomes useful to maintain a distinction between three tiers of interaction.

\begin{definition}[Three levels of foundational provenance]
\label{def:ThreeLevelsProvenance}
For a theorem~\(T\) appearing in the chain of known results toward the Birch and Swinnerton-Dyer conjecture, fix a coding of its objects and an intended interpretation. One may then distinguish:
\begin{enumerate}[label=\textup{(\roman*)}]
\item \textit{The statement level.} This concerns the language, number and set parameters, and quantifier complexity of the coded assertion. Proofs that the codes have their intended interpretation remain explicit obligations.

\item \textit{The published proof level.} This concerns the principles and constructions retained by the published demonstration. An ambient theory supplies an upper bound for that development, while the use of its full strength requires separate evidence.

\item \textit{The reverse-mathematical level.} This concerns the theories in which the coded assertion is provable and the reversals available over a specified base theory. An exact calibration is an equivalence over that base. A least sufficient subsystem is asserted only when such a result has been established for the comparison under consideration.
\end{enumerate}
\end{definition}

The principal diagnostic target of this chapter is the gap between level~(ii) and level~(iii). A published proof may invoke the full strength of~$\ZFC$ through conventions of exposition -- passing through Zorn's lemma where the ascending chain condition would suffice, or invoking universes where a small site would do -- and the removal of such inessential conventions narrows the gap. The determination of level~(iii) with precision, for the theorems examined below, remains in every case an open problem. One must also attend to the distance between levels~(i) and~(iii), a distance that Observation~\ref{obs:EncodingVerificationGap} will exhibit as persistent across the entire proof chain. The calibration that follows maps, for each principal input, the level at which the available evidence permits an assessment.

\section{Input-output contracts for the arithmetic black boxes}
\label{subsec:BlackBoxContracts}

The large theorems used below will often be treated as black boxes. The intent is to render their logical interface visible. A theorem used as a black box should say what kind of code it receives, what kind of code it returns, and what arithmetical relation verifies that the returned code has the promised meaning.

\begin{definition}[Black-box interface]
\label{def:BlackBoxInterface}
A \emph{black-box interface}~$\mathcal B$ consists of the following data:
\begin{enumerate}[label=\textup{(\roman*)}]
\item an input predicate
\[
  \mathsf{In}_{\mathcal B}(x)
\]
on natural-number codes.

\item an output relation
\[
  \mathsf{Out}_{\mathcal B}(x,y)
\]
which says that~$y$ is an admissible output for the input~$x$.

\item a correctness relation
\[
  \mathsf{Corr}_{\mathcal B}(x,y)
\]
which encodes the mathematical property that the output should satisfy.

\item a proof obligation
\[
  \forall x\,
  \bigl(
    \mathsf{In}_{\mathcal B}(x)
    \rightarrow
    \exists y\,
    (\mathsf{Out}_{\mathcal B}(x,y)
     \wedge
     \mathsf{Corr}_{\mathcal B}(x,y))
  \bigr).
\]
\end{enumerate}
The predicates may contain fixed parameters, such as a prime~\(p\), a level, or a residual representation. This form of the interface applies to natural-number input and output codes. A fixed prime or a finite residual representation may be represented by a numeral. A chosen completed coefficient ring, a completed module element, or a compatible infinite family may require set parameters, even for a fixed curve. For a set-valued output \(Y\), the corresponding obligation has the form
\[
  \forall x\,
  \Bigl(
    \mathsf{In}_{\mathcal B}(x)
    \longrightarrow
    \exists Y\,
    \bigl(\mathsf{Out}_{\mathcal B}(x,Y)
    \wedge\mathsf{Corr}_{\mathcal B}(x,Y)\bigr)
  \Bigr).
\]
Fixed set parameters are suppressed in this display. A finite program code may replace \(Y\) when the output is obtained from a specified procedure whose totality and correctness are included among the hypotheses or in the interface assertion. The number-code and completed-name conventions of Convention~\ref{conv:FiniteTranscriptsCompletedNames} determine which form is used.
\end{definition}

\begin{example}[The modularity interface]
\label{ex:ModularityInterface}
The modularity theorem (\S\ref{subsec:CalibrationModularity}) is recast in this template as follows. The input predicate
\[
  \mathsf{In}_{\mathrm{Mod}}(e)
\]
asserts that~$e$ codes an elliptic curve over~$\Q$ in the sense of \S\ref{subsec:CodingEllipticCurves}. The output relation
\[
  \mathsf{Out}_{\mathrm{Mod}}(e,f)
\]
asserts that~$f$ codes a weight-two cuspidal Hecke eigenform of level~$N_{E_e}$, presented through its action on the finite-dimensional Hecke module at that level. The correctness relation reads
\[
  \mathsf{Corr}_{\mathrm{Mod}}(e,f)
  \;\Longleftrightarrow\;
  \forall p\nmid N_{E_e}\,a_p(f)=a_p(E_e).
\]
The proof obligation is the universal closure
\[
  \forall e\,\bigl(\mathsf{In}_{\mathrm{Mod}}(e)
  \rightarrow
  \exists f\,(\mathsf{Out}_{\mathrm{Mod}}(e,f)\wedge
  \mathsf{Corr}_{\mathrm{Mod}}(e,f))\bigr).
\]
The Kato Euler system, the Gross--Zagier and Kolyvagin theorems, the cyclotomic main conjecture of Skinner and Urban, and Serre's eventual-surjectivity theorem (\S\ref{subsec:CalibrationKato} through \S\ref{subsec:CalibrationSerre}) are read into the same template, with input, output, and correctness predicates supplied by the prose of the corresponding sections. The coded Poitou--Tate interface is written out in full in \S\ref{subsec:CodedPoitouTate}.
\end{example}

From the formal point of view, the central question then divides into two parts. First one asks which subsystem proves the displayed contract. Then one asks whether the output code~\(y\) is in precisely the form required as input for the next black box. This second question is the assembly clause of Observation~\ref{obs:EncodingVerificationGap}.

The same theorem may have a modest statement-level complexity and a very large proof-level burden. For instance, the output of a Chebotarev black box may be a single prime satisfying a finite Frobenius condition. The proof that such a prime exists uniformly in the splitting field may nonetheless pass through analytic estimates whose reverse-mathematical strength is unknown. The interface reflects this distinction without settling it.

\section{The modularity theorem}
\label{subsec:CalibrationModularity}

The modularity theorem~\cite{Wiles1995Modular, TaylorWiles1995, BCDT2001} asserts that every elliptic curve $E/\Q$ is associated to a weight-two cuspidal eigenform. The statement is arithmetic. It asserts the existence of a modular form $f$ whose Fourier coefficients $a_p(f)$ coincide with the integers $a_p(E)$ determined by point-counting on $E$ modulo $p$.

\parahead{Logical input and output} The modularity theorem may be read through the effective modular-form certificate of Definition~\ref{def:ModularFormCertificate}. The input is a code~\(e\) for an elliptic curve~\(E_e/\Q\). The output is a number code~\(\mathscr M\) containing the modular-symbol presentation, the eigenpacket, the coefficient program, the local Euler-factor comparisons, and the Mellin data specified there. Its correctness is expressed by
\[
  \mathsf{ModFormCert}(E_e,\mathscr M).
\]
This predicate has a \(\Pi^0_2\) upper bound. In particular, the coefficient clause retains the assertion that the supplied program terminates and agrees with the eigenpacket at every index. The fixed-curve assertion therefore has the form
\[
  \exists\mathscr M\,\forall u\,\exists v\,
  R(e_0,\mathscr M,u,v)
\]
with \(R\) decidable, and has a \(\Sigma^0_3\) upper bound. Universal quantification over curve codes gives a \(\Pi^0_4\) upper bound, with the decidable condition that \(e\) codes an elliptic curve included in the matrix.

A second presentation fixes total coefficient procedures and a decidable predicate for the finite eigenform data in advance, with their mathematical interpretation supplied. Under these additional conventions, the good-prime comparison is a \(\Pi^0_1\) condition, and the corresponding fixed-curve and uniform assertions have the forms \(\exists f\,\forall p\,R_0(e_0,f,p)\) and \(\forall e\,\exists f\,\forall p\,R_0(e,f,p)\), respectively. The smaller prefixes concern this presentation with its computation hypotheses fixed. The certificate presentation used in Theorem~\ref{thm:FixedCurveBSDNormalForms} retains coefficient-program totality within the asserted predicate. Both calculations give upper bounds, and their analytic interpretation depends upon the modular-symbol correctness theorems specified in Definition~\ref{def:ModularFormCertificate}.

\parahead{The published proof level} The proof proceeds through the theory of deformations of Galois representations over complete local Noetherian rings. The central construction -- the Taylor--Wiles patching argument -- forms a projective limit of Hecke modules over an infinite sequence of auxiliary level structures. The published proof works within $\ZFC$. Grothendieck universes are not required~\cite{McLarty2010}.

\parahead{Dependencies for which elimination strategies exist} The algebraic closure of $\Q$, and those of the countable subfields through which the argument passes, may be constructed within $\ACA$ by the method of Proposition~\ref{prop:AlgebraicClosureACA}. The local fields call for a different representation. A finite extension of~$\Q_p$ is uncountable, and it is presented by a countable dense subfield together with completed names, so that the corresponding closure and embedding statements are assertions about that presentation. Proposition~\ref{prop:MaximalIdealsNoetherian} supplies maximal ideals without Zorn's lemma for countable rings with a supplied enumeration and decidable membership in finitely generated ideals. The complete local Hecke algebras and deformation rings are presented through completed names, and their maximal ideals are to be supplied by the local presentations, or by a construction verified separately, as in Remark~\ref{rem:ApplicabilityDerivedRings}. The inverse limits of Galois modules over the cyclotomic tower are countable inverse systems encodable in $\ACA$ by Proposition~\ref{prop:InverseLimitsACA}.

These observations resolve the most visible invocations of the axiom of choice in the proof, leaving more subtle dependencies untreated. The modularity argument relies upon a coherent system of embeddings \(\overline{\Q} \hookrightarrow \overline{\Q}_p\) at each auxiliary prime \(p\), on the axiom of dependent choice in the iterative steps of the patching construction, and on the availability of injective resolutions in the categories of Galois modules that underlie the deformation theory. Remarks~\ref{rem:UniformityAlgebraicClosure} and~\ref{rem:DependentChoice} place the first two of these within the subsystem hierarchy.

\parahead{Dependencies whose status is open} The remaining open burden in the modularity theorem is not the automorphic spectral theory on \(\operatorname{GU}(2,2)\), which belongs instead to the Skinner--Urban argument discussed in \S\ref{subsec:CalibrationSkinnerUrban}. For modularity over~\(\Q\), the unresolved reverse-mathematical work lies in the internal formalization of the deformation-theoretic and Galois-cohomological machinery.

More precisely, one would have to verify inside a chosen subsystem the construction of the local deformation rings, the comparison between deformation rings and Hecke algebras, the finite-level freeness and control data, the passage to regularity on the completed module, and the Galois-cohomological dimension formula supplied by Poitou--Tate duality. The purely algebraic passage from the interface hypotheses to patched freeness is isolated in Proposition~\ref{prop:ConditionalPatchingReduction}. The class-field-theoretic part of the dimension formula is further isolated in Theorem~\ref{thm:CodedPoitouTateFromBrauerCoherence} and Objective~\ref{q:BrauerCoherenceACA}. The remaining local condition at \(p\) is tied to the \(p\)-adic Hodge-theoretic matter taken up in Objective~\ref{q:pAdicHodge}.

\section{The Kato Euler system}
\label{subsec:CalibrationKato}

The Euler system of Kato~\cite{Kato2004} constructs a compatible system of cohomology classes in the Iwasawa cohomology of the Tate module $T_p(E)$ over the cyclotomic $\Z_p$-extension of $\Q$.

The dependent-choice pattern implicit in this construction is treated here as a conditional interface. If the finite-level construction of the next class is reduced to a relation on finite cochain tables, and if the corresponding existence theorem is supplied in that form, then \(\ACA\) gives the least-witness recursion. This reduction is not proved here. Example~\ref{ex:KolyvaginPrimeSelection} gives the parallel finite-level calculation for the Kolyvagin prime-selection relation.

\parahead{Logical input and output} The Kato Euler system black box has a layered interface. Put \(T=T_p(E)\) and \(V=T\otimes_{\Z_p}\Q_p\), with the Tate-module convention used for the Selmer groups. The input includes the modular parametrization, the lattice comparison, and the auxiliary data used to obtain integral classes. After these choices, the output at a cyclotomic level is a class
\[
  z_n\in H^1(\Q(\mu_{p^n}),T).
\]
The coefficient convention agrees with the identification
\[
  H^1_{\mathrm{\acute et}}(E_{\overline\Q},\Q_p)(1)
  \cong V
\]
provided by the Weil pairing. A normalization that introduces denominators gives a class with coefficients in \(V\), together with the lattice and denominator data needed for an integral representative~\cite{Kato2004}.

For an integral class, reduction modulo \(p^m\) gives
\[
  z_{n,m}\in H^1(\Q(\mu_{p^n}),T/p^mT).
\]
This finite-coefficient class may be represented by a finite Galois quotient and a finite cochain. The class with coefficients in \(T\) requires compatible data through the coefficient levels, with their continuous-cohomology interpretation supplied. The correctness relation includes the norm relations between the classes and the explicit reciprocity law relating their images under the regulator to the corresponding \(L\)-values. The norm relations at finite coefficient levels are checked on finite cochain data, while the reciprocity comparison retains its analytic and cohomological hypotheses. The construction of the classes and the proof of these compatibilities remain the arithmetic burden of the interface.

\parahead{The published proof level} The construction proceeds from the \'etale cohomology of modular curves, the Beilinson elements in algebraic $K$-theory, and the regulator map. The published proof works within $\ZFC$, invoking that apparatus together with $p$-adic Hodge theory (through the Bloch--Kato exponential map~\cite{BlochKato1990}) and the modularity theorem.

\parahead{Dependencies known to be eliminable} The codings of algebraic closures and of countable inverse limits (Propositions~\ref{prop:AlgebraicClosureACA} and~\ref{prop:InverseLimitsACA}) apply here as in \S\ref{subsec:CalibrationModularity}. The construction of the Euler system classes themselves -- assembling compatible elements across an infinite family of \'etale coverings -- relies on coherent choices of local-global data whose dependence on $\AC$ is not resolved by the countability of the underlying fields.

\parahead{Dependencies whose status is open} The regulator map passes through the comparison between motivic cohomology and \'etale cohomology, invoking the full derived-category formalism and the comparison theorems of $p$-adic Hodge theory. The period rings $B_{\mathrm{dR}}$, $B_{\mathrm{cris}}$, $B_{\mathrm{st}}$ of Fontaine~\cite{Fontaine1994Periodes} are constructed from $\C_p$, the completion of $\overline{\Q}_p$. Their role is that of $p$-adic analogues of the complex period matrices through which de~Rham cohomology is compared with singular cohomology over~$\C$. The comparison theorems of $p$-adic Hodge theory, taken up in Objective~\ref{q:pAdicHodge}, bring the Galois-theoretic data attached to an elliptic curve into contact with its differential-geometric invariants.

The field $\C_p$ is a complete separable metric space, and the general theory of Polish spaces admits development within~$\ACA$~\cite{Simpson2009Subsystems}. The algebraic closure~$\overline{\Q}_p$ of~$\Q_p$ is dense in~$\C_p$ and is uncountable, so a countable dense subfield must be obtained otherwise, for instance from an embedded algebraic closure of~$\Q$ after a compatible $p$-adic valuation has been chosen. One should observe that the applicability of this general theory to $\C_p$ as it appears in Fontaine's construction does not simply follow. The topological operations that the construction demands -- completions of algebraic extensions, the Frobenius-indexed inverse limits through which~$A_{\mathrm{inf}}$ is assembled, the interaction between the valuation topology and the Galois action -- go beyond the basic metric-space framework, and whether they fall within the scope of~$\ACA$ is itself part of the open question.

The algebraic layer of the construction, the formation of Witt vectors, is unproblematic, while the period rings of Fontaine~\cite{Fontaine1994Periodes} erected upon it, the filtered $\varphi$-modules, and the comparison theorems carry the cost. Objective~\ref{q:pAdicHodge} separates the two layers.

\section{The Gross--Zagier formula and the theorem of Kolyvagin}
\label{subsec:CalibrationGZK}

The Gross--Zagier formula~\cite[\S I.6]{GrossZagier1986} establishes an exact identity between the derivative $L'(E/K, 1)$ and the N\'eron--Tate height of a Heegner point. The theorem of Kolyvagin~\cite[\S 3]{Kolyvagin1990} establishes that if the Heegner point has infinite order, then the Mordell--Weil group has rank one and $\Sha$ is finite. The iterative selection of Kolyvagin primes involves a dependent-choice pattern. The finite-level selection relation is spelled out in Example~\ref{ex:KolyvaginPrimeSelection}, and the proof that suitable primes exist remains the Chebotarev input of Objective~\ref{q:Chebotarev}.

\parahead{Logical input and output} The Gross--Zagier theorem may be treated as a black box whose input is a modular elliptic curve~$E/\Q$, an imaginary quadratic field~$K$ satisfying the Heegner hypotheses, and the relevant modular parametrization. The output is a Heegner point~$P_K$ and a proof of the identity
\[
  \widehat h(P_K)=c(E,K)\,L'(E/K,1)
\]
where both sides are computable reals once the data are coded. Thus, after the analytic and geometric objects have been supplied, the displayed equality has the form of a~$\Pi^0_1$ comparison of Cauchy names.

The Kolyvagin descent black box assumes a distinct structural profile. Its input is an Euler system of Heegner classes, together with auxiliary primes satisfying specified Frobenius conditions. Its output is a finite descent certificate giving a rank bound and the finiteness of the relevant Selmer quotient.

\parahead{The published proof level} The Gross--Zagier formula proceeds through the theory of complex multiplication, class field theory, the modular parametrization, and the Arakelov intersection pairing on arithmetic surfaces. The published proof resides within \(\ZFC\). Kolyvagin's descent adds a Galois-cohomological argument using auxiliary primes to bound the Mordell--Weil rank and the relevant Tate--Shafarevich groups. Under the infinite-order hypothesis on the Heegner point, the rank-one Mordell--Weil contribution persists in the \(p\)-primary Selmer group.

\parahead{Dependencies with available coding routes} The algebraic closures and class fields used in the construction admit countable presentations, and Heegner points are represented by algebraic coordinates from the CM data. Their required arithmetic properties retain separate proof obligations. For a fixed curve and a fixed imaginary quadratic field, a proposed auxiliary prime is checked through its finite Frobenius and local-condition data. If the chosen subsystem proves that a qualifying prime exists for each input, then it proves termination of the corresponding least-prime search. An explicit Chebotarev bound provides the additional quantitative guarantee examined in Objective~\ref{q:Chebotarev}.

\parahead{Plausibly eliminable dependencies} Once the initial Heegner class and the auxiliary-prime data have been supplied, the finite stages of Kolyvagin's descent use explicit group-cohomological computations on finite Galois modules. The rank bounds and the bounds on the Tate--Shafarevich group are natural candidates for an internal verification within \(\ACA\). Their formalization must include the required duality and compatibility assertions. The initial class, its non-vanishing, and the uniform existence of auxiliary primes retain their separate arithmetic proofs.

\parahead{Dependencies whose status is open} The Arakelov intersection pairing on the arithmetic surface attached to $X_0(N)$ involves computable real-valued quantities (integrals of explicit differential forms), yet the \textit{proof} of the Gross--Zagier identity passes through the spectral decomposition of the kernel of the Rankin--Selberg convolution on a product of automorphic quotients. This spectral decomposition invokes the representation theory of $\operatorname{GL}_2$ over the adeles (following the general framework of Borel--Jacquet~\cite{BorelJacquet1979}) and falls under the uncertainties examined in Chapter~\ref{sec:Gap} and Objective~\ref{q:SpectralDecomposition}.

\section{The cyclotomic main conjecture of Skinner and Urban}
\label{subsec:CalibrationSkinnerUrban}

The Skinner--Urban theorem on the cyclotomic Iwasawa main conjecture, in the range of hypotheses stated in~\cite[Theorem~3.6.4]{SkinnerUrban2014} and in its elliptic-curve specializations, provides the reverse divisibility in the Iwasawa-theoretic comparison. Under additional hypotheses this gives the equality of characteristic and \(p\)-adic \(L\)-function ideals for many elliptic curves, as stated in the elliptic-curve consequences drawn by Skinner and Urban~\cite{SkinnerUrban2014}.

\parahead{Logical input and output} For the logician, the Skinner--Urban theorem, used as a black box, has the following contract in the cases covered by its hypotheses. Its input is a modular elliptic curve~\(E/\Q\), a prime~\(p\) satisfying the ordinary and residual hypotheses, the additional local hypotheses required in the cited theorem, and the associated local conditions. Its output consists of a torsion $\Lambda=\mathcal O\llbracket T\rrbracket$ module~$X$ attached to the Selmer group, a $p$-adic $L$-function $L_p(E)$, and a divisibility relation between the corresponding height-one ideals. Once~$X$ is supplied by a witnessed finite presentation and~$L_p(E)$ is supplied as an element of~$\Lambda$, the divisibility assertion is arithmetical in the coefficients.

\parahead{The published proof level} The proof proceeds through the theory of automorphic forms on the unitary group $\operatorname{GU}(2,2)$, Eisenstein series, the Galois representations attached to these automorphic forms, and the lattice construction that produces the desired congruences. The published proof resides within $\ZFC$.

\parahead{Dependencies known to be eliminable} The standard algebraic infrastructure -- countable fields, eliminated universes, and maximal ideals in decidable Noetherian rings -- absorbs the elementary invocations of $\AC$ here exactly as it does in the prior modularity and descent arguments.

\parahead{Dependencies whose status is open} The Eisenstein series, intertwining integrals, Fourier expansions, and their comparison identities on \(\operatorname{GU}(2,2)\) belong to the open automorphic part of the argument. Their formalization requires the analytic statements invoked in the construction to be specified with their hypotheses and normalizations. A calibration of a full spectral decomposition would apply to this proof through a demonstrated dependency. Objective~\ref{q:SpectralDecomposition} retains this distinction.

The algebraic Iwasawa descent is treated here relative to the package \(\mathsf{IwAlg}(\Lambda)\). Once that package and a witnessed finitely presented torsion Selmer module are supplied over
\[
  \Lambda=\mathcal O\llbracket T\rrbracket
\]
the structure theorem up to pseudo-isomorphism, the characteristic ideal, and the \(\lambda\)- and \(\mu\)-invariants are formalized in \(\ACA\), by Theorem~\ref{thm:IwasawaStructureACA} and Corollary~\ref{cor:IwasawaCharacteristicIdealACA}. Thus the open burden in the Skinner--Urban input lies in the production of the local algebra package, in the automorphic construction of the characteristic ideal divisibility, in the comparison with the Selmer module, and in the production of the witnessed finite presentation to which the algebraic theorem applies.

\section{Serre's theorem on Galois representations}
\label{subsec:CalibrationSerre}

The theorem of Serre~\cite{Serre1972} asserts that for an elliptic curve $E/\Q$ without complex multiplication, the residual representation $\bar\rho_{E,\ell} \colon G_\Q \to \mathrm{GL}_2(\mathbb{F}_\ell)$ is surjective for all but finitely many primes $\ell$.

\parahead{Logical input and output} The logical form of Serre's theorem is especially clean. The input is a code~$e$ for a non-CM elliptic curve~$E_e/\Q$. The output is a bound~$B$ such that, for every prime~$\ell>B$, the residual representation
\[
  \bar\rho_{E_e,\ell}
  \colon G_\Q\longrightarrow \operatorname{GL}_2(\mathbb{F}_\ell)
\]
has full image. In symbols, the uniform contract has the form
\[
  \forall e\,
  \bigl(
    \mathsf{NonCM}(e)
    \rightarrow
    \exists B\,\forall \ell>B\,
    \mathsf{Surj}(e,\ell)
  \bigr)
\]
Once the splitting field of the $\ell$-division polynomial is coded, the predicate~$\mathsf{Surj}(e,\ell)$ is a finite group-theoretic predicate. The difficulty is the proof of the eventual bound~$B$, which passes through the $\ell$-adic image analysis and, in effective uses, through Chebotarev-type verification.

\parahead{The published proof level} Serre's proof studies the Galois action on the torsion points of \(E\), the resulting \(\ell\)-adic images, and the possible residual subgroups of \(\operatorname{GL}_2(\mathbb F_\ell)\)~\cite{Serre1972}. The representations themselves are obtained from the torsion points and their transition maps. Their realization in \'etale cohomology gives a further interpretation whose comparison theorem belongs to a proof route that uses it. The published argument admits a formulation within \(\ZFC\), while its internal calibration requires an examination of the arithmetic and group-theoretic steps retained by that route.

\parahead{Dependencies} The Galois representation \(\bar\rho_{E,\ell}\) is a finite group-theoretic object once the \(\ell\)-division field has been coded. For a fixed~\(\ell\), surjectivity may be verified by a finite certificate consisting of the splitting field of the \(\ell\)-division polynomial, the induced action on \(E[\ell]\), and a finite list of Frobenius elements whose images generate
\[
  \operatorname{GL}_2(\mathbb F_\ell).
\]
The traces \(a_p(E)\bmod \ell\) and determinants \(p\bmod \ell\) give the characteristic polynomials of Frobenius at good primes. They are useful finite data, provided that they are read together with a finite Galois-action code, or with a group-theoretic criterion proving that the displayed Frobenius classes force the full image.

The content of Serre's theorem is that, for a fixed non-CM curve, the representation is surjective for all but finitely many primes~\(\ell\). The exceptional set depends on the curve, and the question of a bound independent of the curve is the separate uniformity problem. The proof of eventual surjectivity uses the \(\ell\)-adic image analysis and the classification of the possible images. For each \(\ell\), the torsion groups and multiplication maps give
\[
  T_\ell(E)=\varprojlim_n E[\ell^n]
  \qquad\text{and}\qquad
  T_\ell(E)/\ell T_\ell(E)\cong E[\ell].
\]
The Galois actions on the finite torsion groups induce the action on the limit. An internal development must construct the compatible finite algebraic data and prove the displayed comparison, using the inverse-system conventions of \S\ref{subsec:ProfiniteGroups}.

The question of whether Serre's eventual-surjectivity theorem may be proved within a subsystem of second-order arithmetic therefore reduces in part to whether the relevant \(\ell\)-adic analysis can be formalized there. The ring \(\Z_\ell\) is not countable, but it has a standard second-order code as the inverse limit
\[
  \Z_\ell=\varprojlim_n \Z/\ell^n\Z
\]
or, equivalently, through fast \(\ell\)-adic Cauchy names. The Tate module \(T_\ell(E)\) is a free \(\Z_\ell\)-module of rank~\(2\), and the finite quotients \(E[\ell^n]\) are coded by finite algebraic data. Thus the objects themselves are accessible to the coding methods of~\S\ref{subsec:ProfiniteGroups}. The argument then passes to the classification of \(\ell\)-adic Lie subalgebras of \(\mathfrak{gl}_2(\Q_\ell)\), using finite-dimensional Lie theory over a local field. The reverse-mathematical status of this formalization remains open.

A separate verification burden arises from effective Chebotarev. To certify computationally that the image of \(\bar\rho_{E,\ell}\) is the full group \(\operatorname{GL}_2(\mathbb F_\ell)\) one uses Frobenius elements whose images generate the full group. For a proposed prime \(p\), the good-reduction condition, the trace \(a_p(E)\bmod \ell\), and the determinant \(p\bmod \ell\) are finite computations. For a fixed~\(\ell\), a displayed finite list of such primes is a certificate once the corresponding images in the coded Galois action have been verified.

For a uniform verification by Frobenius elements, one must prove that enough qualifying primes exist. A proof of that existence justifies the terminating search through finite lists of primes. Bounds of the kind furnished by the Lagarias--Odlyzko theorem~\cite{LagariasOdlyzko1977} additionally give a numerical search range. Objective~\ref{q:Chebotarev} concerns this quantitative route, its analytic dependencies belong to that route, and an assignment of the same cost to Serre's eventual-surjectivity theorem calls for a separate analysis of the proof used.

A further foundational question, distinct from the effective density input, concerns the coding of the family of global \(\ell\)-adic representations
\[
  \rho_{E,\ell}\colon G_\Q\longrightarrow \operatorname{GL}_2(\Z_\ell)
\]
as~\(\ell\) varies. For each fixed~\(\ell\), the representation has an arithmetic code within~\(\ACA\) by the methods of~\S\ref{subsec:ProfiniteGroups}. The uniformity statement then asks that these codes be compatible across primes in a way verifiable inside a single subsystem. This leaves a coherence obligation across the \(\ell\)-adic family, separate from the Chebotarev bounds.

\section{The encoding-verification and assembly gap}
\label{subsec:EncodingVerificationGap}

\begin{observation}[The encoding-verification and assembly gap]
\label{obs:EncodingVerificationGap}
The principal objects of the \(\BSD\) programme -- Galois representations, Hecke modules, Heegner classes, Iwasawa modules, Selmer groups, and local cohomology groups -- admit arithmetical codings of the kind surveyed in Chapter~\ref{sec:EncodingCapacity}. In many algebraic cases, their basic operations are also arithmetically definable once finite presentations, transition maps, and local data have been fixed.

The difficult step is internal proof. One must prove, inside the chosen subsystem, that the coded objects satisfy the exactness, duality, comparison, and compatibility theorems used by the published arguments. This includes the exactness of cohomology sequences, compatibility of local and global pairings, comparison maps in \(p\)-adic Hodge theory, and the passage from finite-level objects to patched limits.

There is also an assembly problem. The modular form used to define the \(L\)-function must be the same form whose Galois representation enters the deformation problem. The Selmer group in the Euler-system argument must be the Selmer group in the \(\BSD\) statement. The local conditions must survive these identifications without change. This coherence problem is isolated again in Objective~\ref{q:ComponentToSystem}.
\end{observation}

\section{Summary of the foundational analysis}
\label{subsec:CalibrationSummary}

The table distinguishes arithmetic interfaces from internal proofs of their production. An entry of \(\ZFC\) gives an ambient upper bound for the published development after universe elimination. It carries no assertion that the proof uses the full strength of \(\ZFC\).

\begin{table}[ht]
\centering
\small
\renewcommand{\arraystretch}{1.25}
\caption{Foundational status of the principal arithmetic interfaces.}
\label{tab:CalibrationSummary}
\begin{tabular}{@{}p{0.19\linewidth}p{0.20\linewidth}p{0.14\linewidth}p{0.39\linewidth}@{}}
\hline
\textit{Input} & \textit{Coded output} & \textit{Ambient theory} & \textit{Internal status}\\
\hline
Modularity & Modular-form and comparison data & \(\ZFC\) & Open. Retained monomial and finite-type selection interfaces have the conditional calibrations of Corollary~\ref{cor:UniformLowerBound}.\\
Kato Euler system & Finite classes and compatibility data & \(\ZFC\) & Production of the cohomological classes and reciprocity comparisons remains open.\\
Gross--Zagier and Kolyvagin & Height identity and descent data & \(\ZFC\) & The analytic identity, arithmetic duality, and auxiliary-prime inputs require separate formalizations.\\
Skinner--Urban & Selmer presentation and divisibility data & \(\ZFC\) & The algebraic structure theorem is verified relative to \(\mathsf{IwAlg}(\Lambda)\). Production of the arithmetic and automorphic inputs remains open.\\
Serre's theorem & Eventual residual-image bounds & \(\ZFC\) & Fixed residual-image calculations are finite after adequate Galois data are supplied. The uniform theorem remains uncalibrated.\\
\hline
\end{tabular}
\end{table}

The finite duality results in Section~\ref{subsec:CodedPoitouTate} likewise begin with adequate cohomology models and supplied duality and Euler certificates. Their production is the problem formulated in Objective~\ref{q:BrauerCoherenceACA}.

\chapter{The Expressibility-Provability Gap}
\label{sec:Gap}

The dependencies aggregated in Chapter~\ref{sec:Calibration} partition into three logical classes according to their foundational status. By grouping these results, we identify the foundational pressure points where the resistance to formalization remains essentially unexplored.

\section{Dependencies for which elimination strategies exist}
\label{subsec:Eliminable}

The dependencies cataloged below are those for which the countability or the computable/effective status of the relevant objects opens a route to avoidance of the corresponding set-theoretic axiom. In each case, the strength of the evidence for elimination varies, and the term ``elimination'' should be understood as referring to the level of arithmetic coding unless the contrary is stated.

Throughout, the level of foundational provenance (Definition~\ref{def:ThreeLevelsProvenance}) at which each result operates is indicated.

\parahead{The universe axiom} Eliminable by McLarty~\cite{McLarty2010}, as discussed in \S\ref{subsec:UniversesMcLarty}.

\parahead{Algebraic closures and the absolute Galois group} The construction of $\overline{\Q}$ within $\ACA$ (Proposition~\ref{prop:AlgebraicClosureACA}) and the coding of $G_\Q$ as a profinite group presented through a countable inverse system of finite groups (Proposition~\ref{prop:InverseLimitsACA}) resolve the most visible invocations of $\AC$. The coherence of the global-to-local embedding system, discussed in Remark~\ref{rem:UniformityAlgebraicClosure}, remains a third-level obligation.

\parahead{Maximal ideals of Noetherian base rings} Proposition~\ref{prop:MaximalIdealsNoetherian} constructs the membership set of a maximal ideal in \(\RCA\), relative to decidable membership in finitely generated ideals. The stated internal stabilization hypothesis supplies a finite generating list in \(\ACA\). The proposition concerns countable rings with a supplied enumeration. Complete local rings call for the separate maximal-ideal and comparison data described in Remark~\ref{rem:ApplicabilityDerivedRings}.

\parahead{The algebraic Iwasawa structure theorem} For the one-variable cyclotomic Iwasawa algebra
\[
  \Lambda=\mathcal O\llbracket T\rrbracket
\]
the structure theorem for witnessed finitely presented torsion \(\Lambda\)-modules is verified in~\(\ACA\) relative to \(\mathsf{IwAlg}(\Lambda)\) (Theorem~\ref{thm:IwasawaStructureACA}). The same verification gives the characteristic ideal and the Iwasawa \(\lambda\)- and \(\mu\)-invariants (Corollary~\ref{cor:IwasawaCharacteristicIdealACA}). This places the purely algebraic structure-theorem step on the supplied package, whose production remains open.

\section{Dependencies plausibly eliminable}
\label{subsec:PlausiblyEliminable}

The dependencies considered below have partial precedents in the coding and verification results of the preceding sections. Proposition~\ref{prop:InverseLimitsACA} supplies the compatible-sequence tree, and Proposition~\ref{prop:ComputabilityLValues} constructs central derivative names in~\(\RCA\) relative to the Mellin datum. The remaining questions concern the production of the arithmetic inputs, the control and comparison maps, the uniform supply of auxiliary primes, and the broader analytic theory. Each proposed reduction requires its own formal statement and proof.

\parahead{Profinite Galois modules and Iwasawa control data} The Tate module is an inverse limit of finite torsion modules. The discrete \(p\)-primary Selmer group over the cyclotomic extension is obtained through direct limits over finite extensions and torsion levels, with the restriction and coefficient maps specified by the Selmer construction. Its Pontryagin dual is a compact module represented through inverse limits of finite dual data. Proposition~\ref{prop:InverseLimitsACA} concerns this profinite side. The remaining work concerns the comparison between the arithmetic Selmer module and the witnessed torsion presentation of Theorem~\ref{thm:IwasawaStructureACA}, together with the control maps relating the finite layers to the cyclotomic extension.

\parahead{Complex analysis for \(L\)-functions} For a fixed modular elliptic curve, the central derivatives \(L^{(k)}(E,1)\) are computable from the Fourier coefficients and explicit error bounds, as in Proposition~\ref{prop:ComputabilityLValues}. This fixed-curve calculation is naturally placed within~\(\ACA\). The broader analytic apparatus is different. Uniform estimates over families of \(L\)-functions, family-level continuation, and the analytic input to effective Chebotarev remain uncalibrated, as noted in Remark~\ref{rem:AnalysisFloor} and Objective~\ref{q:Chebotarev}.

\parahead{Auxiliary-prime verification for fixed data} For a fixed elliptic curve and a fixed finite descent stage, a proposed auxiliary prime is checked by the finite predicate of Example~\ref{ex:KolyvaginPrimeSelection}. A supplied prime satisfying that predicate witnesses the corresponding existential assertion, and its verification is available in~\(\RCA\). The supply of primes through all required stages retains a separate existence obligation, even when the curve is fixed. The passage from such an existence theorem to a least-prime search, and the further role of an effective Chebotarev bound, are as described in \S\ref{subsec:CalibrationGZK} and Objective~\ref{q:Chebotarev}.

\parahead{The combinatorial core of Kolyvagin's descent} Once the initial Heegner class has been provided and the auxiliary primes have been selected, the descent proceeds by explicit cohomological operations on finite Galois modules. This combinatorial core is expected to be formalizable within $\ACA$ or $\ATR$.

The dependent-choice instances in the Euler system arguments invite a closer examination of their finite-level selection relations. If a selection relation is total and arithmetical on natural-number codes, relative to fixed set parameters, then \(\ACA\) forms its least-witness map and constructs the sequence by recursion on~\(\N\), as in Remark~\ref{rem:DependentChoice}. For completed names or other set-valued outputs, an additional existence argument is required. The norm-compatible families of Kato, Kolyvagin prime selection, and Iwasawa descent must each supply the relation, its domain, and the proof of its totality before this recursive construction can be invoked.

\section[Dependencies whose status remains open]{Dependencies whose status remains open: effective Chebotarev bounds, the period rings of \texorpdfstring{$p$}{p}-adic Hodge theory, and the adelic spectral decomposition}\label{subsec:Open}

The widest gaps in the present analysis arise from a small number of dependencies whose reverse-mathematical status is still almost untouched. The sheaf-theoretic operations in \'etale cohomology resist reduction to finite-dimensional arithmetic. The interface between the Taylor--Wiles limit and the number-theoretic regularity data remains unverified within second-order arithmetic. The period rings of \(p\)-adic Hodge theory, the spectral decomposition on automorphic quotients, and the analytic estimates behind uniform Chebotarev add further burdens beyond the fixed-curve computations of central derivatives.

\section{The cumulative challenge of a full encoding}
\label{subsec:CumulativeChallenge}

The dependencies cataloged above do not meet one another as isolated lemmas. Kato's Euler system combines \'etale cohomology, modularity, and \(p\)-adic Hodge theory. The cyclotomic main conjecture adds the spectral theory of automorphic forms. The Gross--Zagier formula draws from class field theory, Arakelov intersection theory, and the representation theory of~\(\operatorname{GL}_2\).

Thus each ingredient must be formalized in a code that the next ingredient can use. This is the assembly problem named in Observation~\ref{obs:EncodingVerificationGap} and set out explicitly in Objective~\ref{q:ComponentToSystem}.

\section{Fixed arithmetic data and uniform interfaces}
\label{subsec:FixedVsUniform}

Several forms of uniformity occur in the argument. The elliptic curve may vary. The residual prime and local deformation conditions may vary. A fixed deformation problem may also require infinitely many auxiliary levels. These variations have different formal roles.

For each fixed standard variable count, the monomial principle of Proposition~\ref{prop:FixedVariableMonomial} is available in \(\RCA\). Its universal closure over variable counts has strength \(\mathrm{WO}(\omega^\omega)\). The application to a family of deformation rings requires a uniformly stated monomial input.

The selection principles of Section~\ref{subsec:StressTestPatchedLimit} have a different domain. Their inputs are arbitrary sequences of finite types or arbitrary finite inverse systems. Their \(\ACA\)-reversals use a fixed binary alphabet or the fixed field \(\mathbb F_2\). A restricted arithmetic family may admit a weaker construction, and such a restriction requires its own analysis.

The distinction between compact and non-compact analysis does not coincide with the distinction between fixed and varying curves. A fixed arithmetic problem can involve a non-compact analytic domain, while a uniform family can admit explicit common error bounds. The analytic calibration must follow the estimates and existence statements actually used.

\chapter{Lower Bounds for Algebraic and Profinite Proof Interfaces}
\label{sec:LowerBounds}

The foundational analysis of a proof depends upon the precise principles retained in its formalization. A theorem about every countable field may have a reversal whose construction lies far from the number fields occurring in an arithmetic application. A similar distinction appears for inverse systems of finite groups. Their individual layers are elementary, while an unrestricted operation selecting stabilization data may carry substantial set-existence strength.

This chapter treats three interfaces used in approaches to modularity. The first concerns monomial divisibility with a variable number of indeterminates. The second concerns extension of valuations on arbitrary countable fields. The third concerns the selection of compatible finite types and stabilization indices in profinite constructions. Each interface receives an explicit formal statement. Its application to a chosen proof requires that this statement, with its displayed quantifiers, be retained in the formalization.

\begin{remark}[Three kinds of lower bound]
\label{rem:LowerBoundTaxonomy}
A \emph{library-level lower bound} measures the strength of a general theorem included in a formal development. A \emph{restricted-interface lower bound} measures the strength of that theorem after its inputs have been restricted to the family used by an arithmetic argument. A \emph{statement-level lower bound} concerns the arithmetic conclusion itself.

A library-level reversal becomes a restricted-interface reversal only after one proves that the objects used in the reversal belong to the restricted family, or after one gives a reduction to that family. The results below state their scope through their hypotheses. No restricted-interface reversal for the actual Taylor--Wiles families is proved here.
\end{remark}

\begin{remark}[Coefficient rings and quantification over inputs]
\label{rem:GeneralityOfAlgebraicInput}
Two independent restrictions deserve attention. One may fix the coefficient field, and one may restrict the ideals or sequences to those supplied by a deformation problem. The monomial reversal below survives the first restriction. Its proof works over the single finite field \(\mathbb F_2\). The second restriction requires further work, since arbitrary sequences of exponent vectors need not arise from the arithmetic construction.

The local fields occurring in the argument also require their proper codes. A finite extension of \(\Q_p\) is an uncountable field represented through a countable dense presentation and completed names. Its ring of integers is profinite. A number field is countable, and an absolute Galois group is profinite. These different objects should retain their distinct representations throughout the formal analysis.
\end{remark}

\begin{remark}[The role of modularity in the lower-bound analysis]
\label{rem:ModularityInLowerBounds}
The \(\Pi^0_2\) formulation of the rank equality in Proposition~\ref{prop:RankEqualityArithmeticComplexity} uses computable names for all central derivatives \(L^{(k)}(E,1)\), uniformly in~\(k\). Convention~\ref{conv:ModularityConvention} obtains these names through modularity and the Mellin computation of Proposition~\ref{prop:ComputabilityLValues}. The Euler product on its domain of absolute convergence does not by itself supply the central derivative names used in that calculation.

This dependency makes the choice of analytic input relevant to both the expressibility analysis and the analysis of the published proofs.

Under the convention adopted in this paper, modularity is granted as an external fact, and the conjecture is formulated within the arithmetical framework it provides. The interfaces calibrated in the present chapter belong to the published Taylor--Wiles route to modularity and its algebraic prerequisites. Their calibration applies to a formalization that retains the corresponding unrestricted principles.

If a proof of~\(\BSD\) obtained the required analytic continuation and central derivative data by another route, then the lower bounds attached to the Taylor--Wiles interfaces would apply only through a further demonstrated dependency. The analytic rank would still require a justified continuation to the central point. Definition~\ref{def:EffectiveContinuationCertificate} and Remark~\ref{rem:ConditionalAnalyticContinuation} provide the alternative certificate formulation considered here.
\end{remark}

With these preliminaries in place, we turn to the interfaces themselves. They arise from distinct mathematical sources. One appears below~\(\RCA\), at the level of first-order induction, in the algebraic preprocessing common to all the principal inputs. A second appears in the monomial core of the Noetherian arguments and is measured by the well-orderings of~\(\omega^m\) and of~\(\omega^\omega\). A third enters through the extension of valuations along countable field embeddings, where~\(\WKL\) is the precise cost of the general theorem. A fourth appears in the selection operations used to prepare a compatible tower, where the unrestricted principles have the exact cost~\(\ACA\). A fifth question, whether the homological algebra of the patching construction carries a cost exceeding that of the substrate upon which it rests, is examined in \S\ref{subsec:HomologicalDepthPatching}, and the arithmetic sources of its hypotheses are traced in \S\ref{subsec:NumberTheoreticProvenance}.

\section{A first-order floor beneath \texorpdfstring{$\RCA$}{RCA0}}
\label{subsec:FirstOrderFloor}

Before ascending through the subsystem hierarchy, it is worth descending one step below~$\RCA$ to the weaker base theory~$\mathsf{RCA}^*_0$, where exponentiation is present but~$\Sigma^0_1$ induction is omitted. Simpson and Smith prove that, over~$\mathsf{RCA}^*_0$, the assertion that every non-constant polynomial over every countable field admits a finite factorization into irreducibles is equivalent to~$\Sigma^0_1$ induction~\cite{SimpsonSmith1986}. They prove the same equivalence for the existence of an irreducible factor of a non-constant polynomial and for the finiteness of the set of roots of a non-zero polynomial.

This observation does not sharpen the subsystem lower bound over~\(\RCA\), since~\(\RCA\) contains~\(\Sigma^0_1\) induction by definition. Its role here is diagnostic. It marks the first-order floor beneath the algebraic coding used later, and it is not used in the lower-bound arguments over~\(\RCA\) and above.

The equivalence concerns arbitrary countable fields. Over~\(\Q\), over the number fields occurring in the modularity argument, and over finite fields, the factorization of a polynomial into irreducibles is performed by an explicit algorithm, whether by the classical method of Kronecker or by the combination of Berlekamp with the lifting of Zassenhaus, and a bound on the set of roots is computed from the coefficients. The general reversal supplies no lower bound for these restricted computations without a further reduction, and it leaves their induction strength undetermined. They may admit a treatment within the base theory, provided that the algorithms are formalized with their own bounds for termination and correctness.

\section{The monomial core and a fixed finite coefficient field}
\label{subsec:MonomialCore}

Fix \(m\geq 1\). For \(\alpha,\beta\in\N^m\), write
\[
  \alpha\preceq\beta
  \quad\Longleftrightarrow\quad
  \forall i<m\,
  \alpha(i)\leq\beta(i).
\]
The coding below uses sequences of exponent vectors. No set containing the upward closure of an arbitrary sequence is required.

\begin{definition}[Sequential monomial stabilization]
\label{def:SequentialMonomialStabilization}
Let \(\alpha=(\alpha_s)_{s\in\N}\) be a coded sequence in \(\N^m\). Its sequential monomial stabilization assertion is
\[
  \mathsf{MonStab}_m(\alpha)
  \quad\Longleftrightarrow\quad
  \exists b\,\forall s\,\exists i\leq b\,
  \alpha_i\preceq\alpha_s.
\]
For a fixed non-zero coefficient ring \(R\), put
\[
  J_s(\alpha)
  =
  (x^{\alpha_0},\ldots,x^{\alpha_s}).
\]
Every \(J_s(\alpha)\) has a displayed finite generating list.
\end{definition}

\begin{proposition}[Sequential monomial calibration]
\label{prop:FixedVariableMonomial}
Over \(\RCA\), uniformly in \(m\geq 1\), the following assertions are equivalent:
\begin{enumerate}[label=\textup{(\roman*)}]
\item Every sequence \(\alpha\colon\N\to\N^m\) contains indices \(i<j\) with \(\alpha_i\preceq\alpha_j\).

\item Every such sequence satisfies \(\mathsf{MonStab}_m(\alpha)\).

\item For every such sequence, the ascending chain \(J_s(\alpha)\) in \(\mathbb F_2[x_1,\ldots,x_m]\) is eventually constant.

\item The ordinal \(\omega^m\) is well-ordered.
\end{enumerate}
The equivalence of \textup{(ii)} and \textup{(iii)} remains valid for finitely generated monomial ideals in \(R\llbracket x_1,\ldots,x_m\rrbracket\), interpreted through their finite monomial generating lists.
\end{proposition}

\begin{proof}
Assume \textup{(i)}. Suppose that \textup{(ii)} fails for a sequence \(\alpha\). Starting with an index \(s_0\), choose \(s_{j+1}\) to be the least index greater than \(s_j\) such that
\[
  \forall i\leq s_j\,
  \alpha_i\npreceq\alpha_{s_{j+1}}.
\]
The failure of \textup{(ii)} supplies such an index at every stage. The defining search is relative recursive in \(\alpha\), so \(\RCA\) constructs the resulting sequence. It is a bad sequence for \(\preceq\), contrary to \textup{(i)}.

Conversely, assume \textup{(ii)} and choose \(b\) witnessing stabilization. Apply the displayed condition to \(s=b+1\). An index \(i\leq b\) then satisfies \(\alpha_i\preceq\alpha_{b+1}\), proving \textup{(i)}.

For a finite list of monomial generators, one has
\[
  x^\beta\in(x^{\alpha_0},\ldots,x^{\alpha_b})
  \quad\Longleftrightarrow\quad
  \exists i\leq b\,
  \alpha_i\preceq\beta.
\]
The forward implication follows by comparing the coefficient of \(x^\beta\). If no generator divides \(x^\beta\), then every summand in a proposed ideal-membership identity has zero coefficient at that monomial. The reverse implication follows by multiplication by \(x^{\beta-\alpha_i}\). The same coefficient argument applies to formal power series. Thus \textup{(ii)} and \textup{(iii)} are equivalent.

The equivalence of \textup{(i)} and \textup{(iv)} is Simpson's calibration of the componentwise ordering on \(\N^m\)~\cite{Simpson1988HBT}.
\end{proof}

\begin{corollary}[Uniform monomial stabilization]
\label{cor:UniformMonomialLowerBound}
Over \(\RCA\), the assertion
\[
  \forall m\geq 1\,\forall\alpha\colon\N\to\N^m\,
  \mathsf{MonStab}_m(\alpha)
\]
is equivalent to \(\mathrm{WO}(\omega^\omega)\). The coefficient field may be fixed throughout as \(\mathbb F_2\).
\end{corollary}

\begin{proof}
Apply Proposition~\ref{prop:FixedVariableMonomial} uniformly in \(m\). A descending sequence below \(\omega^\omega\) begins below some \(\omega^m\), after increasing \(m\) when necessary. Conversely, each \(\omega^m\) is an initial segment of \(\omega^\omega\). These reductions are available in \(\RCA\).
\end{proof}

\begin{corollary}[A conditional Taylor--Wiles monomial lower bound]
\label{cor:TaylorWilesWO}
Let \(T\) extend \(\RCA\). Suppose that a formalization in \(T\) includes sequential monomial stabilization for every coded sequence of exponent vectors and every finite variable count. Then \(T\) proves \(\mathrm{WO}(\omega^\omega)\).

This conclusion applies to a Taylor--Wiles formalization that retains that unrestricted monomial principle as an algebraic input. A formalization treating only the particular initial-exponent sequences produced by the deformation problem requires a separate reversal.
\end{corollary}

\begin{proof}
The retained principle is the assertion of Corollary~\ref{cor:UniformMonomialLowerBound}.
\end{proof}

\begin{remark}[Variable count and arithmetic families]
\label{rem:NoetherianInputVsIteration}
An unbounded variable count, considered externally, does not by itself identify the formal principle used by a proof. The argument must supply the relevant assertion uniformly within the subsystem. Moreover, a statement about all coded monomial sequences has a wider domain than a statement about the sequences attached to elliptic curves.

The same distinction applies to the image systems used in a Mittag--Leffler argument. Monomial stabilization and the production of image-stabilization indices are separate principles. Their relation must be supplied by the chosen construction.
\end{remark}

\section{Valuation extension and arithmetic local fields}
\label{subsec:ValuationFloor}

\begin{proposition}[General extension of valuations]
\label{prop:ValuationWKL}
Over \(\RCA\), the following assertions are equivalent:
\begin{enumerate}[label=\textup{(\roman*)}]
\item \(\WKL\).

\item For every embedding \(h\colon K\to L\) of countable fields and every valuation ring \(V\) of \(K\), there is a valuation ring \(W\) of \(L\) such that \(h^{-1}(W)=V\).
\end{enumerate}
\end{proposition}

\begin{proof}
This is the extension-of-valuations theorem of Hatzikiriakou and Simpson~\cite{HatzikiriakouSimpson1989}.
\end{proof}

The reversal concerns arbitrary countable embeddings and valuation rings. For a number field with a chosen prime above \(p\), finite local algebra and Henselian methods provide a more restricted construction. Its formal cost must be established from those data. Proposition~\ref{prop:ValuationWKL} gives no lower bound for that restricted construction.

If a formal development includes the full extension theorem as a proved library result, then it proves \(\WKL\). The use of one arithmetic instance has no such consequence without an additional reduction.

The nature of this bound is compactness-theoretic, of a kind distinct from the ordinal cost measured by Corollary~\ref{cor:TaylorWilesWO}. The reversal of Hatzikiriakou and Simpson constructs a countable field in which the paths through an infinite binary tree are coded by the possible extensions of a valuation, and the compactness of the tree is thereby forced. The extensions required by the modularity argument carry no indeterminacy of that kind. For a number field~$K = \Q(\alpha)$ and a rational prime~$p$, the valuations of~$K$ above~$p$ correspond to the irreducible factors of the minimal polynomial of~$\alpha$ over~$\Q_p$, and those factors are produced by the lemma of Hensel together with the Newton polygon, so that the extension is computed rather than asserted to exist. Proposition~\ref{prop:ValuationWKL} therefore measures the cost of the general extension theorem as it stands in the literature. A formalization passing instead through the explicit factorization would avoid this compactness argument, although the termination and correctness of the factorization, and its compatibility with the chosen local presentations, would still call for internal proofs, which the proposition does not calibrate.

\section{Finite-type selection and witnessed stabilization}
\label{subsec:StressTestPatchedLimit}

Patching often begins with finite data at arbitrarily large auxiliary levels. A compatible tower is obtained by selecting finite types that persist along a subsequence. The selection precedes the formation of the inverse limit. Its unrestricted form has an exact calibration.

The components of the freeness deduction examined in \S\ref{subsec:HomologicalDepthPatching} -- the Koszul complex, the Auslander--Buchsbaum induction, the Hilbert polynomial, the Artin--Rees lemma -- are algebraic operations performed on a finitely generated module over a regular local ring of known dimension. They leave aside the prior question of how the patched module~$M_\infty$ comes to satisfy the hypotheses under which they are invoked. The module is not given by a finite presentation over~$S$. It is assembled as an inverse limit
\[
  M_\infty \;=\; \varprojlim_n M_n
\]
of modules at successive auxiliary levels, and the transfer of structural properties from the finite levels to the limit is the step at which the homological layer draws upon the inverse-limit formalism of Proposition~\ref{prop:InverseLimitsACA} and the witnessed Mittag--Leffler exactness of Proposition~\ref{prop:WitnessedSequentialMittagLefflerExactness}. The present section examines the selection operations on which that transfer depends. Their unrestricted forms have exact calibrations.

\begin{definition}[Finite-type diagonal selection]
\label{def:FiniteTypeDiagonalSelection}
Let \((\sigma_s)_{s\in\N}\) be a coded sequence of binary strings with \(\operatorname{lh}(\sigma_s)=s\). A diagonal selection consists of a set \(X\subseteq\N\) and a strictly increasing map \(h\colon\N\to\N\) such that
\[
  h(j)\geq j
  \qquad\text{and}\qquad
  \sigma_{h(j)}\upharpoonright j=X\upharpoonright j
\]
for every \(j\).

The principle \(\mathsf{FTDiag}\) asserts that every such sequence admits a diagonal selection.
\end{definition}

\begin{theorem}[Finite-type diagonal selection]
\label{thm:FiniteTypeDiagonalACA}
Over \(\RCA\),
\[
  \mathsf{FTDiag}
  \quad\Longleftrightarrow\quad
  \ACA.
\]
\end{theorem}

\begin{proof}
Work first in \(\ACA\). Form the set \(U\) of binary strings \(\tau\) satisfying
\[
  \forall b\,\exists s>b\,
  \bigl(
    s\geq\operatorname{lh}(\tau)
    \wedge
    \sigma_s\upharpoonright\operatorname{lh}(\tau)=\tau
  \bigr).
\]
This is an arithmetically defined set. The empty string belongs to \(U\). Every member of \(U\) has an immediate extension in \(U\), since its infinitely many occurrences divide between two possible next bits. Choose the least such extension at each stage. Recursive comprehension relative to \(U\) gives a path \(X\).

Choose \(h(j)\) recursively to be the least sufficiently large index for which
\[
  \sigma_{h(j)}\upharpoonright j=X\upharpoonright j.
\]
The definition of \(U\) supplies an index at every stage. This proves \(\mathsf{FTDiag}\).

For the reversal, let \(f\colon\N\to\N\) be an injection. Define \(\sigma_s\) by
\[
  \sigma_s(e)=
  \begin{cases}
  1 & \text{when }\exists t<s\,f(t)=e\\
  0 & \text{otherwise}
  \end{cases}
  \qquad(e<s).
\]
This sequence exists in \(\RCA\). Apply \(\mathsf{FTDiag}\), obtaining \(X\) and \(h\).

If \(X(e)=1\), then the agreement at \(j=e+1\) supplies \(t<h(e+1)\) with \(f(t)=e\). Conversely, if \(f(t)=e\), then choose \(j>\max(e,t)\). Since \(h(j)\geq j\), the \(e\)-th bit of \(\sigma_{h(j)}\) is \(1\), and therefore \(X(e)=1\). Thus
\[
  e\in X
  \quad\Longleftrightarrow\quad
  \exists t\,f(t)=e.
\]
The range of every injection exists. This is equivalent to \(\ACA\) over \(\RCA\)~\cite{Simpson2009Subsystems}.
\end{proof}

Finite rings, modules, maps, and chosen identifications can be encoded by finite strings. Once finite bounds for their truncations are supplied, the unrestricted finite-type selection procedure contains the binary case of Theorem~\ref{thm:FiniteTypeDiagonalACA}. Presentations of Taylor--Wiles patching use finite-type subsequence extraction in this manner~\cite{TaylorWiles1995,Snowden2010TaylorWiles}. A reversal for the arithmetic family would require that the binary construction in the proof be represented by that family.

A second calibration concerns stabilization witnesses after an inverse system has been supplied.

\begin{theorem}[Uniform stabilization for finite inverse systems]
\label{thm:UniformFiniteMLACA}
Over \(\RCA\), the following principle is equivalent to \(\ACA\).

For every coded inverse system of finite groups, not necessarily abelian,
\[
  A_0\longleftarrow A_1\longleftarrow A_2\longleftarrow\cdots
\]
there is a map \(\lambda\colon\N\to\N\), with \(\lambda(n)\geq n\), such that
\[
  \forall n\,\forall m\geq\lambda(n)\,
  \operatorname{im}(\alpha_{m,n})
  =
  \operatorname{im}(\alpha_{\lambda(n),n}).
\]
The reversal holds already for elementary abelian \(2\)-groups, presented as finite-dimensional vector spaces over \(\mathbb F_2\).
\end{theorem}

\begin{remark}[The strength comes from the waiting time]
\label{rem:BoundedOrderStillACA}
The reversal can also be expressed through a coded sequence of inverse systems, each with every group equal to~\(\mathbb F_2\). In this formulation the output is one map \((e,n)\mapsto\lambda_e(n)\) for the entire sequence. Given an injection \(f\colon\N\to\N\), let \(A^{(e)}_n=\mathbb F_2\), and take the transition map to be the identity when no \(t\leq n\) satisfies \(f(t)=e\), and zero otherwise. Put
\[
  b(e)=\max\{1,\lambda_e(0)\}.
\]
Permanent stabilization gives
\[
  \exists t\,f(t)=e
  \quad\Longleftrightarrow\quad
  \exists t<b(e)\,f(t)=e.
\]
Thus recursive comprehension produces the range of~\(f\).

The sequence formulation follows from Theorem~\ref{thm:UniformFiniteMLACA} by one product construction. For a coded sequence \((A^{(e)}_n)_n\), put
\[
  B_n=\prod_{e\leq n}A^{(e)}_n
\]
and use the component transition maps while discarding the new coordinate. A stabilization map for \((B_n)_n\), evaluated at \(N=\max\{e,n\}\), supplies a stabilization stage for the \(e\)-th system at~\(n\), after composition with the map from level~\(N\) to level~\(n\). Hence one may take \(\lambda_e(n)=\lambda_B(N)\). The group-size bound of two applies to each system in the sequence formulation. The product system has growing finite groups, as does the reversal in the theorem.
\end{remark}

\begin{proof}
In \(\ACA\), the images in a fixed finite group form a descending chain of subgroups, which stabilizes because the group is finite. Commutativity plays no part in this argument. The assertion that a stage is permanently stable is arithmetical. Arithmetical comprehension therefore supplies the map choosing its least witness.

For the reversal, let \(f\colon\N\to\N\) be an injection. Put
\[
  A_n=\mathbb F_2^{\,n+1}.
\]
Define \(\alpha_n\colon A_{n+1}\to A_n\) coordinatewise by
\[
  (\alpha_n x)(e)=
  \begin{cases}
  0 & \text{when }\exists t\leq n\,f(t)=e\\
  x(e) & \text{otherwise}
  \end{cases}
  \qquad(e\leq n).
\]
All group tables and transition matrices are given by bounded computations.

Let \(\lambda\) witness stabilization. Replace \(\lambda(n)\) by \(\max(\lambda(n),n+1)\). The replacement is harmless, since a stabilization index remains one after being increased, and it guarantees that the composite \(\alpha_{\lambda(n),n}\) traverses at least one transition map. Without it the value \(\lambda(n)=n\) would leave the composite equal to the identity on~\(A_n\), and no coordinate would have been cleared. For \(m>n\), the \(e\)-th coordinate of the image in \(A_n\), where \(e\leq n\), is zero precisely when
\[
  \exists t<m\,f(t)=e.
\]
Otherwise that coordinate is unrestricted.

Fix \(e\), and consider the image in \(A_e\). If \(f(t)=e\) at some stage, then permanent stabilization forces the \(e\)-th coordinate to be zero by stage \(\lambda(e)\). Consequently,
\[
  \exists t\,f(t)=e
  \quad\Longleftrightarrow\quad
  \exists t<\lambda(e)\,f(t)=e.
\]
The right-hand side is bounded relative to \(f\) and \(\lambda\). Recursive comprehension gives the range of \(f\), proving \(\ACA\).
\end{proof}

\begin{remark}[A plateau supplies no stopping rule]
\label{rem:FiniteMLNoStoppingRule}
Equality of two consecutive images does not establish permanent stabilization. Consider a system whose groups are all \(\mathbb F_2\), with identity transition maps except for one zero map at a later stage. The image in the first group remains unchanged until that stage.

A stabilization witness therefore requires a proof about all later images, a supplied modulus, or a stronger structural property of the transition maps. A finite search for the first equality does not provide such a witness.
\end{remark}

\begin{remark}[Three profinite operations]
\label{rem:MittagLefflerChoice}
The existence of a path through an infinite recursively bounded tree is a \(\WKL\)-principle. A system of non-empty finite sets with supplied surjective transition maps has a path constructed in \(\RCA\) by least-preimage recursion. The unrestricted production of the stabilization map in Theorem~\ref{thm:UniformFiniteMLACA} has strength \(\ACA\).

Finite-type diagonal selection has a further requirement beyond path existence. Each selected finite type must occur at arbitrarily large stages of the original sequence. The predicate expressing those repeated occurrences is arithmetical and need not define a recursive tree.
\end{remark}

\section{The homological deduction after the interface data}
\label{subsec:HomologicalDepthPatching}

The Koszul complex, depth arguments, and the Auslander--Buchsbaum formula enter after the patched object has acquired the required module-theoretic properties. Their algebraic proofs stand apart from the production of those properties. This division gives a conditional deduction without assigning an ordinal to each algebraic operation.

The published proofs \cite{Wiles1995Modular, TaylorWiles1995} establish the freeness of the patched module \(M_\infty\) over the power series ring \(S=\mathcal O\llbracket x_1,\ldots,x_q\rrbracket\). The principal algebraic steps are as follows.

\parahead{The Koszul complex} The Koszul complex on the generators~$t_1,\ldots,t_d$ of the maximal ideal~$\mathfrak{m}_S$ of~$S$ (where~$d = q + 1$ is the Krull dimension) provides a free resolution
\[
  0 \longrightarrow \bigwedge\nolimits^d S^d
    \longrightarrow \cdots
    \longrightarrow \bigwedge\nolimits^1 S^d
    \longrightarrow S
    \longrightarrow k
    \longrightarrow 0
\]
of the residue field~$k = S/\mathfrak{m}_S$. The term at position~$i$ is a free $S$-module of rank~$\binom{d}{i}$, and the differentials are explicit matrices whose entries are the~$t_j$. For a fixed~$d$, this is a bounded complex and its construction is primitive recursive. The cohomology groups $\operatorname{Ext}^i_S(k, M_\infty)$, obtained by applying $\operatorname{Hom}_S({-}, M_\infty)$ to this complex, are computed by finitely many steps of linear algebra over~$S$ at each index~$i$.

In formal terms, the Koszul complex is simply an algorithm. It takes as input a finite sequence
\[
  t_1,\ldots,t_d
\]
of elements of a coded ring~$S$, and it produces a bounded cochain complex of length~$d$. The modules in the complex are finite free modules with explicitly known ranks, and the differentials are matrices whose entries are the~$t_i$ with signs. The verification that the differentials compose to zero is a finite calculation. Thus the logical question is whether the subsystem can form the required finite free modules, carry out the matrix operations, and reason uniformly in~$d$.

\parahead{Depth and the Auslander--Buchsbaum formula} The depth of a non-zero finitely generated $S$-module~$M$ is defined as $\operatorname{depth}_S(M) = \min\{i : \operatorname{Ext}^i_S(k, M) \neq 0\}$, following the development of regular local rings in Matsumura~\cite[Ch.~6]{Matsumura1989} and Bruns--Herzog~\cite[Ch.~1]{BrunsHerzog1998}. The proof of the Auslander--Buchsbaum formula itself is set out by Eisenbud~\cite[\S 19.1]{Eisenbud1995}.

The Auslander--Buchsbaum formula asserts that for a non-zero finitely generated module of finite projective dimension over a Noetherian local ring $(R, \mathfrak{m})$, one has
\[
  \operatorname{pd}_R(M) + \operatorname{depth}_R(M)
  = \operatorname{depth}_R(R).
\]
The proof proceeds by induction on the projective dimension, using the depth lemma for short exact sequences and the long exact sequence of~$\operatorname{Ext}$. For a regular local ring of dimension~$d$, the projective dimension of any finitely generated module is at most~$d$, so the induction terminates after at most~$d$ steps.

As a formal proof pattern, the Auslander--Buchsbaum formula is a bounded induction over the length of a finite free resolution. The input is a finite presentation of~$M$, a proof that~$S$ is regular local of dimension~$d$, and the Ext groups computed from the Koszul complex. The output is an equality of natural numbers
\[
  \operatorname{pd}_S(M)+\operatorname{depth}_S(M)=d.
\]
The induction has length at most~$d$. The remaining cost arises from the Noetherian facts needed to know that the finite resolution and the Ext groups have the required form, and from the existence and correctness proofs for the objects on which the induction operates.

\parahead{Hilbert--Samuel multiplicities} The Hilbert--Samuel function is
\[
  H_M(n)
  =
  \operatorname{length}_S(M/\mathfrak{m}_S^nM)
\]
where \(d=\dim_S M\) is the dimension of the support of~\(M\), and the Hilbert--Samuel multiplicity is conventionally written
\[
  e(M)
  =
  \lim_{n\to\infty}
  \frac{d!\,H_M(n)}{n^d}
\]
and is shown to exist through the theory of the Hilbert polynomial, whose existence is itself a consequence of the Hilbert basis theorem applied to the associated graded ring. The freeness conclusion follows from a comparison of the multiplicity of~$M_\infty$ with the rank of~$M_\infty / \mathfrak{m}_S M_\infty$ and the multiplicity of~$S$ itself.

In the coded proof, Hilbert--Samuel theory appears as an eventual-polynomial theorem. The input is a finite presentation of a module~$M$ over a local Noetherian ring~$S$, together with the $\mathfrak m$-adic filtration. The output is a bound~$N$ and rational coefficients such that, for all~$n\geq N$,
\[
  \operatorname{length}_S(M/\mathfrak m^nM)
\]
is given by a polynomial in~$n$. The displayed assertion has the shape
\[
  \exists N\,\exists \vec q\,\forall n\geq N\,\Theta(M,N,\vec q,n)
\]
where~$\Theta$ is a finite length computation once the graded module has been coded. The proof of the eventual polynomial behavior is the Noetherian part.

\parahead{The Artin--Rees lemma and the passage to the limit} The Artin--Rees lemma -- asserting that for an ideal~$I$ in a Noetherian ring~$R$, a finitely generated $R$-module~$M$, and a submodule~$N \subset M$, there exists~$k \geq 0$ such that $I^n M \cap N = I^{n-k}(I^k M \cap N)$ for all~$n \geq k$ -- enters the patching argument through the Krull intersection theorem, which guarantees the separation of the $\mathfrak{m}$-adic filtration on the patched module. The Artin--Rees lemma and the Krull theorem are proved in Atiyah--Macdonald~\cite[Ch.~10]{AtiyahMacdonald1969}, and the Rees algebra technique used in the proof is developed in Matsumura~\cite[\S 8]{Matsumura1989}.

The proof of the Artin--Rees lemma uses the Rees algebra~$R[It] = \bigoplus_{n \geq 0} I^n t^n$, whose Noetherian property follows from the Hilbert basis theorem. The number of generators of that algebra is not controlled by the dimension of the original ring.

At the level of codes, Artin--Rees is a stabilization theorem. The input is a coded ideal~$I$, a finitely generated module~$M$, and a submodule $N\subseteq M$. The output is an integer~$k$ such that, for all $n\geq k$,
\[
  I^nM\cap N = I^{n-k}(I^kM\cap N)
\]
Thus its direct logical form is
\[
  \exists k\,\forall n\geq k\,\Psi(I,M,N,k,n)
\]
with~$\Psi$ an arithmetical equality of finitely generated submodules. The standard proof obtains~$k$ by applying Noetherianity to the Rees module. The Artin--Rees step therefore rests on the same Noetherian substrate as the Hilbert polynomial, and its cost is inherited from the presentation of that substrate.

The four components just set out are algebraic operations of finite length at each fixed dimension. The question of their combined cost is taken up in Observation~\ref{obs:HomologicalLayerOrdinal} below, after the further difficulties of the passage to the limit have been described.

\parahead{The Auslander--Buchsbaum induction at unbounded dimension} One must first determine whether the induction within the Auslander--Buchsbaum formula conceals a transfinite dependency when the dimension $d = q + 1$ of~$S = \mathcal{O}\llbracket x_1, \ldots, x_q\rrbracket$ grows without bound across the collection of curves and auxiliary primes. The formula
\[
  \operatorname{pd}_S(M_\infty)
  \;+\; \operatorname{depth}_S(M_\infty)
  \;=\; d
\]
is proved by the induction described above, whose length is at most~$d$ for a regular local ring of dimension~$d$. The length is therefore controlled by the dimension even as~$d$ grows. That control concerns the induction alone, and it settles nothing about the proofs of existence and correctness for the resolutions and the Ext groups on which each step operates.

\parahead{Finite generation via Nakayama for complete modules} The Auslander--Buchsbaum formula applies only to a finitely generated module, and the finite generation of~\(M_\infty\) over~\(S\) is not given as part of the initial data. It is established through Nakayama's lemma for \(\mathfrak{m}\)-adically complete modules. One fixes a \(k\)-basis
\[
  \bar{e}_1,\ldots,\bar{e}_r
\]
of the fiber~\(M_\infty/\mathfrak{m}_S M_\infty\), and lifts it to elements
\[
  e_1,\ldots,e_r\in M_\infty.
\]
Given \(m\in M_\infty\), one writes
\[
  m=\textstyle\sum_{i=1}^{r} a_i^{(0)}e_i+m_1
  \qquad\text{with } m_1\in\mathfrak{m}_S M_\infty.
\]
At stage~\(j\), one writes
\[
  m_j=\textstyle\sum_{i=1}^{r} a_i^{(j)}e_i+m_{j+1}
  \qquad
  \text{with } a_i^{(j)}\in\mathfrak{m}_S^{\,j}
  \text{ and } m_{j+1}\in\mathfrak{m}_S^{\,j+1}M_\infty.
\]
The series
\[
  s_i=\sum_{j\geq 0}a_i^{(j)}
\]
converges in~\(S\), and completeness gives
\[
  m=\sum_i s_i e_i.
\]
The formal interpretation of this construction depends upon the codes for the successive corrections. The coefficients and remainders displayed above may be completed names, so their selection calls for an existence argument in the chosen presentation. A sufficient input is a total arithmetical relation on finite correction codes, relative to the supplied module data and the name of \(m\), whose witnesses specify coefficient approximations and certify the required remainder containment. If this relation and its correctness are supplied, then \(\ACA\) forms the least-witness map and assembles the compatible coefficient approximations into the names \(s_i\). Separatedness and continuity of the module operations then give the displayed equality. The complete Nakayama theorem for the supplied topology remains an explicit input to Proposition~\ref{prop:ConditionalPatchingReduction}.

The delicacy lies in the verification of the hypothesis upon which Nakayama's lemma operates. The claim that $M_\infty / \mathfrak{m}_S M_\infty$ is finite-dimensional over the residue field~$k$, with a dimension~$r$ that remains bounded uniformly across the patching levels, is a property of the specific modules constructed from the Galois-cohomological data at each level. In the published proofs this property is established through the identification
\[
  M_\infty / \mathfrak{m}_S M_\infty
  \cong
  \varprojlim_n \bigl(M_n / \mathfrak{m}_{S_n} M_n\bigr)
\]
and this is precisely the base-change point at which one interchanges the patching limit with the fiber-evaluation functor
\[
  M \longmapsto M / \mathfrak{m} M \cong M \otimes_S k.
\]
It is the most delicate right-exactness step in the passage to the limit. One applies the inverse limit to the short exact systems
\[
  0 \longrightarrow \mathfrak{m}_{S_n} M_n
  \longrightarrow M_n
  \longrightarrow M_n / \mathfrak{m}_{S_n} M_n
  \longrightarrow 0
\]
and witnessed Mittag--Leffler exactness gives
\[
  M_\infty\big/\varprojlim_n\mathfrak m_{S_n}M_n
  \cong
  \varprojlim_n\bigl(M_n/\mathfrak m_{S_n}M_n\bigr).
\]
Here the limit of the kernels is viewed as a submodule of \(M_\infty\) through the induced inclusion. The fiber comparison further requires
\[
  \varprojlim_n\mathfrak m_{S_n}M_n
  =\mathfrak m_S M_\infty
\]
inside that module. This identification belongs to the comparison data of Proposition~\ref{prop:ConditionalPatchingReduction}. The quotient system is controlled by the dimensions of its finite fibers together with surjectivity of the transition maps. If those dimensions are constant and the maps are surjective, then the maps are isomorphisms. A system of copies of a fixed finite-dimensional space with zero transition maps shows why the dimension condition alone leaves this conclusion undecided.

The Nakayama argument therefore has two formal inputs of particular importance, the correction procedure for the supplied topology and the comparison identifying the fiber of the completed module. The verification of these inputs for the arithmetic patching construction remains part of the work preceding Proposition~\ref{prop:ConditionalPatchingReduction}. Once they have been supplied in the indicated form, the sequential assembly proceeds within~\(\ACA\).

\parahead{Iterated regularity and the Mittag--Leffler interchange} The depth of~$M_\infty$ is established by showing that a system of parameters~$t_1, \ldots, t_d$ for~$S$ forms a regular sequence on~$M_\infty$: the element~$t_1$ is a non-zero-divisor on~$M_\infty$, the element~$t_2$ is a non-zero-divisor on $M_\infty / t_1 M_\infty$, and so forth through~$d$ stages. At each stage two operations of distinct logical provenance are performed, and it is worth separating them with care.

The first is a \textit{left-exactness} step. An inverse limit preserves an injective morphism of inverse systems, so a compatible family of finite-level injections gives an injection on the limits. For the Artinian truncations used here, an element of the maximal ideal acts nilpotently, and injectivity of that action on a non-zero finite-level module is impossible. The finite stages supply freeness, lifting, and comparison data. These data must then yield regularity on the successive quotients of \(M_\infty\). That limit-level regularity is retained as a hypothesis of Proposition~\ref{prop:ConditionalPatchingReduction}, as explained in Observation~\ref{obs:ResidualBurden}.

The second is a \textit{right-exactness} step. To identify the quotient of $M_\infty$ by $(t_1, \ldots, t_i)\, M_\infty$ with $\varprojlim_n M_n / (t_1, \ldots, t_i)\, M_n$ -- the identification that permits the induction to advance to the $(i+1)$-th stage -- one requires the right-exactness of the inverse limit applied to the surjection
\[
  M_n \;\xrightarrow{\;\pi_i\;}
  \; M_n / (t_1, \ldots, t_i)\, M_n
  \;\longrightarrow\; 0.
\]
This property does not hold in general. Write $K_n=(t_1,\ldots,t_i)M_n$ for the kernel at level~$n$. The property obtains when the system $\{K_n\}_n$ satisfies the Mittag--Leffler condition, that is, when the images in $K_n$ of the induced maps $K_{n'}\to K_n$ stabilize as~$n'\to\infty$ for each fixed~$n$. For the systems under consideration, where each~$M_n$ is a finitely generated module over an Artinian local ring, the modules are of finite length and the images form a descending chain of submodules of a module of finite length. The lengths are therefore non-increasing and bounded, so the chain is eventually constant. The index at which it becomes permanently constant is a further matter, treated in Remark~\ref{rem:FiniteMLNoStoppingRule}.

Two assertions should be held apart at this point. Witnessed exactness identifies the limit of the quotients with the quotient of \(M_\infty\) by the limit of the kernels \(\varprojlim_n (t_1,\ldots,t_i)M_n\). The identification of that limit with the submodule \((t_1,\ldots,t_i)M_\infty\) generated by the parameters in the completed module is a further comparison, and it is retained among the hypotheses of Proposition~\ref{prop:ConditionalPatchingReduction} rather than supplied by the exactness argument.

The \textit{iteration} requires attention. At the first stage one verifies the witnessed Mittag--Leffler condition for the system~$\{M_n\}_n$ and passes to the quotient system~$\{M_n/t_1M_n\}_n$. At the second stage one verifies the condition for this new system and passes to $\{M_n/(t_1,t_2)M_n\}_n$, and so on through~$d$ stages. The word \emph{witnessed} carries the weight at this stage. For each fixed finite level~$n$ and each~$i\leq d$, a stabilization index must be supplied along with the system, for the reason given in Remark~\ref{rem:FiniteMLNoStoppingRule}. The construction below therefore takes the stabilization map as part of its input.

This witnessed stabilization is precisely the input needed for Proposition~\ref{prop:WitnessedSequentialMittagLefflerExactness}. The formal proof selects stabilization indices by arithmetic least-witness selection, and then applies the sequential exactness argument level by level. The construction does not require a choice over an uncoded family of liftings.

The monomial Noetherian principle enters through ascending chains and the associated graded and Rees-algebra arguments. Permanent stabilization of a descending image chain in a finite module follows from finite length. Production of stabilization indices for all target levels is a further assertion, whose unrestricted form has strength~\(\ACA\) by Theorem~\ref{thm:UniformFiniteMLACA}. The monomial calibration at \(\mathrm{WO}(\omega^\omega)\) supplies no such witness-production theorem by itself. For fixed~\(d\), the quotient argument consists of finitely many applications of the supplied witnessed exactness theorem. A reduction of the required arithmetic stabilization data to another principle would need its own proof.

\parahead{The filtration comparison and the Hilbert--Samuel multiplicity} Once \(M_\infty\) is finitely generated over the regular local ring \(S\), its associated graded module is finitely generated over \(\operatorname{gr}_{\mathfrak m_S}(S)\). Indeed, a surjection \(S^r\to M_\infty\) induces a graded surjection
\[
  \operatorname{gr}_{\mathfrak m_S}(S)^r
  \longrightarrow
  \operatorname{gr}_{\mathfrak m_S}(M_\infty)
  \longrightarrow 0.
\]
The graded ring is \(k[y_1,\ldots,y_d]\), so Hilbert--Serre theory gives eventual polynomial behavior for
\[
  H(n)=\operatorname{length}_S(M_\infty/\mathfrak m_S^nM_\infty).
\]
For a non-zero module of depth \(d\), this polynomial has degree \(d\). The Artin--Rees lemma controls the filtration induced on a submodule and its comparison with that submodule's own adic filtration~\cite[Ch.~10]{AtiyahMacdonald1969}. Finite generation of the associated graded module for the displayed adic filtration follows directly from the chosen generators.

A further question concerns the computation of \(H(n)\) from the patching levels. For each fixed \(n\), one needs a comparison
\[
  M_\infty/\mathfrak m_S^nM_\infty
  \cong
  \varprojlim_m M_m/\mathfrak m_{S_m}^nM_m.
\]
Suppose that the quotient systems have compatible residue-field identifications, surjective transition maps, and a supplied bound on their lengths for this \(n\). Their lengths are then non-decreasing as \(m\) increases and are eventually constant. A surjection between two finite-length modules of equal length is an isomorphism, so the stabilized quotient computes \(H(n)\). Witnessed Mittag--Leffler exactness and the identification of the limit of the kernels with \(\mathfrak m_S^nM_\infty\) remain separate inputs to this comparison. Surjectivity alone supplies no bound on the lengths.

This argument compares a patching limit with each fixed filtration quotient. The eventual polynomial assertion then concerns the filtration index \(n\). A simultaneous interchange of two numerical limits would require further justification. The complete Nakayama step uses the separated completeness and the finite-dimensional fiber retained in Proposition~\ref{prop:ConditionalPatchingReduction}. Once finite generation has been obtained, Artin--Rees and Krull intersection may be used to compare the resulting module filtrations within the supplied local algebra.

After the Hilbert polynomial has been supplied, a multiplicity comparison is an arithmetic calculation on its leading coefficient. The freeness deduction in Proposition~\ref{prop:ConditionalPatchingReduction} uses finite generation, a regular sequence of length \(d\), and Auslander--Buchsbaum. These hypotheses give projective dimension zero and hence freeness. A multiplicity computation belongs to a proof route that retains such a numerical comparison, with its own comparison data. The remaining formal work is to prove that the finite generation, quotient identifications, and regularity hypotheses hold together for the arithmetic patching construction.

\begin{observation}[Scope of the homological calibration]
\label{obs:HomologicalLayerOrdinal}
A finite complex has finitely many differentials, yet the existence and correctness of its kernels, syzygies, and resolutions depend upon the surrounding algebra. The number of steps in a resolution does not determine the proof-theoretic ordinal of its construction.

The Rees algebra attached to an ideal may require additional generators beyond the Krull dimension of the original ring. Thus the dimension alone supplies no justified bound of the form \(\omega^d\) for every Noetherian argument used in Artin--Rees theory.

The present chapter gives no ordinal upper bound for the combined homological construction. Its established lower bounds concern the explicit monomial and selection principles stated above.
\end{observation}

\begin{certproposition}[Conditional algebraic reduction of patched freeness]
\label{prop:ConditionalPatchingReduction}
Let \(T\) extend \(\RCA\). Let
\[
  S=\mathcal O\llbracket x_1,\ldots,x_q\rrbracket
\]
be a coded regular local ring of dimension \(d=q+1\), with regular system of parameters \(t_1,\ldots,t_d\). Suppose that \(T\) has the following data and internal results:
\begin{enumerate}[label=\textup{(\roman*)}]
\item a separated, complete \(S\)-module \(M_\infty\), represented through a coded patching construction.

\item a finite-dimensional fiber \(M_\infty/\mathfrak m_S M_\infty\), together with lifts of a basis.

\item the complete Nakayama theorem for this module and its supplied topology.

\item for every \(i<d\), injectivity of multiplication by \(t_{i+1}\) on
\[
  M_\infty/(t_1,\ldots,t_i)M_\infty.
\]

\item the local algebra needed to deduce finite projective dimension, the Auslander--Buchsbaum formula, and freeness of finitely generated projective modules over \(S\).

\item the comparison and stabilization data needed to identify the displayed quotients with the quotients used in the patching construction.
\end{enumerate}
Then \(T\) proves that \(M_\infty\) is finite free over \(S\).
\end{certproposition}

\begin{proof}
The supplied complete Nakayama theorem shows that the chosen lifts generate \(M_\infty\). If the fiber is zero, then \(M_\infty=0\), and the conclusion follows.

Otherwise \(M_\infty\) is a non-zero finitely generated module. The injectivity hypotheses give a regular sequence of length \(d\), so
\[
  \operatorname{depth}_S(M_\infty)=d.
\]
The supplied local algebra gives finite projective dimension and
\[
  \operatorname{pd}_S(M_\infty)
  +
  \operatorname{depth}_S(M_\infty)
  =
  d.
\]
Hence the projective dimension is zero. The final local algebra hypothesis gives finite freeness.
\end{proof}

\begin{observation}[The residual verification burden]
\label{obs:ResidualBurden}
The hypotheses of Proposition~\ref{prop:ConditionalPatchingReduction} retain the production of the compatible tower, its topology, the fiber comparison, the quotient comparisons, and limit-level regularity as separate obligations.

Hypothesis~\textup{(iv)} of that proposition cannot be verified level by level. At an Artinian finite level, an element of the maximal ideal acts nilpotently. On a non-zero module, such an action cannot also be injective, so the regularity asserted at the limit fails at every finite stage of the tower. It must therefore be obtained through an appropriate lifting, freeness, or control argument, such as the freeness of the finite-level modules over the group rings that precedes the passage to the augmentation quotients.

The unrestricted selection procedures used to prepare the tower have the calibrations of Theorems~\ref{thm:FiniteTypeDiagonalACA} and~\ref{thm:UniformFiniteMLACA}. Their restrictions to the arithmetic patching families remain to be studied.
\end{observation}

\begin{remark}[Completed names and the assertion of freeness]
\label{rem:FreenessSorts}
An element of \(S\), or of a completed module, is generally represented by a set. Quantification over all such elements therefore introduces set quantifiers. The generation statement for \(M_\infty\) cannot be assigned a \(\Pi^0_2\) form merely by replacing its elements with completed names.

A supplied compatible family of finite-level isomorphisms can provide an arithmetical verification predicate for that family. The proof that the family induces an isomorphism on all completed names is a further assertion in second-order arithmetic.
\end{remark}

\section{The arithmetic sources of the interface hypotheses}
\label{subsec:NumberTheoreticProvenance}

Observation~\ref{obs:ResidualBurden} localizes the residual burden of the patching argument at the \textit{interface} between the homological deduction and the number-theoretic inputs that supply its hypotheses. The freeness of the finite-level modules~$M_n$ over the auxiliary coefficient rings, the uniform rank condition on the fibers~$M_n / \mathfrak{m}_{S_n} M_n$, the precise structure of the transition maps, and the comparisons through which regularity is obtained on the completed module are properties whose proofs in the published literature traverse number-theoretic machinery of considerable depth. The present section traces these dependencies to their origins, asking for each whether the proof inhabits the territory of $p$-adic Hodge theory, of the spectral decomposition on adelic quotients, or of some further input whose proof-theoretic cost has not been examined.

\parahead{Logical form of the interface} At this point the homological argument asks for finite-level freeness and control data. Fix the finite coefficient truncations used at each patching level. A code \(M_n\) then presents a module over a finite auxiliary coefficient ring, together with its action and the finite maps required at that stage. A certificate \(w_n\) verifies the displayed free presentation, the fiber dimension, and the compatibility of these maps. The predicate
\[
  \mathsf{TWData}(E,p,n,Q_n,M_n,w_n)
\]
is decidable on these finite codes. The prescribed Frobenius conditions on \(Q_n\) are included in the predicate. Uniform production of these data has the form
\[
  \forall n\,\exists Q_n\,\exists M_n\,\exists w_n\,
  \mathsf{TWData}(E,p,n,Q_n,M_n,w_n).
\]
A presentation in which \(M_n\) is instead returned by a fixed procedure includes that procedure's halting transcript in \(w_n\), with its totality and arithmetic interpretation specified. The finite module is interpreted as the required Hecke-module truncation through the comparison hypotheses. A module over \(\mathcal O[\Delta_n]\) before coefficient truncation calls for completed names.

The passage from these certificates to a compatible tower, and from that tower to regularity on \(M_\infty\), uses the comparison and control assertions retained in Proposition~\ref{prop:ConditionalPatchingReduction}. Injectivity of a parameter on a non-zero Artinian truncation is excluded by Observation~\ref{obs:ResidualBurden}. The exposition below first considers Hecke-module freeness and the numerical balance supplied by the Greenberg--Wiles formula. The latter depends upon local deformation theory and class field theory. Auxiliary-prime existence, with quantitative bounds when the chosen route uses them, forms the remaining dependency in Observation~\ref{obs:ThreeDependencyChains}.

\parahead{The uniform rank condition and the theory of Hecke modules} The assertion that the fibers~$M_n / \mathfrak{m}_{S_n} M_n$ are of constant dimension across patching levels -- the condition upon which the Nakayama step of \S\ref{subsec:HomologicalDepthPatching} depends -- traces its origin to the freeness of~$M_n$ as a module over the group ring~$\mathcal{O}[\Delta_n]$, where~$\Delta_n$ is the diamond operator group at auxiliary level~$Q_n$. In the published proofs of the modularity theorem for~$\operatorname{GL}_2$ over~$\Q$~\cite{Wiles1995Modular, TaylorWiles1995}, this freeness is established through the theory of Hecke operators acting on spaces of modular forms of prescribed level and weight.

For~\(\operatorname{GL}_2\) over~\(\Q\), part of the input is the \(q\)-expansion principle together with the Atkin--Lehner theory of newforms, introduced in~\cite{AtkinLehner1970} and developed in modern form by Diamond--Shurman~\cite[Ch.~5]{DiamondShurman2005}. The complex-analytic assertion that a modular form is determined by its Fourier expansion is governed by the identity theorem for holomorphic functions on a connected domain, and the compact estimates needed for this uniqueness lie within the scope of Proposition~\ref{prop:CompactnessBoundary}.

The integral form of the \(q\)-expansion principle, and the freeness statements for Hecke modules over the group rings \(\mathcal O[\Delta_n]\), carry further arithmetic content. They involve integral structures on modular curves, Hecke correspondences, and the comparison between the finite-level Hecke modules used in patching and the corresponding spaces of modular forms. These arguments remain finite-dimensional and arithmetically coded for the \(\operatorname{GL}_2\) case over~\(\Q\), but their internal verification in a weak subsystem is a separate obligation. In particular, this part of the regularity input should not be reduced merely to the complex identity theorem.

The assessment just offered governs the modularity theorem for~$\operatorname{GL}_2$ over~$\Q$. For the Skinner--Urban proof of the cyclotomic main conjecture~\cite[Theorem~3.6.4]{SkinnerUrban2014}, the analogous uniform rank condition involves Hecke modules on the unitary group~$\operatorname{GU}(2,2)$, and the multiplicity-one results for automorphic representations of higher-rank groups do traverse the spectral decomposition of~$L^2$ on non-compact adelic quotients.

The two cases should not be conflated, and the assessment that the spectral theory does not enter the regularity hypotheses is to be understood as restricted to the~$\operatorname{GL}_2$ instance of the Taylor--Wiles argument.

\parahead{The numerical balance and the Galois-cohomological Euler characteristic} The numerical balance in the patching argument is expressed through the tangent and dual Selmer dimensions. For a fixed-determinant deformation problem at an odd prime \(p\), with \(\bar\rho\) absolutely irreducible, put \(M=\operatorname{ad}^0\bar\rho\) and define
\[
  \delta
  =\dim_k H^1_\Sigma(G_{\Q,S},M)
  -\dim_k H^1_{\Sigma^\perp}(G_{\Q,S},M^\vee(1)).
\]
For a minimal unframed presentation over \(\mathcal O\), the number \(g\) of generators is the tangent dimension, so
\[
  g=\dim_k H^1_\Sigma(G_{\Q,S},M)
  =\delta+\dim_k H^1_{\Sigma^\perp}(G_{\Q,S},M^\vee(1)).
\]
If the dual Selmer group vanishes for the deformation problem under consideration, then \(g=\delta\). The comparison between the tangent space and a minimal presentation belongs to deformation theory. Framed problems and presentations over local deformation rings have their own additional terms. The auxiliary-prime construction supplies the required dual Selmer control, while the Euler characteristic gives the displayed dimension difference.

The equality is derived from the Greenberg--Wiles formula~\cite{Wiles1995Modular}, itself a consequence of the Poitou--Tate exact sequence, and it takes the form
\[
\begin{aligned}
  \delta
  \;=\;{}&
  \sum_{v \in S}\!\Bigl(
    \dim_k H^1_f(G_{\Q_v},\,\operatorname{ad}^0\bar{\rho})
    \;-\;
    \dim_k H^0(G_{\Q_v},\,\operatorname{ad}^0\bar{\rho})
  \Bigr)\\
  &\;-\;
  \dim_k H^0\bigl(G_{\Q,S},\,(\operatorname{ad}^0\bar{\rho})^\vee(1)\bigr).
\end{aligned}
\]
Here the sum runs over a finite set~$S$ of places (including~$p$, the archimedean place, and the primes of bad reduction), $H^1_f$ denotes the local condition imposed by the deformation problem, and the global invariant term $\dim_k H^0(G_{\Q,S},\operatorname{ad}^0\bar\rho)$ has been omitted because absolute irreducibility of~$\bar\rho$ and the oddness of~$p$ force it to vanish. The trace-zero adjoint is used throughout, in agreement with Corollary~\ref{cor:WilesGreenbergFormulaACA}. The formula is an identity among finite integers, and its statement is a~$\Delta^0_0$ assertion about specific dimensions. The proof that these integers satisfy the indicated relation, however, traverses the Poitou--Tate nine-term exact sequence, and it is in this traversal that two substantial dependencies reveal themselves.

\parahead{The local condition at~\(p\) and its comparison theory} The first dependency lies at the prime~\(v=p\), where the local tangent condition for \(\operatorname{ad}^0\bar\rho\) is determined by the deformation problem. The ordinary and finite-flat problems in~\cite[Ch.~1]{Wiles1995Modular} use their respective deformation theories. Under suitable hypotheses, finite-flat deformation theory can be studied through finite group schemes and their linear-algebraic classifications. Crystalline deformation problems call for the comparison theory appropriate to their weights and coefficient category.

For a characteristic-zero representation~\(V\), the period functor is
\[
  D_{\mathrm{cris}}(V)
  =(V\otimes_{\Q_p}B_{\mathrm{cris}})^{G_{\Q_p}}.
\]
Its relation to filtered \(\varphi\)-modules is governed by the crystalline comparison theory. A residual representation requires an integral or torsion formulation before a local tangent space can be extracted. The relevant data include the coefficient category, the deformation condition, and the extension groups through which that condition is expressed.

The foundational analysis therefore follows the particular comparison theorem used by the chosen proof. A route through \(D_{\mathrm{cris}}\) includes the construction and properties of its period ring. A finite-flat classification presents a separate formalization problem, whose dependence on that construction must be traced in its own proof. Once an adequate finite presentation of the local tangent condition has been supplied, its dimension is computed by finite linear algebra. The comparison and its uniform applicability across the required deformation problems remain the preceding obligations considered in Objective~\ref{q:pAdicHodge}.

\parahead{The Poitou--Tate exact sequence and the infrastructure of class field theory} The second dependency is of broader scope. The Greenberg--Wiles formula is derived from the nine-term Poitou--Tate exact sequence relating the global Galois cohomology to the local cohomology at each place, and the proof of this sequence requires three principal inputs from arithmetic.

The first is Tate's local duality for Galois cohomology of finite modules over local fields, established in~\cite{Tate1963} and presented in its cohomological form in Milne~\cite[Ch.~I, \S 2]{Milne2006}. For a non-archimedean place~$v$, a finite~$G_{\Q_v}$-module~$M$ and its Cartier dual~$M^*$, the theorem establishes a perfect pairing
\[
  H^i(G_{\Q_v}, M)
  \times
  H^{2-i}(G_{\Q_v}, M^*)
  \longrightarrow
  H^2(G_{\Q_v}, \overline{\Q}_v^\times)
  \cong \Q / \Z.
\]
For finite modules over local fields with finite residue field, the cohomology groups are themselves finite, and the duality asserts that the displayed pairing is non-degenerate, an arithmetical assertion that is stronger than the equality of the two orders it implies. The proof, in its most elementary form, uses the structure of the Brauer group of a non-archimedean local field (which is~$\Q/\Z$, computed by the invariant map of local class field theory, the real and complex places contributing~$\Z/2\Z$ and~$0$ and being handled by the modified convention) and the compatibility of the cup product with the inflation-restriction sequence. For local fields of characteristic zero, local class field theory may be developed through the theory of Lubin--Tate formal groups~\cite{LubinTate1965}, a construction that is algebraic and explicit, proceeding by universal power series operations whose coefficients are determined by a uniformizer and a Frobenius lift. The formalization of this construction within~$\ACA$ has not been carried out, yet the objects involved -- formal power series over the ring of integers of a local field, their endomorphisms, the torsion points of the associated formal group -- admit countable presentations through finite quotients and completed names, by the methods of Chapter~\ref{sec:EncodingCapacity}. The data are arithmetical and the operations explicit, yet the proof that they assemble into the local reciprocity map with the correct properties remains unformalized.

The second input is the global reciprocity law, which connects the local duality pairings at all primes of~$\Q$ into a coherent global statement. In its cohomological form, the reciprocity law asserts the exactness of
\[
  0 \longrightarrow \operatorname{Br}(\Q)
  \longrightarrow
  \textstyle\bigoplus_v \operatorname{Br}(\Q_v)
  \longrightarrow \Q/\Z
  \longrightarrow 0.
\]
The proof of this exact sequence is the deepest component of class field theory. The cohomological approach (following Artin--Tate and Neukirch~\cite{NeukirchSchmidtWingberg2008}) develops the theory through the Brauer group and Tate cohomology of finite groups, without appeal to~$L$-functions or to the analytic apparatus of the density theorem. The analytic approach, by contrast, uses the non-vanishing of Hecke~$L$-functions at~$s = 1$ for non-trivial characters -- a theorem whose proof involves the analytic theory of Dirichlet series and the logarithmic derivative of the Dedekind zeta function near the pole at~$s = 1$. For the purpose of the present inquiry, the cohomological approach presents the more favorable route, since it avoids the analytic apparatus whose proof-theoretic cost is examined in Objective~\ref{q:Chebotarev}. The Galois groups in this approach are finite, but the multiplicative, id\`ele, and id\`ele-class coefficient groups are infinite, so the finiteness of the Galois group alone gives no reduction to finite-dimensional computations. Their codes, cohomology groups, and comparison maps call for separate internal constructions, and no internal verification that the coded groups satisfy the requisite exactness properties is known.

The third input is a collection of compatibility conditions -- the commutativity of diagrams relating the local and global pairings through the localization maps -- whose proofs involve a careful tracking of signs, normalizations, and cup product identities in the cohomology of profinite groups. The sign conventions and cup-product verifications are carried out in Neukirch--Schmidt--Wingberg~\cite[Ch.~VIII, \S 6]{NeukirchSchmidtWingberg2008}, while the corresponding local-global diagrams appear in Milne~\cite[Ch.~I, \S 4]{Milne2006}. These compatibilities are, in a precise sense, the connective tissue of the Poitou--Tate sequence, and their formalization is a task of internal provability rather than of encoding.

\parahead{Where the spectral decomposition enters} The foregoing analysis permits a partial answer to the question posed at the opening of this section. For the Taylor--Wiles argument as it applies to the modularity of elliptic curves over~$\Q$ -- the $\operatorname{GL}_2$ instance -- the finite-level freeness and control arguments are treated separately from the spectral inputs on non-compact adelic quotients. The dependencies concentrate in two regions.

The first is the local deformation theory at~\(p\), through which the prescribed tangent condition is computed. Its comparison input depends upon the ordinary, finite-flat, or crystalline problem under consideration. A theorem proved uniformly for the required inputs may be invoked across the patching levels within the same subsystem. The internal proof of that theorem, together with the verification of its hypotheses at those levels, belongs to the inquiry of Objective~\ref{q:pAdicHodge}.

The second is the arithmetic infrastructure of class field theory, through which the Poitou--Tate exact sequence is established. The cohomological development of this infrastructure avoids $L$-functions and spectral theory, yet it involves the global reciprocity law and the Brauer group exact sequence, whose formalizations within~$\ACA$ are open problems.

The spectral decomposition on non-compact quotients enters the~$\BSD$ programme through distinct channels -- the Gross--Zagier formula (through the Rankin--Selberg convolution) and the Skinner--Urban cyclotomic main conjecture (through the Eisenstein series on~$\operatorname{GU}(2,2)$) -- and its contribution to the finite-level regularity hypotheses is indirect. It is mediated through the \textit{construction of Galois representations} attached to automorphic forms rather than through the Euler characteristic computation itself. For the~$\operatorname{GL}_2$ case, the relevant Galois representations are constructed from the \'etale cohomology of modular curves (by the Eichler--Shimura relation and the work of Deligne~\cite{Deligne1971}), a construction of a cohomological nature, which does not require the full spectral decomposition of~$L^2$ on the adelic quotient. One should observe that if this favorable assessment pertains to the~$\operatorname{GL}_2$ instance, then it cannot be extended to~$\operatorname{GU}(2,2)$ without a separate analysis.

\parahead{The descriptive complexity of the verification} A final observation bears on the descriptive complexity of the assertions whose proofs traverse these dependencies. At each finite auxiliary level~$n$, a supplied basis, an isomorphism with a finite free module over the auxiliary coefficient ring, and a commuting diagram of transition maps are~$\Delta^0_1$ assertions, since each amounts to a finite computation on displayed tables. The uniform rank condition is likewise~$\Delta^0_1$ at each level. Regularity on the completed module belongs to a later stage and is not among these finite checks. The assertions themselves are therefore arithmetical, and the obstacle to internal verification within~$\ACA$ lies in the proof-theoretic cost of the theorems that establish them, rather than in the descriptive complexity of the statements.

The remaining burden concerns proofs that the finite assertions hold and that their compatible limits satisfy Proposition~\ref{prop:ConditionalPatchingReduction}. Arithmetic duality supplies the numerical balance, while the chosen local deformation theory supplies the tangent condition at~\(p\). A route using period rings retains their construction and comparison theorems among its dependencies. The finite group scheme routes require an examination of their own classification and extension arguments. The present analysis gives no internal calibration of these arithmetic inputs.

\begin{observation}[Three dependency chains for the regularity hypotheses]
\label{obs:ThreeDependencyChains}
The arithmetic data through which the numerical balance and the control properties of the Taylor--Wiles construction are established depend, through the Greenberg--Wiles formula and the numerical balance between the Selmer dimension and the generator count, on three dependency chains whose proof-theoretic costs remain distinct in form and in the depth of the open questions they raise.
\begin{enumerate}[label=\textup{(\roman*)}]
\item \textit{The local deformation chain.}\;
The local tangent condition at~\(p\) is computed through the deformation theory appropriate to the ordinary, finite-flat, or crystalline problem. The comparison may use finite group schemes, an integral linear-algebraic classification~\cite{Kisin2009FiniteFlat}, or a period-ring construction. For a route through \(D_{\mathrm{cris}}\), the coefficient category and the comparison with the residual tangent condition must be specified. A uniform proof of the required comparison can be reused across patching levels, with its hypotheses verified at each application. Its internal strength remains open in the present analysis, as described in Objective~\ref{q:pAdicHodge}.

\item \textit{The class-field-theoretic chain.}\;
The Poitou--Tate exact sequence, from which the Greenberg--Wiles formula is derived, rests upon the global reciprocity law and Tate's local duality. The cohomological development of class field theory avoids~$L$-functions and proceeds through the cohomology of finite Galois groups and the Brauer group, with multiplicative and id\`ele-class coefficient groups which can be infinite. No such formalization is known. The principal uncertainty is whether the global reciprocity law -- a statement whose content is a relation among the Brauer groups of~$\Q$ and its completions -- admits an internal proof within~$\ACA$, or whether its proof requires principles (such as transfinite recursion along class group computations of unbounded length, or comprehension principles exceeding the arithmetical level) that would place the construction at the level of~$\ATR$ or above.

\item \textit{The Chebotarev chain.}\;
The selection of auxiliary primes~$Q_n$ at each patching level rests on an existence theorem for primes satisfying the prescribed Frobenius conditions. If those conditions are decidable and their satisfiability is proved uniformly, then least-witness search supplies the primes at every level. A specified numerical bound adds the quantitative requirement considered in Objective~\ref{q:Chebotarev}. This chain governs the selection of auxiliary data, and its formalization remains separate from the duality and local deformation inputs.
\end{enumerate}
\end{observation}

One may draw from this examination a refinement of the assessment offered in Observation~\ref{obs:ResidualBurden}. The residual verification burden at the interface between the homological layer and the number-theoretic inputs divides among the local deformation comparison, arithmetic duality, and the auxiliary-prime construction. For the \(\operatorname{GL}_2\) Taylor--Wiles argument, these inputs support the finite-level freeness and control data from which limit-level regularity is obtained. The analytic questions concerning Gross--Zagier and Skinner--Urban belong to their respective proof constructions and are examined in Objective~\ref{q:SpectralDecomposition}. Their relation to any full automorphic spectral theorem requires a specified dependency in the chosen proof.

Among the three chains, the one whose proof-theoretic cost is most difficult to estimate is, in the present author's assessment, the class-field-theoretic chain -- the global reciprocity law and the Poitou--Tate exact sequence that flows from it. The $p$-adic Hodge-theoretic comparison, while deep, is invoked as a single foundational theorem whose cost is absorbed into the base on which the deformation theory rests. The Chebotarev chain is analytic in its provenance, and its cost, while potentially severe, is shared with many other applications of effective density theorems across number theory.

The class-field-theoretic chain, by contrast, occupies a peculiar position. Its formulation is algebraic and cohomological, and its finite duality data are arithmetically coded, although the coefficient groups which precede them can be infinite. The obstacle to formalization lies in the construction of those coefficient groups and in the \textit{proof} of the global reciprocity law -- a proof whose internal structure has received, to the present author's knowledge, little or no attention in the reverse-mathematical literature. Whether this proof, in its cohomological form, lies within~$\ACA$ or requires the transfinite recursion of~$\ATR$ (a passage along a tower of number fields indexed by~\(\N\) would not by itself call for it) is a question whose resolution would illuminate the foundational status of class field theory as a whole, and would bear upon the~$\BSD$ programme as one of its most immediate consequences.

Two further precautions belong with the three chains just set out. The period functor~\(D_{\mathrm{cris}}(V)\) applies to a \(p\)-adic representation~\(V\), so a residual representation requires the appropriate integral or torsion theory before such a comparison may be invoked. For auxiliary-prime selection, a proof that a suitable prime exists suffices to justify an unbounded recursive search, whereas a numerical Chebotarev bound is a stronger quantitative input. The formal strength of the existence theorem and that of the quantitative bound should be examined separately.

For a fixed odd residual prime and an absolutely irreducible two-dimensional representation, the fixed-determinant tangent module is \(\operatorname{ad}^0\bar\rho\). The Greenberg--Wiles formula includes the dual Selmer term. Its disappearance requires an additional vanishing statement, supplied in the patching argument through the auxiliary-prime construction. These hypotheses are retained explicitly in the finite verification below.

\section{Class-field-theoretic coherence}
\label{subsec:ClassFieldTheoreticAudit}

This section is exploratory rather than settled. It locates, within the class-field-theoretic chain supporting the Greenberg--Wiles formula, the point at which the foundational burden accumulates. The finite verification of \S\ref{subsec:CodedPoitouTate} begins from supplied duality data of the kind set out in Definition~\ref{def:BrauerCoherencePackage}, and the internal production of those data remains open (Objective~\ref{q:BrauerCoherenceACA}).

Local invariant maps, class-formation duality, localization, and cup products provide the arithmetic background of Poitou--Tate duality~\cite{Milne2006,NeukirchSchmidtWingberg2008}. Their representation by finite data requires a precise account of the passage between finite quotients and continuous cohomology.

Several distinctions govern this passage. A finite coefficient module does not make every associated Brauer group finite. The group \(\operatorname{Br}(K)[n]\), with all places allowed, can be infinite. Restricted products permit infinitely many non-zero components in their distinguished subgroups. Finite support belongs to the relevant quotient or invariant contribution and requires its own proof.

Likewise, a finite Galois quotient through which a module action factors need not compute the continuous cohomology of the absolute Galois group. Additional refinements may be required for cocycles and coboundaries. Compatibility at those refinements forms part of the semantic adequacy obligation.

The class-field-theoretic chain of Observation~\ref{obs:ThreeDependencyChains} becomes harder to read when the Brauer exact sequence is placed at the center. One diagnosis would be a hidden transfinite induction running through class groups or through the tower of finite subextensions, and the constructions do not support it. The finite Tate--Nakayama calculations are resolution-theoretic and degree by degree. The Lubin--Tate construction of local reciprocity is also built by arithmetical recursion on coefficients and on the torsion tower. The heavier burden is the passage from these finite constructions to one coherent global duality map.

For a fixed finite Galois-cohomology datum~\(\mathscr D\), the logical form of the Brauer-coherence assertions depends upon the presentation of their coefficient modules and equality relations. Suppose that the global classes and finitely supported local families have natural-number codes, and that localization, equality of the represented classes, and the invariant sum are given by fixed total recursive procedures with their correctness supplied. Under these hypotheses, the finite-support assertion has the form
\[
  \forall\alpha\,\exists S_0\,\forall v\notin S_0\,
  \operatorname{loc}_v(\alpha)=0.
\]
The middle exactness assertion has the form
\[
  \forall a\,
  \Bigl(
    \mathsf{InvZero}(a)
    \longrightarrow
    \exists\alpha\,\forall v\,
    \operatorname{loc}_v(\alpha)=a_v
  \Bigr)
\]
where \(a\) codes a finitely supported local family and \(\mathsf{InvZero}(a)\) includes validity of that code and vanishing of its invariant sum. Each of these assertions then has a \(\Pi^0_3\) upper bound.

This calculation concerns the displayed assertions under the specified decision procedures. Equality in a cohomology presentation may instead require a refinement and a coboundary witness. If these witnesses remain existentially quantified, then they must be included when the prefix is computed. Likewise, completed coefficient names introduce set parameters, and quantification over arbitrary such names introduces set quantifiers. A complexity bound for the whole package \(\mathsf{BCoh}(\mathscr D)\) therefore requires an explicit list of its predicates and their codes. Definition~\ref{def:BrauerCoherencePackage} leaves this presentation to the chosen cohomological construction, whose internal verification remains the task of Objective~\ref{q:BrauerCoherenceACA}.

The structural pressure is carried by the compatibility requirements. The fundamental classes
\[
  u_{F/E}\in H^2(\operatorname{Gal}(F/E),C_F)
\]
must be compatible with deflation and localization. The classical construction produces~\(u_{F/E}\) and observes that the construction is canonical, whereas an internal development must supply the compatibility of the invariant maps under inflation in the form
\[
  \operatorname{inv}_{F'/E}\circ\operatorname{infl}^{F'/E}_{F/E}
  =
  \operatorname{inv}_{F/E}
\]
for every tower \(E\subseteq F\subseteq F'\) with \(F\) and \(F'\) Galois over~\(E\), where \(\operatorname{infl}^{F'/E}_{F/E}\) denotes the composite of inflation along \(\operatorname{Gal}(F'/E)\twoheadrightarrow\operatorname{Gal}(F/E)\) with the map induced by \(C_F\hookrightarrow C_{F'}\). The cup product must be compatible with inflation, deflation, restriction, and localization across finite layers. The local invariant maps, the global boundary maps from the id\`ele sequence, and the local decomposition maps must commute with one another. Schmidt's analysis of the profinite passage shows that these compatibilities are not formal consequences of finite duality alone \cite{Schmidt1999}.

\begin{remark}[Three kinds of unwritten obligation]
\label{rem:UnwrittenObligationKinds}
The obligations that accumulate in this chain are of three kinds, and the distinction is worth fixing before the Brauer sequence is examined.

The first kind arises where a theorem established for one finite Galois extension must be restated over a tower \(E\subseteq F\subseteq F'\), together with the maps relating the layers. The identity of invariant maps displayed above is of this kind, as are the corresponding identities for restriction, corestriction, cup product, and the connecting maps of the id\`ele sequence.

The second kind arises where a single object is reached by two constructions and the identity of the two must be proved. Local reciprocity furnishes the example, since one construction proceeds through the cohomological invariant and a second through the Lubin--Tate torsion tower. In informal practice the identification is carried by the shared notation, which is an efficient convention and an invisible one.

The third kind arises where an assertion holds away from finitely many places and the exceptional set must be extracted from the data. The finite-support property displayed earlier in this section is of this kind. The classical argument needs only the existence of~\(S_0\), whereas an internal development must obtain~\(S_0\) uniformly from a cocycle representing~\(\alpha\).

Each of the three arises from the same difference, namely the difference between a reader who may infer that a construction commutes with the maps surrounding it, and a derivation inside a subsystem, in which every such commutation is a proposition standing in need of proof. The three kinds recur throughout the analysis below. The burdens of the Brauer sequence are instances of the first kind and of the third, while the comparison of the two constructions of local reciprocity is an instance of the second.
\end{remark}

The Brauer exact sequence
\[
  0 \longrightarrow \operatorname{Br}(k)
  \longrightarrow \bigoplus_v \operatorname{Br}(k_v)
  \xrightarrow{\;\sum_v \operatorname{inv}_v\;}
  \Q/\Z
  \longrightarrow 0
\]
is therefore the sharp pressure point. Its proof uses local invariant maps, the comparison of global and local degree-two cohomology through the id\`ele sequence, finite support for global Brauer classes, and the global existence theorem for local Brauer data with vanishing invariant sum. Each ingredient is arithmetically coded in the present sense. The internal proof that the ingredients cohere is the unresolved task set out in Observation~\ref{obs:ClassFieldTheoreticBurden} and Remark~\ref{rem:ClassFieldAuditSharpPoint}.

\parahead{The five verification burdens within the Brauer sequence} Five distinct burdens lie inside the sequence just displayed. First, the local invariant maps \(\operatorname{inv}_v\colon\operatorname{Br}(k_v)\to\Q/\Z\) must be built, and their compatibility with the local cup-product pairings must be proved. Second, the id\`ele sequence
\[
  0 \longrightarrow L^\times \longrightarrow J_L
    \longrightarrow C_L \longrightarrow 0
\]
yields, for each finite Galois extension \(L/k\), a decomposition
\[
  H^2(\operatorname{Gal}(L/k), J_L)
  \cong
  \bigoplus_v H^2(\operatorname{Gal}(L_w/k_v), L_w^\times)
\]
which must be made uniform in~\(L\) and compatible with the connecting map. Third, the finite-support statement -- that for every global Brauer class \(\alpha\) only finitely many localizations are non-zero -- must be proved uniformly in the cocycle data. Fourth, the reciprocity relation
\[
  \textstyle\sum_v \operatorname{inv}_v(\alpha_v)=0
  \;\Longrightarrow\;
  \exists \alpha \in \operatorname{Br}(k)\,
  \forall v\,\operatorname{loc}_v(\alpha)=\alpha_v
\]
must be proved -- the global existence theorem hidden inside the sequence, whose classical proof passes through cyclic algebras, norm relations, and the approximation theorem. Fifth, the summation map \(\bigoplus_v\operatorname{Br}(k_v)\to\Q/\Z\) must be shown to be the right one for the global sequence, which is again a coherence theorem rather than a finite calculation. In the classification of Remark~\ref{rem:UnwrittenObligationKinds}, the first, the second, and the fifth belong to the first kind, and the third belongs to the third kind.

The global existence assertion is the theorem of Albert, Brauer, Hasse, and Noether. The surrounding invariant, support, and compatibility statements also belong to the classical development of class field theory~\cite{Milne2006,NeukirchSchmidtWingberg2008}. Their internal treatment requires precise codes and uniform versions of the maps used here. The five burdens thus call for an examination of the classical proofs together with the further details required by the chosen presentation.

\parahead{Universal norms and the arithmetic class formation} The class-field-theoretic chain has another ingredient that does not arise from the Brauer sequence alone. In the class-formation formalism used in the proof of Poitou duality, one needs divisibility properties of the universal norms, and in the arithmetic specialization this becomes a divisibility statement for the relevant id\`ele class groups or their $p$-primary pieces \cite{Schmidt1999}. The proof leans on principal ideal arguments and on a passage through all finite subextensions. As before, the relevant family is countable and admits an arithmetical code, yet the internal proof that the divisibility persists uniformly across the tower is an additional obligation.

\parahead{Lubin--Tate theory does not reveal an \texorpdfstring{$\ATR$}{ATR} climb by convergence alone} The local reciprocity map, when one develops it through Lubin--Tate formal groups, does not appear to conceal a transfinite recursion of ordinal type. The formal group law is built degree by degree. The coefficients are fixed by an arithmetical recursion on total degree, and the torsion tower
\[
  k \subseteq k_{\pi,1} \subseteq k_{\pi,2} \subseteq \cdots
\]
is indexed by~$\N$~\cite{LubinTate1965}. The non-archimedean convergence of the power series is controlled by the valuation and by the recursive form of the coefficients. As far as one can trace, the convergence itself does not force one beyond~$\ACA$ and does not display the transfinite ascents native to~$\ATR$.

The remaining obligations concern the comparison. One must prove that the torsion fields have the correct Galois groups, that the norm maps on the tower correspond to the local reciprocity map, and that this explicit construction matches the cohomological local invariant map used in the Brauer sequence. The two routes yield maps
\[
  \theta^{\mathrm{coh}}_v,\ \theta^{\mathrm{LT}}_v
  \colon
  k_v^\times \longrightarrow \operatorname{Gal}(k_v^{\mathrm{ab}}/k_v)
\]
whose equality is a theorem of the second kind in the sense of Remark~\ref{rem:UnwrittenObligationKinds}. That comparison theorem is a foundational burden of a distinct nature. It is not an ordinal climb through the coefficients of the formal group law.

\parahead{The infinite family of primes does not by itself force \texorpdfstring{$\PiCA$}{Pi11} comprehension} A further question concerns the compatibility of the local-to-global maps across the infinite set of places. The index set is infinite, and the cohomological objects that enter the Poitou--Tate sequence are restricted products, such as
\[
  \prod_v' H^1(k_v,M)
  =
  \left\{
    (x_v)_v :
    x_v \in H^1_{\mathrm{ur}}(k_v,M)
    \text{ for all but finitely many } v
  \right\}
\]
and direct sums in higher degree. The restriction is to the unramified subgroups, and it does not by itself make the components vanish outside a finite set. As noted at the opening of this section, the finiteness of the support is a property of the quotient or the invariant under consideration, and it has to be established there from the coded data. The descriptive complexity nonetheless remains countable, since the quantification runs over finite exceptional sets, finite Galois layers, and coded families of local data.

Four obligations remain. One must prove that the exceptional set of ramified places is finite and arithmetically recoverable from the global code. One must prove that the localization maps land in the unramified subgroups for all but finitely many~$v$. One must prove that the local invariant maps vanish there. One must finally prove that all comparison diagrams commute simultaneously across all finite Galois layers and all places. This is a large assembly problem. Its cost is not settled by the countability of the indexing, since a family of local components may still require a set code, and the strength of a proof is not fixed by the quantifier prefix of its conclusion. An upper bound calls for an internal proof, and a lower bound for a reversal at a specified interface.

If a rise above~$\ACA$ is eventually found here, then the more plausible candidate would be~$\ATR$, and even that judgment remains provisional. One would need evidence that the only available internal proof organizes the compatibilities by a recursion on an unbounded well-order of finite approximants. Two organizations of the proof might be examined for such a recursion, although a passage along a tower indexed by~\(\N\) does not by itself call for recursion along arbitrary coded well-orderings. The compatibilities may be established layer by layer along the tower of finite Galois subextensions of a maximal extension unramified outside~\(S\), each layer's fundamental class being obtained from those below it. The universal norms and the inverse limits of class formations along that tower may likewise be formed stagewise. Whether either organization is unavoidable is the question left open. The classical proofs do not isolate such a well-order.

\begin{observation}[The Brauer sequence as the hidden pressure point]
\label{obs:ClassFieldTheoreticBurden}
A more skeptical reading of the class-field-theoretic chain leads to the following assessment:
\begin{enumerate}[label=\textup{(\roman*)}]
\item
For finite cyclic groups, Tate cohomology is two-periodic. The Tate--Nakayama comparison for a general finite Galois group uses its class-formation hypotheses and the corresponding resolution argument. These constructions display no transfinite dependency merely through their degree indexing. Their internal proofs and their compatibility across extensions remain separate obligations.

\item
The Lubin--Tate construction of local reciprocity does not appear to require $\ATR$ at the level of convergence or of coefficient recursion. The added burden lies in the comparison with the cohomological local invariant map.

\item
The compatibility of local-to-global mappings across all primes does not, by itself, force the analysis into $\PiCA$. The prime set is countable and the relevant objects are restricted products. Finite support of the contributing components does not come without argument, and it must be proved for the quotient or invariant in question.

\item
The sharp pressure point is the Brauer sequence together with the passage from finite Tate--Nakayama duality to the profinite limit. The hidden burden is the uniform verification that cup product, deflation, localization, local invariants, and the boundary maps for id\`ele sequences all commute across the tower of finite Galois extensions. This burden is structural rather than ordinal. It adds a substantial new layer to Observation~\ref{obs:EncodingVerificationGap} and to Observation~\ref{obs:ResidualBurden}.

\item
The five burdens carried by the Brauer sequence include classical existence, support, and compatibility theorems. Their uniform expression in the chosen codes must be fixed before their internal strength can be examined.
\end{enumerate}
On the evidence now visible, this chain furnishes a \textit{verification} burden. No lower bound above~$\ACA$ is established for it. The finite verification of \S\ref{subsec:CodedPoitouTate} begins from adequate cohomology models and supplied duality data, and the construction of those inputs remains open.

The family of compatibility assertions to be required is not itself fixed by the base theory, so any calibration of this chain is relative to a chosen family, and two developments fixing different families may fall in different subsystems without either being incorrect. The chain therefore resists the treatment given to the algebraic interfaces of Chapter~\ref{sec:LowerBounds}, where the statements were fixed in advance and only their cost stood in question. Objective~\ref{q:BrauerCoherenceACA} asks for the statements to be fixed as much as for a proof of them.
\end{observation}

\begin{remark}[The sharp open point]
\label{rem:ClassFieldAuditSharpPoint}
The sharpest internal point may be stated as follows. One would prove within~\(\ACA\), uniformly in a finite Galois extension \(L/k\), that the Brauer sequence and the class-formation fundamental classes are compatible with deflation, localization, and cup product in the form required for the Poitou--Tate passage to the profinite limit.

Equivalently, one would formalize within~\(\ACA\) the coherence of the following three families of data:
\begin{enumerate}[label=\textup{(\alph*)}]
\item the fundamental classes
\[
  u_{L/k}\in H^2(\operatorname{Gal}(L/k),C_L).
\]
\item the comparison maps between global and local degree-two
cohomology.
\item the exactness of
\[
  0 \longrightarrow \operatorname{Br}(k)
  \longrightarrow \bigoplus_v \operatorname{Br}(k_v)
  \longrightarrow \Q/\Z
  \longrightarrow 0.
\]
\end{enumerate}
A formal development must identify the precise transition maps on its class-formation terms and prove their compatibility with the local invariants and the cup products. The coefficient modules, the norm maps, and the normalization factors must be included in each identity. The difficulty lies less in coding the finite groups than in proving that all comparison maps agree.

The production of finite global cohomology models, their comparison with continuous cohomology, and the derivation of global duality from the class-formation data remain separate internal proof obligations.
\end{remark}

\section{Finite verification at the Poitou--Tate interface}
\label{subsec:CodedPoitouTate}

The finite verification is stated for modules over a finite field \(k\) of odd characteristic \(p\). This restriction keeps the archimedean conventions explicit. The treatment of \(2\)-primary modules requires the corresponding modified cohomology throughout, coding the action of complex conjugation at each real place and carrying the groups \(\widehat H^i(\R,M)\) in the exactness tables, since these no longer vanish.

\begin{definition}[Finite Galois-cohomology datum]
\label{def:FiniteGaloisCohomologyDatum}
A datum \(\mathscr D=(K,S,M)\) consists of a number field \(K\), a finite set \(S\) containing the archimedean places and the places above \(p\), and a finite-dimensional \(k\)-representation \(M\) unramified outside \(S\). Put
\[
  G=G_{K,S}
  \qquad\text{and}\qquad
  M^\ast=M^\vee(1).
\]
Finite models for cohomology, when supplied, include bases, representative cocycles, comparison maps, and their semantic adequacy hypotheses.

In the deformation-theoretic application of \S\ref{subsec:NumberTheoreticProvenance}, the module \(M\) is the trace-zero adjoint \(\operatorname{ad}^0\bar\rho\) and \(M^\ast\) is its dual twist, so that the corollary below discharges the numerical balance used there. For a finite \(k\)-vector space we write \(h^i(G,M)=\dim_k H^i(G,M)\), and likewise for the local and Selmer groups below. The canonical height of Chapter~\ref{sec:ArithmeticFormulation} is written \(\widehat h\) and does not occur in this section.
\end{definition}

\begin{definition}[Brauer-coherence and finite duality data]
\label{def:BrauerCoherencePackage}
A package of Brauer-coherence data \(\mathsf{BCoh}(\mathscr D)\) supplies the local invariant maps and the class-formation data. It also supplies the comparison identities required by the chosen cohomological construction. These identities are interpreted relative to explicitly supplied codes for their coefficient modules and transition maps.

For the finite verification theorem, an additional finite duality certificate is supplied. It contains adequate finite models for \(H^i(G,M)\), \(H^i(G,M^\ast)\), and the local groups used below, together with the maps in the Poitou--Tate sequence. For each adjacent pair of maps, it contains finite kernel and image tables certifying exactness.

The production of this finite duality certificate from \(\mathsf{BCoh}(\mathscr D)\) is a separate proof obligation. It is not included in the finite verification theorem.
\end{definition}

\begin{definition}[Coded Selmer structures]
\label{def:CodedSelmerStructures}
For each finite place \(v\in S\), let \(\mathcal L_v\subseteq H^1(K_v,M)\) be given by a generator matrix \(A_v\). Let \(B_v\) be the matrix of a supplied perfect \(k\)-linear local duality pairing. Define
\[
  \mathcal L_v^\perp
  =
  \ker(A_v^\top B_v).
\]
At an archimedean place, put \(\mathcal L_v=0\), since the positive-degree local cohomology vanishes for odd \(p\).

The global Selmer groups are the kernels of the localization maps to the corresponding local quotients.
\end{definition}

\begin{lemma}[Matrix extraction of orthogonal local conditions]
\label{lem:MatrixExtractionOrthogonalLocalConditions}
From the supplied matrices \(A_v\) and \(B_v\), \(\RCA\) computes a basis of \(\mathcal L_v^\perp\).
\end{lemma}

\begin{proof}
Gaussian elimination over the finite field \(k\) computes the kernel of \(A_v^\top B_v\). All operations are finite.
\end{proof}

\begin{certtheorem}[Finite verification of Poitou--Tate data]
\label{thm:CodedPoitouTateFromBrauerCoherence}
Let \(p>2\), as fixed at the opening of this section. Suppose that the adequate finite cohomology models and the finite duality certificate of Definition~\ref{def:BrauerCoherencePackage} are supplied. Then \(\RCA\), and hence \(\ACA\), verifies their exactness assertions.

With
\[
  P^i(M)=\bigoplus_{\substack{v\in S\\v\text{ finite}}}H^i(K_v,M)
\]
the certified sequence is
\[
\begin{aligned}
0
&\longrightarrow H^0(G,M)
\longrightarrow P^0(M)
\longrightarrow H^2(G,M^\ast)^\vee\\
&\longrightarrow H^1(G,M)
\longrightarrow P^1(M)
\longrightarrow H^1(G,M^\ast)^\vee\\
&\longrightarrow H^2(G,M)
\longrightarrow P^2(M)
\longrightarrow H^0(G,M^\ast)^\vee
\longrightarrow 0.
\end{aligned}
\]
Here the omitted archimedean terms are modified Tate cohomology terms, which vanish for odd \(p\), the Galois group of \(\C\) over \(\R\) having order prime to~\(p\), so that \(\widehat H^i(\R,M)=0\) in every degree. An archimedean place still contributes to the Euler-characteristic identity of Corollary~\ref{cor:WilesGreenbergFormulaACA}. There \(\mathcal L_v=0\), the invariants \(h^0(K_v,M)\) are ordinary rather than modified, and the contribution of such a place is \(-h^0(K_v,M)\).

For supplied local conditions and compatible local pairing matrices, the finite verification also certifies the exactness of the associated local-condition sequence
\[
\begin{aligned}
0
&\longrightarrow H^1_{\mathcal L}(G,M)
\longrightarrow H^1(G,M)
\longrightarrow
\bigoplus_{\substack{v\in S\\v\text{ finite}}}
H^1(K_v,M)/\mathcal L_v\\
&\longrightarrow H^1_{\mathcal L^\perp}(G,M^\ast)^\vee
\longrightarrow H^2(G,M)
\longrightarrow P^2(M)
\longrightarrow H^0(G,M^\ast)^\vee
\longrightarrow 0.
\end{aligned}
\]
The map \(H^1_{\mathcal L}(G,M)\to H^1(G,M)\) is the inclusion of the Selmer group, and the map out of \(H^1(G,M)\) is induced by localization followed by the quotient by the local conditions.
\end{certtheorem}

\begin{proof}
Every term is a finite vector space with a supplied basis. Matrix multiplication verifies that consecutive maps compose to zero. Gaussian elimination computes each kernel and image, and comparison with the supplied tables verifies equality.

For the local-condition sequence, write
\[
  W=P^1(M)
  \qquad
  U=H^1(G,M^\ast)^\vee
  \qquad
  L=\bigoplus_{\substack{v\in S\\v\text{ finite}}}\mathcal L_v
\]
and let \(g\colon W\to U\) be the supplied Poitou--Tate map. Compatibility with the local pairings means that, for \(\ell\in L\) and \(z\in H^1(G,M^\ast)\),
\[
  g(\ell)(z)=\sum_{\substack{v\in S\\v\text{ finite}}}
  \langle\ell_v,\operatorname{loc}_v z\rangle_v.
\]
Consequently the annihilator of \(g(L)\) in \(H^1(G,M^\ast)\) is \(H^1_{\mathcal L^\perp}(G,M^\ast)\), and finite-dimensional duality gives
\[
  U/g(L)\cong H^1_{\mathcal L^\perp}(G,M^\ast)^\vee.
\]

Replace the consecutive terms \(W\) and \(U\) by \(W/L\) and \(U/g(L)\). Exactness of the original sequence gives exactness at both quotient terms, and the next map descends because it vanishes on \(g(L)\). Its image in \(H^2(G,M)\) is unchanged. The kernel of \(H^1(G,M)\to W/L\) is the Selmer group by definition. These observations give the displayed local-condition sequence, with all identities checked by finite linear algebra.

The verifications concern the supplied finite models. Their identification with continuous Galois cohomology remains among the hypotheses.
\end{proof}

\begin{certcorollary}[Greenberg--Wiles verification with Euler data]
\label{cor:WilesGreenbergFormulaACA}
Assume the finite duality data of Theorem~\ref{thm:CodedPoitouTateFromBrauerCoherence}. Suppose also that the supplied global and local Euler-characteristic certificates verify
\[
\begin{aligned}
&h^1(G,M)-h^2(G,M)
-\sum_{\substack{v\in S\\v\text{ finite}}}h^1(K_v,M)
+\sum_{\substack{v\in S\\v\text{ finite}}}h^2(K_v,M)\\
&\qquad =
h^0(G,M)-\sum_{v\in S}h^0(K_v,M).
\end{aligned}
\]
In the sum on the right, \(H^0(K_v,M)\) means ordinary invariants, including at archi\-medean places.

Then \(\RCA\) verifies
\[
\begin{aligned}
&h^1_{\mathcal L}(G,M)-h^1_{\mathcal L^\perp}(G,M^\ast)\\
&\qquad =
h^0(G,M)-h^0(G,M^\ast)
+\sum_{v\in S}
\bigl(\dim_k\mathcal L_v-h^0(K_v,M)\bigr).
\end{aligned}
\]
If \(M=\operatorname{ad}^0\bar\rho\), with \(\bar\rho\) absolutely irreducible and \(p\) odd, then \(H^0(G,M)=0\). If the auxiliary-prime construction also gives \(H^1_{\mathcal L^\perp}(G,M^\ast)=0\), then the displayed equality specializes accordingly.
\end{certcorollary}

\begin{proof}
The local-condition sequence certified in Theorem~\ref{thm:CodedPoitouTateFromBrauerCoherence} is exact with seven terms, so its alternating sum of dimensions vanishes. Writing
\[
  Q=\bigoplus_{\substack{v\in S\\v\text{ finite}}}
  H^1(K_v,M)/\mathcal L_v
\]
for its third term, and reading the terms in the displayed order, this gives
\[
\begin{aligned}
h^1_{\mathcal L}(G,M)-h^1_{\mathcal L^\perp}(G,M^\ast)
={}&h^1(G,M)-h^2(G,M)-\dim_k Q\\
&+\dim_k P^2(M)-h^0(G,M^\ast).
\end{aligned}
\]
Substitute the dimensions of the local quotients and then the supplied Euler identity.

For the adjoint specialization, absolute irreducibility implies that invariant endomorphisms are scalars. A scalar endomorphism has trace \(2a\), which vanishes only for \(a=0\) because \(p\) is odd.
\end{proof}

\begin{remark}[Scope of the finite duality verification]
\label{rem:CodedPoitouTateScope}
The Euler-characteristic formula is an additional arithmetic input. The unrestricted Poitou--Tate sequence alone does not supply the displayed Euler identity by a dimension count for one module.

The results above verify finite duality and Euler data once adequate models have been supplied. They leave open the internal construction of those models and the derivation of the finite duality certificate from Brauer-coherence.
\end{remark}

\begin{objective}[Construction of the arithmetic duality interface]
\label{q:BrauerCoherenceACA}
One seeks to construct, within \(\ACA\), adequate finite cohomology models, the Brauer-coherence data, the finite Poitou--Tate certificate, and the global and local Euler-characteristic certificates for the deformation problems under consideration. The construction must prove the compatibility of the resulting finite maps with continuous cohomology.
\end{objective}

\section{Propagation through a chosen proof}
\label{subsec:PropagationLowerBound}

\begin{corollary}[Conditional lower bounds for retained interfaces]
\label{cor:UniformLowerBound}
Let \(T\) extend \(\RCA\), and suppose that a formalization of a modularity-dependent argument retains the following general interfaces among its proved results. The conclusions concern those retained interfaces. They do not assert that the modularity theorem, or any of its arithmetic consequences, implies the displayed subsystem.
\begin{enumerate}[label=\textup{(\roman*)}]
\item If \(T\) proves unrestricted sequential monomial stabilization uniformly in the variable count, then \(T\) proves \(\mathrm{WO}(\omega^\omega)\).

\item If \(T\) proves the general extension theorem for valuations on countable fields, then \(T\) proves \(\WKL\).

\item If \(T\) proves unrestricted finite-type diagonal selection, then \(T\) proves \(\ACA\).

\item If \(T\) uniformly produces permanent image-stabilization maps for arbitrary inverse systems of finite groups, then \(T\) proves \(\ACA\).
\end{enumerate}
Their restrictions to the arithmetic families require separate reductions.
\end{corollary}

\begin{proof}
Apply Corollary~\ref{cor:UniformMonomialLowerBound}, Proposition~\ref{prop:ValuationWKL}, Theorem~\ref{thm:FiniteTypeDiagonalACA}, and Theorem~\ref{thm:UniformFiniteMLACA}, respectively.
\end{proof}

\begin{remark}[The fixed-curve distinction]
\label{rem:FixedCurveLowerBound}
For each fixed standard \(m\), \(\RCA\) proves \(\mathrm{WO}(\omega^m)\)~\cite{Simpson1988HBT}. The monomial reversal therefore distinguishes the uniform variable-count principle from its individual standard instances. For a fixed curve and a fixed residual prime, the patching ring has a fixed number of variables, so the monomial principle used at that dimension is among those instances and carries no cost. The uniform principle is reached by a library theorem covering all curves at once, with the variable count unbounded, or by an argument whose monomial input is not indexed by that count, as in the Rees construction of \S\ref{subsec:HomologicalDepthPatching}.

The profinite selection principles have a different source of uniformity. Their reversals use arbitrary sequences or inverse systems, even though the finite alphabet or coefficient field is fixed. Fixing the elliptic curve does not establish that all those inputs occur in its patching construction.
\end{remark}

\begin{remark}[Arithmetical conclusions and set-existence reversals]
\label{rem:ArithmeticLowerBoundBarrier}
Let \(\theta\) be a true arithmetical sentence, with no set parameters. The structure whose first-order part is the standard natural numbers and whose sets are the recursive subsets of \(\N\) satisfies \(\RCA+\theta\). It satisfies neither \(\WKL\) nor \(\ACA\). Thus a true arithmetical sentence alone cannot yield either of those set-existence principles over \(\RCA\).

This observation applies to uniform arithmetical sentences as well as to fixed-curve sentences. Their proof strength may still be studied through induction, conservation, and unprovability. A reversal to a set-existence subsystem concerns a stronger formulation or an explicitly retained interface.

Moreover, every arithmetical consequence of \(\ACA\) is a consequence of \(\PA\). The conservation applies equally to a uniform \(\BSD\) sentence once all its parameters and witnesses have been represented arithmetically.
\end{remark}

\begin{remark}[The mathematical sources of the bounds]
\label{rem:LowerBoundNature}
The chapter establishes a coefficient-independent monomial calibration and two exact calibrations for unrestricted profinite selection. The valuation theorem remains a benchmark for a general countable-field library.

The arithmetic construction of the deformation and cohomology data, the restricted selection procedures, and the analytic inputs remain uncalibrated. Their costs cannot be obtained by adding ordinal labels assigned to individual algebraic steps.
\end{remark}

\chapter{A Research Programme for the Uncalibrated Inputs}\label{sec:OpenQuestions}

The analysis of the preceding sections leaves open a number of objectives whose attainment remains essential for a final valuation of the proof-theoretic depth of the~$\BSD$ programme. Taken together, they trace the logical borders of the present work and mark where further formal investigation is required. They are partitioned below into three collections, ordered by the nature of the conceptual resistance they offer.

\section{Objectives with partial reverse-mathematical precedent}
\label{subsec:OQPartialPrecedent}

The first objective concerns a mathematical domain -- spectral theory on separable Hilbert spaces -- for which the reverse-mathematical literature offers partial results. The difficulty resides in the passage from the known results to the specific context of the~$\BSD$ programme.

\begin{objective}[Spectral decomposition on adelic quotients]
\label{q:SpectralDecomposition}
One seeks to determine the strength of the spectral and analytic inputs retained in chosen proofs of the Gross--Zagier formula and the Skinner--Urban main conjecture. The bounded-operator results discussed in Remark~\ref{rem:SpectralTheoryAutomorphicForms} provide a point of comparison~\cite{Brown1987,AvigadSimic2006}. Each application calls for an inventory of the operators, continuation theorems, and growth estimates through which its arithmetic conclusion is obtained.

For an automorphic spectral decomposition, the Laplacian is unbounded and requires a specified domain and a self-adjoint realization. The Eisenstein contribution brings continuation and growth estimates on non-compact quotients. The finite-place Hecke operators defined by compactly supported convolution satisfy \(\|R(f)v\|\leq\|f\|_1\|v\|\). Continuous spectrum also occurs for bounded self-adjoint operators, as multiplication by the coordinate on \(L^2([0,1])\) illustrates. The open comparison with bounded-operator formalizations therefore concerns the domains, realizations, and analytic estimates of the particular operators used.

In the Eisenstein constructions of Skinner and Urban~\cite[\S\S 9 and 11]{SkinnerUrban2014}, the inducing complex parameter is a single variable \(z\). Variation in the automorphic data and in the \(p\)-adic families carries further requirements whose relation to complex continuation must be specified. An application of several-complex-variable extension theory would require a separately identified analytic input. For the displayed Eisenstein constructions, one would first formalize the continuation and the local and global integral identities actually invoked.

Arthur's truncation~\cite{Arthur1980} offers a possible route for examining integrals on non-compact quotients. A formal treatment would specify the truncation operator, prove the required integrability statements, and control the change in the integrals as the truncation parameter varies. If the relevant truncated calculations and their error bounds are available in~\(\ACA\), then their consequences may be developed there. The recovery of an untruncated identity requires its own convergence theorem. An exhaustion indexed by natural numbers supplies no transfinite-recursion bound by its indexing alone.

A measure-theoretic layer precedes these questions. One must specify Haar measures, quotient measures, their normalizations, and the integration procedures used in the chosen proof. For these adelic groups, compact open subgroups at the finite places and coordinate descriptions at the archimedean places provide different local data. Integrals over a non-compact quotient require an exhaustion by suitable measurable subsets and estimates on the remaining integrals. The internal strength of this measure-theoretic construction, together with the spectral and continuation statements built upon it, remains to be determined.
\end{objective}

\section{Objectives concerning the formalization of specific inputs}
\label{subsec:OQFormalization}

The objectives outlined here concern whether specific mathematical constructions that enter the~$\BSD$ chain -- \'etale cohomology, the Taylor--Wiles patching method, $p$-adic Hodge theory, and the effective Chebotarev theorem -- admit development within specified subsystems of second-order arithmetic.

\begin{objective}[\'Etale cohomology within second-order arithmetic]
\label{q:EtaleCohomologySOA}
One would like to compute the cohomological operations that enter the Kato Euler system and the Bloch--Kato exponential -- including the \'etale cohomology groups and, at primes dividing~\(p\), the flat cohomology of finite group schemes -- within a subsystem of second-order arithmetic. The \v{C}ech comparison discussed in \S\ref{subsec:PowerSetBarrier} provides one route for appropriate geometric torsion coefficients. A formalization must produce the covering and refinement data and verify their compatibility with the required arithmetic operations. Hypercovers, direct descent arguments, and explicit resolutions offer further routes whose internal strength remains to be determined.

A further difficulty, developed in Observation~\ref{obs:DerivedCategoryStrata}, concerns the effective presentation of derived morphisms. Finite-dimensional cohomology groups alone provide no procedure for computing the relevant \(\operatorname{Hom}\)-spaces in \(\mathcal D^b(\operatorname{Mod}_{\Z_\ell}(G_K))\). A treatment through roofs must specify quasi-isomorphisms and equivalence under refinements. A treatment through resolutions must supply suitable resolutions and prove that they compute the required maps. For continuous Galois modules these constructions depend upon the coefficient category, the action, and the topology. Their comparison with an \'etale-sheaf construction brings further descent data. The production of these presentations and their internal verification remain distinct tasks in the sense of Definition~\ref{def:EncodingStrata}.

The same caution applies to a possible replacement of derived categories by stable \(\infty\)-categories. As noted in Remark~\ref{rem:InfinityCategoricalCoherence}, simplicial-set presentations introduce higher homotopies in every dimension. Such a presentation may make the coherence visible, but the reverse-mathematical burden then becomes the uniform verification of this entire tower of simplicial compatibility data.
\end{objective}

\begin{objective}[The Taylor--Wiles argument]
\label{q:TaylorWiles}
One would verify the interface hypotheses in Proposition~\ref{prop:ConditionalPatchingReduction} within~$\ACA$ or a neighboring subsystem for the actual Taylor--Wiles patching systems. The proposition gives a conditional algebraic reduction from those hypotheses to patched freeness. It therefore separates the homological algebra from the number-theoretic input.

The open problem is sharper than the general matter of whether Hilbert--Samuel multiplicities, the Auslander--Buchsbaum formula, and regular sequences can be coded. The requirement is an internal proof, in the same subsystem, of the finite-level freeness and control statements, the fiber comparison, the Mittag--Leffler quotient comparisons, and the passage to regularity on the completed module, furnished by the published Galois-cohomological argument. This is precisely the interface burden isolated in Observation~\ref{obs:ResidualBurden}.

Section~\ref{subsec:CodedPoitouTate} isolates the class-field-theoretic part of this burden. Corollary~\ref{cor:WilesGreenbergFormulaACA} derives the Greenberg--Wiles formula from adequate finite cohomology models, a finite duality certificate, and supplied global and local Euler-characteristic certificates. The production of those certificates from the arithmetic data, together with the Brauer-coherence comparisons on which it rests, remains the task of Objective~\ref{q:BrauerCoherenceACA}, while the local condition at \(p\) remains tied to Objective~\ref{q:pAdicHodge}.
\end{objective}

\begin{objective}[$p$-adic Hodge theory]
\label{q:pAdicHodge}
One would develop the comparison theorems of $p$-adic Hodge theory (see Fontaine~\cite{Fontaine1994Periodes}) within the coded Polish-space formalism of second-order arithmetic. The field~$\C_p$ admits a standard coding within~$\ACA$ as a complete separable metric space (see \S\ref{subsec:CalibrationKato}), and the formation of the topological space is not the source of difficulty.

A distinction should be drawn between the algebraic and the topological layers of Fontaine's construction. The ring of $p$-typical Witt vectors~$W(R)$ over a perfect ring of characteristic~$p$ is defined by universal polynomials whose addition and multiplication laws are primitive recursive in the components. This algebraic layer presents no obstacle to formalization within~$\ACA$. The proof-theoretic cost is concentrated in the subsequent topological and structural layers -- the passage to the period rings~$B_{\mathrm{dR}}$,~$B_{\mathrm{cris}}$, and~$B_{\mathrm{st}}$ through inverse limits indexed by the Frobenius, $p$-adic completions, and the formation of filtered $\varphi$-modules. The comparison theorems themselves -- asserting that the \'etale and de Rham cohomology of a variety over a $p$-adic field become isomorphic after extension of scalars to the appropriate period ring -- require proving that certain natural maps are bijective, and it is in these proofs of bijectivity that the foundational cost is highest.

The basic Polish-space framework discussed in \S\ref{subsec:SeparableFunctionSpaces}, together with the compactness boundary established in Proposition~\ref{prop:CompactnessBoundary}, accommodates Cauchy sequences, continuous maps, and the formation of completions. Whether it extends to the specific topological operations that Fontaine's construction demands of~\(\C_p\) is less clear. The inverse limits indexed by the Frobenius through which~\(A_{\mathrm{inf}}\) is assembled, the interaction of the valuation topology with the Galois action on~\(\overline{\Q}_p\), and the passage from the algebraic extension to its completion bring metric and algebraic structure together in ways that the basic Polish-space theory does not naturally accommodate.

One may conjecture that no jump to~$\ATR$ arises from the topological operations alone, and that the dominant proof-theoretic cost resides in the algebraic-structural theorems -- the regularity of the filtration, the crystalline comparison, the classification of admissible representations -- yet this conjecture rests on analogy with the general theory rather than on a direct examination of Fontaine's construction within second-order arithmetic.
\end{objective}

\begin{objective}[The effective Chebotarev theorem]
\label{q:Chebotarev}
One would prove the effective Chebotarev density theorem -- or a substitute of sufficient strength for the Euler system descent -- within a subsystem of second-order arithmetic. The Lagarias--Odlyzko bounds~\cite{LagariasOdlyzko1977} provide an explicit ceiling on the smallest qualifying prime in terms of the discriminant and degree of the splitting field, and it is the proof of these bounds that must be formalized.

As a black-box interface, the effective Chebotarev theorem has finite input and finite output. The input is a finite Galois extension \(L/K\) and a conjugacy class~\(C\) in \(\operatorname{Gal}(L/K)\). A computable bound \(b\) is fixed in advance from the discriminant and degree of \(L/K\), together with the hypotheses of the chosen estimate, and the output is a prime~\(\mathfrak p\) of~\(K\) with
\[
  \mathfrak p \text{ is unramified in } L,
  \qquad
  \operatorname{Frob}_{\mathfrak p}=C,
  \qquad
  N\mathfrak p\leq b(L/K).
\]
The bound must be fixed before the prime is quantified, since a bound chosen after the prime may be taken to be its own norm and then asserts nothing beyond existence. For a proposed prime~\(\mathfrak p\), all three conditions are finite checks once \(L/K\) is coded. The burden is the uniform proof that the search below \(b\) succeeds. That proof is the analytic part of the theorem.

The analytic core of these bounds involves the unconditional zero-free region for Hecke $L$-functions (through the theory of Hadamard products and the Phragm\'en--Lindel\"of principle applied to entire maps of prescribed order) and density estimates for the zeros of $L$-functions in the critical strip. Each of these ingredients invokes complex analysis at a level extending well beyond the pointwise computation of central derivatives treated in Proposition~\ref{prop:ComputabilityLValues} and Remark~\ref{rem:ExactSubsystemAnalytic}. No lower bound is asserted here. The point is that this analytic apparatus has not been calibrated, and it may lie above~$\ACA$.

A second question is worth separating from the first. The bounds obtained under the generalized Riemann hypothesis rest on a lighter analytic apparatus than the unconditional ones, the zero-free region being assumed rather than established. Taking that hypothesis as an added arithmetical assumption, one may ask whether the conditional bound admits a formalization in a weaker subsystem than the unconditional one. The two calibrations are distinct questions, and neither is settled here.
\end{objective}

\section{Structural and global objectives}
\label{subsec:OQStructural}

\begin{objective}[Compatibility of the component formalizations]
\label{q:ComponentToSystem}
One seeks compatible formalizations of the modular form, its Galois representation, the Selmer structures, and the analytic invariants used in the \(\BSD\) statement. The output of each component must satisfy the hypotheses of the next component within the same subsystem.

For finitely many theorems proved in one theory, their logical composition remains in that theory once the connecting identifications have been proved. The open work concerns these identifications and any uniform families required by the construction.
\end{objective}

\begin{objective}[Explicit choice-free arithmetic constructions]
\label{q:AxiomOfChoice}
One seeks explicit replacements for the choices used in the arithmetic proof architecture, including local embeddings, resolution data, and compatible selections.

For parameter-free arithmetical conclusions, passage to the constructible universe gives the metamathematical conservation of \(\ZFC\) over \(\ZF\). This conservation does not provide the arithmetic algorithms or subsystem formalizations sought here. Those constructions require separate proofs with their domains and output codes specified.
\end{objective}

\begin{objective}[Restricted-interface and statement-level lower bounds]
\label{q:LowerBounds}
One seeks reversals for the actual arithmetic families occurring in modularity and the principal \(\BSD\) inputs. The coefficient-independent monomial reversal provides one starting point. The finite-type and image-stabilization reversals provide two others. In each case, the remaining task is to represent the reversal inputs within the arithmetic family or to identify a weaker restricted principle.

For arithmetical \(\BSD\) formulations, proof strength may be studied through induction, conservation, and unprovability. As explained in Remark~\ref{rem:ArithmeticLowerBoundBarrier}, a true arithmetical sentence alone cannot yield \(\WKL\) or \(\ACA\) over \(\RCA\). This applies to uniform arithmetical formulations as well as to fixed-curve statements.

The analytic and cohomological inputs require their own formal statements before stronger lower bounds can be investigated. No such bound follows from the length of the algebraic deductions or from the number of levels in an ordinary sequential construction.
\end{objective}

\begin{objective}[A constructive calibration of the conjecture]
\label{q:ConstructiveCalibration}
One would determine the standing of the fixed-curve formulations over an intuitionistic base theory, and the non-classical principles which the classical prefixes consume.

The analytic side is favorable. Under the modularity convention the central derivatives are computable reals, obtained in \(\RCA\) from a convergent integral, so the objects compared by the rank equality denote. The work concerns the comparison rather than the terms. One would ask whether the passage from the refutation of universal vanishing to an index of non-vanishing requires Markov's principle, how the vanishing of the earlier derivatives is to be established, and whether an effective non-vanishing bound is available for any infinite family of curves. The favorable reading rests on a supplied modular datum rather than on the modularity theorem, whose proof is classical, so a further question asks for a procedure returning such a datum from the Weierstrass data.

The algebraic side asks for a procedure. A constructive rank equality would return the common rank from the Weierstrass data, with the descent terminating under a supplied hypothesis. Its arithmetic content is the effectivity discussed in Remark~\ref{rem:UniformFullBSDSharpness}.

The leading-term identity asks for a proof of agreement at every precision. The fast Cauchy names fix the rates of approximation, and one would seek a constructive derivation of the universal rational inequalities which express the identity.

The asymptotic form of \S\ref{subsec:ConstructiveReadings} asks for a precise coding and a comparison. One would fix a presentation of the constant and of the numerical quantifiers in \eqref{eq:HistoricalEulerAsymptotic}, establish whether the two forms are distinct as arithmetical statements, and determine what the historical relation asserts once the hypothesis about the zeros of \(L(E,s)\) is isolated.
\end{objective}

\chapter{Concluding Reflections}\label{sec:Conclusion}

The objects of modern arithmetic geometry may often be encoded as countable or finitely generated data. The difficulty is that the proofs bind these data by functorial relations, comparison maps, local-global compatibilities, and limit procedures. The objectives of the research programme in Chapter~\ref{sec:OpenQuestions} mark the points where the present analysis reaches its limits. A final determination of the proof-theoretic strength of the known approaches to~\(\BSD\) will require a proof that those encodings agree when the ingredients are joined.

The fixed-curve forms of the conjecture are arithmetical sentences of modest quantifier complexity, under the coding and adequacy conventions of Theorem~\ref{thm:FixedCurveBSDNormalForms}, and an unconditional proof of such a sentence within~\(\ACA\) would descend, through its arithmetical conservation over Peano arithmetic, to a proof in Peano arithmetic. The published strategies, on the other hand, admit an ambient formulation within~\(\ZFC\), and the lower bounds of Chapter~\ref{sec:LowerBounds} identify obstacles to reducing certain general proof interfaces to weaker systems. Between the syntactic complexity of the statement and the foundational background of the proof lies the gap that future formalizations must bridge.

\section{Principal technical contributions}
\label{subsec:TechnicalContributions}

Apart from the diagnostic material, the paper has offered four substantive technical contributions:

\begin{enumerate}[label=\textup{(\roman*)}]
\item \textit{Arithmetic-complexity normal forms for fixed-curve \(\BSD\).}
Under its coding and semantic adequacy conventions, Theorem~\ref{thm:FixedCurveBSDNormalForms} establishes that the rank equality has a \(\Pi^0_2\) formulation, that the finiteness \(\#\Sha < \infty\) admits an upper bound of~\(\Sigma^0_3\), that the witnessed leading-term identity is \(\Pi^0_1\), that the witnessed full fixed-curve conjecture is at most \(\Sigma^0_3\), and that the uniform full conjecture is at most \(\Pi^0_4\). Production of the required data and proofs of their semantic adequacy remain separate obligations.

\item \textit{The Iwasawa structure theorem relative to an effective local algebra package.}
Theorem~\ref{thm:IwasawaStructureACA}, together with Definition~\ref{def:EffectiveIwasawaLocalAlgebraPackage}, Lemma~\ref{lem:IwasawaDVRSmithACA}, Lemma~\ref{lem:IwasawaEffectiveCoherentAlgebraACA}, Lemma~\ref{lem:IwasawaFiniteSupportFromLocalVanishingACA}, and Lemma~\ref{lem:IwasawaLocalDataDeterminePseudoACA}, verifies the structure theorem for finitely generated torsion \(\Lambda\)-modules up to pseudo-isomorphism inside~\(\ACA\), relative to the package \(\mathsf{IwAlg}(\Lambda)\) and a witnessed torsion presentation. The local-global pseudo-isomorphism transcript is then verified internally. Corollary~\ref{cor:IwasawaCharacteristicIdealACA} extracts the characteristic ideal and the \(\mu\)--\(\lambda\) invariants under the same hypotheses. The internal production of the package remains a separate obligation.

\item \textit{Verification of coded Poitou--Tate data and a conditional patching reduction.}
Theorem~\ref{thm:CodedPoitouTateFromBrauerCoherence} verifies supplied finite Poitou--Tate data once adequate cohomology models have been provided. The conditional Greenberg--Wiles formula (Corollary~\ref{cor:WilesGreenbergFormulaACA}) additionally uses supplied global and local Euler-characteristic certificates. Construction of these arithmetic inputs from the Brauer-coherence package (Definition~\ref{def:BrauerCoherencePackage}) remains open. Proposition~\ref{prop:ConditionalPatchingReduction} verifies the algebraic passage to patched freeness from the listed local algebra and patching-interface hypotheses. It does not produce those hypotheses from the arithmetic construction.

\item \textit{Lower bounds for general proof interfaces.}
The lower bounds of Chapter~\ref{sec:LowerBounds} concern explicitly stated general interfaces. Uniform sequential monomial stabilization yields \(\mathrm{WO}(\omega^\omega)\), even over a fixed finite coefficient field. Extension of valuations along countable field embeddings yields \(\WKL\), while unrestricted finite-type diagonal selection and uniform production of image-stabilization witnesses for finite inverse systems each have strength~\(\ACA\). Their restrictions to the data arising in arithmetic deformation problems remain open.
\end{enumerate}

\backmatter
\bibliographystyle{amsalpha}
\bibliography{BSD_semantics}

\end{document}